\documentclass[11pt,reqno]{amsart}
\usepackage[a4paper,margin=23mm]{geometry}
\usepackage[T1]{fontenc}
\usepackage{tikz}
\usepackage{lmodern,microtype,mathtools,amssymb,mathrsfs}
\usepackage{enumitem,booktabs,array,aliascnt}
\usepackage[hidelinks]{hyperref}
\usepackage[nameinlink,noabbrev]{cleveref}
\newtheorem{theorem}{Theorem}[section]
\newaliascnt{lemma}{theorem}
\newtheorem{lemma}[lemma]{Lemma}
\aliascntresetthe{lemma}
\newaliascnt{proposition}{theorem}
\newtheorem{proposition}[proposition]{Proposition}
\aliascntresetthe{proposition}
\newaliascnt{corollary}{theorem}
\newtheorem{corollary}[corollary]{Corollary}
\aliascntresetthe{corollary}
\newaliascnt{claim}{theorem}

\aliascntresetthe{claim}
\newaliascnt{fact}{theorem}

\aliascntresetthe{fact}


\newenvironment{manuscriptgroup}{\normalcolor\ignorespaces}{}

\newtheorem{introthm}{Theorem}

\newtheorem{introthmprime}{Theorem}

\newaliascnt{introcor}{introthm}
\newtheorem{introcor}[introcor]{Corollary}
    \aliascntresetthe{introcor}
\crefname{introthm}{Theorem}{Theorems}
\Crefname{introthm}{Theorem}{Theorems}
\crefname{introthmprime}{Theorem}{Theorems}
\Crefname{introthmprime}{Theorem}{Theorems}
\crefname{introcor}{Corollary}{Corollaries}
\Crefname{introcor}{Corollary}{Corollaries}

\makeatletter
\renewcommand\paragraph{\@startsection{paragraph}{4}{\z@}%
  {.6\baselineskip plus .2\baselineskip minus .1\baselineskip}%
  {-.6em}{\normalfont\bfseries}}
\makeatother
\theoremstyle{definition}
\newaliascnt{definition}{theorem}
\newtheorem{definition}[definition]{Definition}
\aliascntresetthe{definition}
\newaliascnt{assumption}{theorem}
\newtheorem{assumption}[assumption]{Condition}
\aliascntresetthe{assumption}
\theoremstyle{remark}
\newaliascnt{remark}{theorem}
\newtheorem{remark}[remark]{Remark}
\aliascntresetthe{remark}
\newtheorem*{remark*}{Remark}
\numberwithin{equation}{section}
\crefname{assumption}{condition}{conditions}
\Crefname{assumption}{Condition}{Conditions}
\crefname{theorem}{theorem}{theorems}
\Crefname{theorem}{Theorem}{Theorems}
\newcommand{\R}{\mathbb R}
\newcommand{\Z}{\mathbb Z}

\newcommand{\PP}{\mathbb P}
\newcommand{\EE}{\mathbb E}
\newcommand{\PPone}{\mathbb P_1}
\newcommand{\PPtwo}{\mathbb P_2}
\newcommand{\EEone}{\mathbb E_1}
\newcommand{\cE}{\mathcal E}

\newcommand{\cG}{\mathcal G}

\newcommand{\K}{\mathcal K}
\DeclareMathOperator{\LE}{LE}
\DeclareMathOperator{\capacity}{Cap}
\DeclareMathOperator{\NCap}{Cap}
\DeclareMathOperator{\diam}{diam}
\DeclareMathOperator{\dist}{dist}
\DeclareMathOperator{\len}{len}

\DeclareMathOperator{\Tr}{Tr}

\newcommand{\one}{\mathbf1}
\newcommand{\dd}{\,\mathrm d}

\newcommand{\Hd}{d_{\mathrm H}}

\newcommand{\app}{\mathbin{\frown}}
\DeclareMathOperator{\Res}{Res}

\newcommand{\Cinf}{\mathcal C_\infty}

\newcommand{\gconst}{\mathfrak g}
\allowdisplaybreaks[2]
\setlist[enumerate]{leftmargin=2.1em,itemsep=2pt,topsep=4pt}
\setlist[itemize]{leftmargin=2.1em,itemsep=2pt,topsep=4pt}
\title[Universality of 3D LERW, UST and RWLC]{%
{\normalcolor\ignorespaces Universality of loop-erased random walks,\\ uniform spanning trees\\
and random walk loop-catchers \\in three dimensions}}
\author{Gefei Cai}
\address{Beijing International Center for Mathematical Research,
Peking University, Beijing, China}
\email{caigefei1917@pku.edu.cn}
\author{David A.\ Croydon}
\address{Research Institute for Mathematical Sciences,
Kyoto University, Kyoto, Japan}
\email{croydon@kurims.kyoto-u.ac.jp}
\author{Xinyi Li}
\address{Beijing International Center for Mathematical Research,
Peking University, Beijing, China}
\email{xinyili@bicmr.pku.edu.cn}
\author{Daisuke Shiraishi}
\address{Graduate School of Informatics,
Kyoto University, Kyoto, Japan}
\email{shiraishi@acs.i.kyoto-u.ac.jp}
\date{}
\hypersetup{
  pdftitle={Universality of loop-erased random walks, uniform spanning trees and random walk loop-catchers in three dimensions},
  pdfauthor={Gefei Cai, David A. Croydon, Xinyi Li, Daisuke Shiraishi}
}
\newcommand{\Q}{\mathbb Q}
\begin{document}

\begin{abstract}
We prove the existence and universality of scaling limits of loop-erased random walks (LERWs), wired uniform spanning trees (USTs), and random walk loop-catchers on reversible networks embedded in $\mathbb R^3$. Under a local jump bound and suitable Green function estimates, the limiting laws coincide with their counterparts on $\mathbb Z^3$. Examples include finite-range periodic networks (after a suitable linear change of coordinates), i.i.d.~uniformly elliptic conductances on $\mathbb Z^3$, the infinite cluster of supercritical Bernoulli bond percolation, and uniformly regular orthogonal tilings. In particular, we settle the supercritical percolation case of a universality conjecture of Kozma~\cite{Kozma}.

The proof relies on a Brownian recovery property of the limiting laws. Specifically, adding to the limiting LERW all loops of an independent intensity-one Brownian loop soup that intersect it yields the law of the Brownian range. We use the Green function test introduced by Cai in~\cite{Cai26} to prove that this property characterizes the limiting LERW, resolving a conjecture of Sapozhnikov and Shiraishi~\cite{SS}. We then establish the recovery property for subsequential limits on general networks by deriving Brownian approximation, loop-measure convergence and hittability from the network hypotheses.

The characterization and our results on the existence and universality of scaling limits extend to Cai's loop-catchers~\cite{Cai26}, which interpolate between the random walk range and its loop erasure. The characterization also implies invariance of the whole-space LERW scaling limit under inversion followed by reversal of orientation.
\end{abstract}

\maketitle
\setcounter{tocdepth}{1}\tableofcontents

\section{Introduction}\label{sec:introduction}

The study of critical lattice models raises three closely related questions: whether continuum scaling limits exist, how to describe their probability laws, and whether those laws depend on
the underlying lattice. The universality principle predicts that, after appropriate
normalization, such limiting laws should not depend on the
microscopic details of the lattice. For general background on universality and renormalization, see \cite{Cardy}; for discussions in the context of
Fortuin--Kasteleyn (FK) percolation and spanning trees, see \cite{BDW, WernerRenormalization}. In this article, we establish universality for the three-dimensional
 loop-erased random walk (LERW), uniform spanning tree (UST) and the random walk loop-catcher (RWLC) introduced in~\cite{Cai26}. We characterize the LERW and RWLC limiting laws in terms of Brownian motion and Brownian loops.

On a finite connected graph, a UST is sampled uniformly from
all spanning trees, while LERW is obtained by erasing the loops
of a random walk in chronological order.
A loop-catcher is a random connected subset of the random walk
range satisfying a certain recovery property.
The family, indexed by $\lambda\in[0,1]$, interpolates between
the full random walk range at $\lambda=0$ and the range of
LERW at $\lambda=1$. For background on UST and LERW, see \cite{BLPS, LawlerLimic, LyonsPeres}, for example. Precise definitions, including the weighted and wired settings considered here, are given in Sections~\ref{subsec:finite-recovery}, \ref{subsec:chronological-loop-erasure} and~\ref{subsec:ust-topology}.

Our universality results show that, for the class of reversible networks specified in Section~\ref{subsec:network-hypotheses},  the scaling limits of the wired UST, LERW and the loop-catcher range at each fixed $\lambda$ agree with their respective limits on $\Z^3$ (Theorems~\ref{thm:ust-universality} and~\ref{thm:lerw-universality}). For the UST, this convergence concerns the entire path ensemble, rather than only individual branches. The examples include symmetric finite-range lattice random walks {\normalcolor\ignorespaces and, more generally, finite-range periodic networks} {\normalcolor\ignorespaces (after a suitable linear change of coordinates)}, i.i.d.~uniformly elliptic conductances on $\Z^3$, the infinite cluster of supercritical Bernoulli percolation, and uniformly regular orthogonal tilings. For random networks satisfying our hypotheses almost surely,
the convergence is quenched, with deterministic limiting laws. Our results provide some of the very few examples of
non-Gaussian scaling limits in three dimensions for which
universality has been rigorously established.

{\normalcolor\ignorespaces  A distinctive feature of our results is that the universality criterion is expressed in terms of the potential theory of the underlying network. In particular, we do not assume an invariance principle, Gaussian heat kernel bounds, uniform ellipticity, or a uniform upper bound on the number of vertices in Euclidean balls of fixed radius. A qualitative Newtonian asymptotic for the Green function (with no prescribed rate of convergence), a mild on-diagonal bound and a local jump bound suffice. In this sense, the universality problem can be approached through elliptic rather than parabolic information: the Brownian approximation, the convergence of loop measures and the necessary control of intersections are all derived from these hypotheses.} We expect, however, that extending universality to include the
intrinsic metric of the UST would require additional assumptions
on the underlying network.

Our results are based on the characterizations
of the limiting laws of LERW and loop-catchers in
Theorem~\ref{thm:characterization}.
The proofs use the \emph{Green function test} introduced by Cai
(see~\cite[Section~1.5]{Cai26} for an outline in three dimensions). In a fixed domain, adding to the limiting LERW curve all loops of an independent Brownian loop soup of intensity one that intersect the curve produces a random set with the law of the range of Brownian motion stopped on leaving the domain. The same recovery identity holds for a loop-catcher at intensity $\lambda$ when the soup has intensity $\lambda$. The Green function test uses this
recovery identity to determine mixed moments of the Green
function of the domain with the loop-catcher removed. These moments determine the law of the loop-catcher. {\normalcolor\ignorespaces Crucially, the characterization applies to a subsequential LERW limit before we know that it is a simple curve.} At $\lambda=1$, Theorem~\ref{thm:characterization} resolves Conjecture~1.3 of Sapozhnikov and Shiraishi~\cite{SS}. It also yields inversion invariance of the whole-space LERW scaling limit, with orientation reversed after
inversion (Corollary~\ref{cor:inversion}).

{\normalcolor\ignorespaces  The present paper supersedes the earlier preprint of Cai, Li and Shiraishi~\cite{CLSLoopCatchers}. It incorporates the Brownian recovery characterization and its consequences for the cubic lattice, and develops the general network theory needed to establish universality of LERW, loop-catchers and the entire wired UST path ensemble.}

\subsection{Background}\label{subsec:background}

\paragraph{LERW and UST}
The study of uniform spanning trees dates back to Kirchhoff's
celebrated effective resistance formula~\cite{Kirchhoff1847},
while the theory of loop-erased random walk was initiated
by Lawler's pioneering work~\cite{Lawler80}.
The two models are closely connected: Pemantle~\cite{Pemantle91}
showed that the path between two prescribed vertices of a UST
has the law of a LERW, and Wilson's algorithm~\cite{Wilson}
provides a construction of the entire tree by successively
attaching loop-erased random walks.
We recall the version of Wilson's algorithm used here in
Section~\ref{subsec:ust-topology}.

The behaviour of LERW and UST scaling limits changes substantially with dimension. For LERW on $\Z^d$ with $d\ge5$, the scaling limit is Brownian motion~\cite{Lawler80}. Brownian motion also arises in dimension four, although a logarithmic correction to the time scaling is needed~\cite{Lawler86,Lawler95}. Moreover, for USTs on discrete tori in dimensions $d\ge5$,
the rescaled intrinsic tree converges to Aldous' Brownian
continuum random tree (CRT); see
\cite{ArcherNachmiasShalev,PeresRevelle}. A related finite-dimensional convergence result on the
four-dimensional discrete torus, with logarithmic corrections,
was established by Schweinsberg~\cite{Schweinsberg4D}. More recently, Liu~\cite{Liu4DUST} identified the local scaling limit of the UST on $\Z^4$ as a spatial Brownian Kesten tree.

In two dimensions, Schramm~\cite{Schramm} introduced
Schramm--Loewner evolution (SLE) and identified $\mathrm{SLE}_2$
as the candidate for a conformally invariant LERW scaling limit.
This prediction was confirmed by Lawler, Schramm and
Werner~\cite{LSW04}, who proved convergence of planar LERW
to $\mathrm{SLE}_2$ and established the scaling limit of
planar UST in Schramm's path ensemble topology.
They further identified $\mathrm{SLE}_8$ as the limit of the
Peano curve separating a UST from its planar dual.
To include the intrinsic metric and volume measure in the
description of the limit, Barlow, Croydon and Kumagai~\cite{BCK}
considered the rescaled planar UST as a measured, rooted
spatial tree and proved tightness in the corresponding topology.
Holden and Sun~\cite{HS} later established convergence
in this topology through convergence of the associated
contour functions.

The situation is rather different in three dimensions, where
the conformal methods underlying the planar theory cannot
be applied. A major advance was made by Kozma~\cite{Kozma},
who proved the existence of a scaling limit for LERW on $\Z^3$
in the Hausdorff topology on compact sets and established its
invariance under rotations and dilations.
Subsequent work revealed further properties of this limit.
Sapozhnikov and Shiraishi~\cite{SS} showed that it is a simple
curve, and Shiraishi~\cite{ShiraishiHausdorff} proved that its
Hausdorff dimension is almost surely equal to the growth
exponent $\beta$ of LERW.
The existence of $\beta\in(1,5/3]$ was established in
\cite{ShiraishiGrowth}: if a simple random walk on $\Z^3$
is stopped upon first leaving a ball of radius $n$ centred
at its starting point, its loop erasure has $n^{\beta+o(1)}$
steps in expectation.
Recently, Cai~\cite{CaiAncestor} improved the lower bound
to $\beta\ge3/2$.
Further progress was made in understanding the parametrization
of the limiting curve by Li and Shiraishi~\cite{LiShiraishi},
who proved convergence in the natural parametrization.
Building on this result, Hern\'andez-Torres, Li and
Shiraishi~\cite{HLSMinkowski} identified the limiting occupation
measure, up to a deterministic multiplicative constant, with
the Minkowski content of the curve.
Turning to the UST, Angel, Croydon, Hern\'andez-Torres and
Shiraishi~\cite{ACHS} established scaling limits on $\Z^3$,
both as measured spatial trees and in Schramm's path ensemble
topology.

{\normalcolor\ignorespaces  These advances in understanding the scaling limit of
three-dimensional LERW left open the problem of characterizing its law.} As a step towards such a characterization,
Sapozhnikov and Shiraishi~\cite[Conjecture~1.3]{SS} asked
whether the Brownian recovery identity could characterize the
law of the limiting curve.

\paragraph{Universality}
The renormalization viewpoint seeks to explain universality through the convergence of different microscopic models to a common fixed point~\cite{Cardy}. Werner~\cite{WernerRenormalization} proposed a formulation of this idea for FK random-cluster models, which Benoist, Dumaz and Werner~\cite{BDW} developed rigorously for planar near-critical spanning forests obtained by Poissonian deletion from USTs. Their proof uses planar duality and SLE theory, including the natural parametrization. Whereas~\cite{BDW} studies universality through a renormalization dynamics, our concern here is the independence of the continuum law from the microscopic network.

Identifying a scaling limit on a particular lattice, however, does not by itself establish universality. One must also show that the same limiting law arises from other suitable discretizations. Planar LERW provides a clear example of how universality can be established. Building on the work of Lawler, Schramm and Werner~\cite{LSW04}, Yadin and Yehudayoff~\cite{YY} proved convergence to $\mathrm{SLE}_2$ for a general class of planar graphs, provided that the underlying random walk converges to Brownian motion. A key ingredient of their proof is the approximation of discrete Poisson kernels by their continuous counterparts. Their result applies, in particular, to LERW on the infinite supercritical percolation cluster in $\Z^2$.

Concerning universality of LERW in three dimensions, Kozma~\cite{Kozma} developed a comparison method based on isotropic interpolation between graphs. His theorem shows that, if two isotropic graphs admit such an interpolation, the existence of the LERW scaling limit on one graph implies the existence of the same limit on the other. Extending this approach to other classes of networks requires constructing interpolating graphs that satisfy the prescribed local matching conditions and uniform isotropy estimates. This is particularly challenging for random environments such as supercritical percolation clusters, since an invariance principle for the underlying random walks alone does not provide the required control over the interpolating family.

\paragraph{Random walks on percolation clusters}
The infinite cluster of supercritical Bernoulli percolation is the standard example of a random medium in which random walk is still diffusive. In this setting, De Masi, Ferrari, Goldstein and Wick~\cite{DFGW} proved an annealed invariance principle, that is, convergence
to Brownian motion after averaging over the environment. The quenched invariance principle, valid for almost every environment, was proved by Sidoravicius and Sznitman~\cite{SidoraviciusSznitman} in dimensions $d\ge4$, and then in all dimensions $d\ge2$ by Berger and Biskup~\cite{BB} and by Mathieu and Piatnitski~\cite{MP}.  Gaussian heat kernel bounds~\cite{Barlow04}, local limit
theorems~\cite{BH}, quantitative homogenization of the Green
function~\cite{DG} and strong couplings with Brownian
motion~\cite{GSX} are also available.
For a survey of random conductance models and earlier results,
see~\cite{Biskup11}.

The Brownian limit of random walk on a supercritical percolation
cluster naturally raises the question of whether its loop erasure
has the same scaling limit as on the full lattice. {\normalcolor\ignorespaces  In 2007, Kozma~\cite[Section~1.2]{Kozma} singled out supercritical percolation clusters and Poisson--Delaunay triangulations as examples outside his framework and conjectured that his results extend to these graphs.} In three dimensions, the question was not merely whether the LERW limit agrees with that on $\Z^3$: even the existence of a scaling limit on the percolation cluster remained open. Related numerical work on site percolation found fractal dimensions of LERW above criticality close to the lattice values~\cite{DaryaeiRouhani}.

The invariance principle for the underlying random walk does not
directly settle this question, because loop erasure depends on
exact intersections. A small perturbation can turn an intersection into a near miss and thereby change a macroscopic portion of the resulting loop erasure. Thus, passing from the Brownian behaviour of the random walk to a limit for its loop erasure requires additional control of intersections. {\normalcolor\ignorespaces  Theorem~\ref{thm:lerw-universality} settles the supercritical Bernoulli bond percolation case of Kozma's conjecture, establishing both existence and universality of the LERW scaling limit on the infinite cluster in $\Z^3$.} Moreover, Theorem~\ref{thm:ust-universality} establishes the corresponding conclusion for the entire wired UST path ensemble. For each fixed percolation probability $p>p_c(\Z^3)$ (where $p_c(\Z^3)$ is the threshold for an infinite cluster to exist), both convergences hold for almost every environment, with the same limiting laws as on $\Z^3$.

\paragraph{Loop-catchers and Brownian recovery}
Our identification of the limit rests on a certain recovery property. Sapozhnikov and Shiraishi~\cite{SS} proved the following identity for subsequential limits of LERW in a ball: if one adds to the LERW limit all loops of an independent intensity-one Brownian loop soup~\cite{LawlerWernerLoops} that hit it, the resulting set has the law of the Brownian range. They conjectured that this property determines the law of the LERW scaling limit uniquely. Cai~\cite{Cai26} introduced the discrete one-parameter family of
loop-catchers, proved the corresponding characterization in the plane,
and outlined the Green function test in three dimensions.

\subsection{Setting and hypotheses}\label{subsec:network-hypotheses}\label{sec:m-sec3}

We now introduce the notation and assumptions used in our
universality results.
The assumptions concern only the jump lengths and Green function
of the underlying random walk, and are stated as
$\mathrm{(A)}$ and $\mathrm{(G)}$ below.

{\normalcolor\ignorespaces  Our assumptions are formulated in terms of the potential theory of the underlying network and are independent of the choice of clock for the random walk. This freedom is particularly useful for the convergence of loop measures; see \Cref{lem:voronoi-volume} and \Cref{cor:matching}.}

\paragraph{Domains}
Unless otherwise stated, $D$ is a bounded connected open subset of $\R^3$ satisfying a \emph{uniform exterior cone condition}: there are constants $r_D,\alpha_D>0$ such that, for each $z\in\partial D$, there exists a rotation $O_z$ such that
\begin{equation}\label{eq:domain-cone}
 z+O_z\{te_3+v:0<t<r_D,\ v\perp e_3,\ |v|<\alpha_Dt\}
          \subseteq\R^3\setminus\overline D.
\end{equation}
Every bounded Lipschitz domain satisfies this condition.
The exterior cone condition gives, for some $c_D\in(0,1)$,
\[
 \frac{\operatorname{Leb}(\partial D\cap\mathbb B(z,r))}
      {\operatorname{Leb}(\mathbb B(z,r))}
 \le 1-c_D
 \qquad(z\in\partial D,\ 0<r<r_D).
\]
Hence $\operatorname{Leb}(\partial D)=0$ by the Lebesgue density
theorem.
Moreover, Brownian motion $W$ started at $z\in\partial D$ almost surely satisfies
\[
 \inf\{t>0:W_t\notin\overline D\}=0,
\]
by Brownian scaling and Blumenthal's zero--one law;
see \cite[Theorem~2.7]{MortersPeres}.

\paragraph{Networks}

All distances are Euclidean. We write $d(x,y)=|x-y|$ and
$\dist(A,B)=\inf_{a\in A,b\in B}|a-b|$, with distance to the empty set
equal to $+\infty$.
For $x\in\R^3$ and $A\subset\R^3$, we also write
$d(x,A)=\dist(x,A):=\dist(\{x\},A)$.
We denote the Euclidean open ball by
$\mathbb B(z,r):=\{y\in\R^3:|y-z|<r\}$.
\begin{definition}[Embedded network]\label{def:graph}
An embedded network $\cG=(V,c)$ consists of an infinite vertex set
$V\subseteq\R^3$ with finitely many vertices in every bounded set,
and symmetric conductances $c(x,y)\ge0$ with $c(x,x)=0$,
such that the graph with edge set $\{\{x,y\}:c(x,y)>0\}$
is connected.
\end{definition}

Write
\begin{equation}\label{eq:network-normalization}
 \pi(x)=\sum_yc(x,y),\quad p(x,y)=c(x,y)/\pi(x),\quad
 B(z,r)=V\cap\mathbb B(z,r).
\end{equation}
By local finiteness and the jump bound $\mathrm{(A)}$ below,
we have $0<\pi(x)<\infty$ for every $x\in V$.
Let $X=(X_k)_{k\ge0}$ be the random walk with transition kernel $p$,
and write $\PP^x$ and $\EE^x$ for its law and expectation when
started at $x$.
For $F,U\subseteq V$, set
$T_F=\inf\{k\ge0:X_k\in F\}$,
$T_F^+=\inf\{k\ge1:X_k\in F\}$ and
$\tau_U=\inf\{k\ge0:X_k\notin U\}$.
The Green densities are
\begin{equation}\label{eq:green-normalization-network}
 g_U(x,y)=\frac1{\pi(y)}\EE^x\sum_{k<\tau_U}\one_{\{X_k=y\}},
 \qquad g=g_V.
\end{equation}
By reversibility, $g_U(x,y)=g_U(y,x)$. Write $q_m(x,y)=\PP^x(X_m=y)/\pi(y)$, so that $g(x,y)=\sum_{m\ge0}q_m(x,y)$.
Two discrete paths are said to intersect if they have a common
vertex.
Also, a graph path is simple if its vertices are distinct.

\paragraph{Scales and quantifiers}
Fix $o\in V$ and $\kappa_{\log}>0$, and set
\begin{equation}\label{eq:m-3-1}
 L_n=(\log n)^{\kappa_{\log}},\qquad n\ge3.
\end{equation}
We call $L_n$ the \emph{regularity scale}.
The conditions below allow irregular geometry on scales smaller
than $L_n$.

In $\mathrm{(A)}$ and $\mathrm{(G)}$, we require that there
exists a finite $N(o)\ge3$ such that all estimates hold for
every real $n\ge N(o)$, with constants, exponents and error
functions independent of $n$ and of the vertices appearing
in the estimates.
We set $N_A(o)=N(o)$.

For a random network, $\kappa_{\log}$ and the constants, exponents
and error functions in $\mathrm{(A)}$ and $\mathrm{(G)}$ may depend on the law of the network but not on
the environment.
On the other hand, $N(o)$ may depend on the environment and
is required to be finite almost surely.
We require all conditions to hold for almost every environment.

\paragraph{Local jump bound}
\begin{assumption}[$\mathrm{(A)}$: Local jump bound]\label{def:condition-A}\label{ass:A}
For every $n\ge N(o)$,
\begin{equation}\label{eq:m-3-2}
 J_n:=\sup\{|x-y|:x\in B(o,16n),\ c(x,y)>0\}\le L_n.
\end{equation}
\end{assumption}

\paragraph{Green function estimates}
\begin{assumption}[$\mathrm{(G)}$: Green function estimates]\label{def:condition-G}
For $n\ge N(o)$ the following hold.
\begin{enumerate}[label=\textup{(G\arabic*)},leftmargin=2.8em]
\item\label{ass:G1} \emph{On-diagonal bound.} There are constants $C_G>0$ and $\delta_G\in(0,1/6)$ such that,
for $x\in B(o,16n)$,
\begin{equation}\label{eq:green-diagonal}
 g(x,x)\le C_Gn^{\delta_G}<\infty.
\end{equation}
\item\label{ass:G2} \emph{Green function asymptotics.} There is a constant $\mathfrak g>0$
and a nonincreasing modulus $\omega_{\rm G}:[1,\infty)\to[0,\infty)$ satisfying $\omega_{\rm G}(r)\to0$ as $r\to\infty$, such that
\begin{equation}\label{eq:m-3-15}
 \left|g(x,y)-\frac{\mathfrak g}{|x-y|}\right|
 \le\frac{\omega_{\rm G}(|x-y|)}{|x-y|}
 \quad\forall x,y\in B(o,16n),\ |x-y|\ge L_n.
\end{equation}
\end{enumerate}
\end{assumption}

Under $\mathrm{(A)}$ and $\mathrm{(G2)}$, the random walk on
$\cG$ is transient, and \Cref{prop:green-approximation} gives
a Brownian approximation for its stopped paths up to increasing
reparametrization.
{\normalcolor\ignorespaces The restriction $\delta_G<1/6$ in $\mathrm{(G1)}$ ensures that
$n^{2\delta_G}L_n^3=o(n^{1/3})$. Thus the contribution of pairs at distance
below $L_n$ to the second-moment estimate in \Cref{lem:local-loop-erasure-capacity}
is negligible even at the smallest scale $R=n^{1/3}$.}

\begin{remark}[Indispensability of $\mathrm{(A)}$]\label{rem:green-diagonal-role}

Some geometric control is needed in addition to $\mathrm{(G)}$.
Indeed, let $S$ be simple random walk on $\Z^3$, let
$H=\{x\in\Z^3:x_1\ge0\}$, and put
$T_H^+=\inf\{k\ge1:S_k\in H\}$.
On $H$, give distinct vertices $x,y$ conductance
$c_H(x,y)=6\PP^x(S_{T_H^+}=y)$.
Since the first coordinate of $S$ is recurrent,
$T_H^+<\infty$ almost surely.
Moreover, the trace kernel is symmetric by reversibility of $S$. Deleting its holding steps gives
$\pi_H(x)=6[1-\PP^x(S_{T_H^+}=x)]\in[5,6]$ and leaves the Green density
equal to $G_{\mathrm{SRW}}(x,y)/6$, where $G_{\mathrm{SRW}}(x,y)$ is the expected number of visits
to $y$ by $S$ started at $x$.
Thus $\mathrm{(G1)}$ and $\mathrm{(G2)}$ hold by the usual lattice Green
asymptotics~\cite[Theorem~4.3.1]{LawlerLimic}. On the other hand, the trace has jumps of arbitrarily large length from the origin,
so $\mathrm{(A)}$ fails.
All vertex ranges and their polygonal interpolations lie
in the closed half-space, so their stopped-path limits from
the origin cannot be three-dimensional Brownian motion in a ball. {\normalcolor\ignorespaces  Nor can the loop-erased walks from the origin have the usual LERW scaling limit in a ball centred at the origin: every subsequential range limit lies in the closed half-space, whereas the usual limit has a rotation-invariant law and reaches the boundary of the ball. Thus $\mathrm{(G1)}$ and $\mathrm{(G2)}$ alone do not imply LERW universality.}
\end{remark}

\subsection{Main results}\label{subsec:main-results}

Before stating our main results, we specify how the discrete models are rescaled into the fixed domain $D$. Fix $a\in D$ and a base vertex $o\in V$, and set $D_0=D-a$. Let $\mathcal D_n$ denote the vertex set of the connected component containing $o$ in the subgraph induced by $V\cap(o+nD_0)$. We rescale spatial coordinates by
\begin{equation}\label{eq:intro-rescaling}
    v\longmapsto a+\frac{v-o}{n},
\end{equation}
so that $o$ is mapped to $a$ and the enlarged domain $o+nD_0$ is mapped onto $D$.

\paragraph{Uniform spanning trees}

We impose wired boundary conditions by identifying all vertices outside $\mathcal D_n$ with a single root. On the resulting finite network, we sample a spanning tree $t$
with probability proportional to $\prod_{e\in t}c(e)$,
as defined in \eqref{eq:ust-tree-law}.
We use the term UST for this weighted spanning tree law,
which is uniform when all conductances are equal.

To describe the scaling limit of this random spanning tree, we linearly interpolate the edges and apply the spatial rescaling of \eqref{eq:intro-rescaling}. We then view the tree in the quotient space $M_D=\overline D/\partial D$, where the boundary is identified with a single point, and any portion of an edge outside $D$ is mapped to that point. The wired metric is given by \eqref{eq:ust-wired-metric}
with $D_0$ replaced by $D$.

Viewing each tree path as a compact subset $K$ of $M_D$ and
denoting its endpoints by $x,y\in M_D$, we let $\Gamma_{D,n}$
be the collection of all such triples $(x,y,K)$.
Then $\Gamma_{D,n}$ is a random element of the compact space
$\mathfrak P_D$ defined in \eqref{eq:ust-ensemble-space}.
The Hausdorff metric on this space defines Schramm's path
ensemble topology; see \Cref{subsec:ust-topology} for details.

\begin{introthm}[UST universality]
\label{thm:ust-universality}\label{thm:examples-main}
Let $D\subset\R^3$ be a bounded connected open set satisfying the uniform exterior cone condition \eqref{eq:domain-cone}, and fix $a\in D$.
\begin{enumerate}[label=\textup{(\alph*)}]
\item
There exists a probability law $\mu_D^{\mathrm{UST}}$ on
$\mathfrak P_D$, depending only on $D$, with the following property.
For every embedded network $\cG=(V,c)$ satisfying
\hyperref[def:condition-A]{$\mathrm{(A)}$} and \hyperref[def:condition-G]{$\mathrm{(G)}$}
with base vertex $o\in V$, we have
\[
 \Gamma_{D,n}\Longrightarrow\mu_D^{\mathrm{UST}}
 \qquad\text{as }n\to\infty
\]
in Schramm's path ensemble topology.
The law $\mu_D^{\mathrm{UST}}$ coincides with the limiting law
for the wired nearest-neighbour UST on $\Z^3$.

\item
The network conditions $\mathrm{(A)}$ and $\mathrm{(G)}$ in \textup{(a)} hold for the following three classes.
\begin{enumerate}[label=\textup{(\roman*)}]
\item \emph{Lattice walks {\normalcolor\ignorespaces and periodic networks}.}
Let $\Lambda\subset\R^3$ be a lattice of rank three
(i.e.\ a discrete subgroup spanning $\R^3$), and let $a_0:\Lambda\setminus\{0\}\to[0,\infty)$ be symmetric, with finite support generating $\Lambda$. Equip $\Lambda$ with conductances $c(x,x+z)=a_0(z)$ and set
\[    Q=\sum_{z\in\Lambda\setminus\{0\}}a_0(z)zz^{\mathsf T}.\]
After the linear change of coordinates $x\mapsto Q^{-1/2}x$, the resulting embedded network satisfies $\mathrm{(A)}$ and $\mathrm{(G)}$ for every $\kappa_{\log}>0$.
{\normalcolor\ignorespaces The same conclusion holds for any connected finite-range network whose
vertices and conductances are invariant under translations by $\Lambda$,
with finitely many vertex orbits. In this case take $Q=\Pi\Sigma$, where
$\Sigma$ is the effective covariance matrix of the jump chain, as defined in
\eqref{eq:periodic-effective-covariance}, and
$\Pi=\sum_{v\in F}\pi(v)$ for a set $F$ of orbit representatives.}

\item \emph{I.i.d.~conductances and percolation.}
Give the nearest-neighbour edges of $\Z^3$ i.i.d.~conductances
with common law $\nu$ supported on $\{0\}\cup[c_-,c_+]$, where
$0<c_-\le c_+<\infty$ and $p:=\nu((0,\infty))>p_c(\Z^3)$.
Consider the infinite positive-conductance cluster, with its sampled
conductances. This includes Bernoulli percolation with unit conductances
and, when $p=1$, the uniformly elliptic random conductance model.
There exists a deterministic $\kappa_0(\nu)>0$ such that,
for every fixed $\kappa_{\log}\ge\kappa_0(\nu)$,
these conditions hold almost surely.
For each fixed $D$ and $a$ as above, the convergence
in \textup{(a)} holds for almost every conductance
environment, with the same deterministic limiting law,
simultaneously for all base vertices in the infinite cluster.

\item \emph{Orthogonal tilings.} Let $(P_v)$ be a locally finite face-to-face tiling of $\R^3$ by convex polytopes with $\mathbb B(v,r_0)\subset P_v\subset\overline{\mathbb B(v,r_1)}$ for fixed $0<r_0\le r_1<\infty$. Across each shared facet $F_{vw}$, assume that $w-v$ is normal
to the facet and give the edge conductance $|F_{vw}|/|v-w|$,
where $|F_{vw}|$ denotes the area of the facet. These networks satisfy the conditions for every $\kappa_{\log}>0$. 
\end{enumerate}
\end{enumerate}
\end{introthm}

{\normalcolor\ignorespaces  The hypotheses also have an infinite-volume consequence: on any network satisfying $\mathrm{(A)}$ and $\mathrm{(G)}$, the free and wired uniform spanning-forest measures coincide and their common law is supported on single spanning trees (\Cref{prop:free-wired}). In particular, neither transitivity nor uniform microscopic geometric regularity is required for this conclusion.}

{\normalcolor\ignorespaces  Theorem~\ref{thm:ust-universality} extends the cubic-lattice path-ensemble scaling limit of~\cite{ACHS} to the three classes above and identifies their common law.} It concerns the joint law of all tree paths and their
endpoints; in the i.i.d.~conductance models the convergence holds for almost
every environment.

\begin{remark}[Normalization]\label{rem:clocks}
For an anisotropic lattice walk {\normalcolor\ignorespaces or periodic network}, the linear transformation
$Q^{-1/2}$ is applied to both the graph and the domain.
Thus the scaling limit in the original domain $D$ is the
$Q^{1/2}$-image of the limit in $Q^{-1/2}D$.
For the i.i.d.~conductance models in \Cref{thm:ust-universality}(b)(ii), no such change of coordinates is
needed, since the covariance matrix of the limiting Brownian
motion is a scalar multiple of the identity.
\end{remark}

\paragraph{Random-walk loop-catchers and loop erasure}

Our second main result is the following universality statement for LERW and
loop-catchers. {\normalcolor\ignorespaces  Its LERW part serves as the main input to the UST proof.}
To identify the limiting laws, we use the recovery identity:
adding the loops of an independent random walk loop soup of
intensity $\lambda$ that meet the loop-catcher of intensity
$\lambda$ recovers the law of the range of the stopped random walk.

For a starting vertex $x_n\in\mathcal D_n$, let $\eta_{D,n}^{x_n}$
denote the chronological loop erasure of the random walk started
at $x_n$ and stopped upon first leaving $\mathcal D_n$
(see \Cref{subsec:chronological-loop-erasure} for the precise definition).
For $\lambda\in[0,1]$, let $K_{\lambda,D,n}^{x_n}$
denote the range of the corresponding loop-catcher of intensity $\lambda$. The precise definition of the loop-catcher is given in \Cref{subsec:finite-recovery}.
In both cases, we interpolate edges linearly and apply the spatial rescaling \eqref{eq:intro-rescaling}.

We parametrize continuous paths of finite duration on $[0,1]$
and write $d_{\rm u}$ for the uniform distance up to increasing
reparametrization,
\begin{equation}\label{eq:curve-metric}
 d_{\rm u}(\gamma,\gamma')=
 \inf_{\phi}\sup_{0\le t\le1}|\gamma(t)-\gamma'(\phi(t))|,
\end{equation}
where $\phi$ ranges over increasing homeomorphisms of $[0,1]$ and paths at distance zero are identified. 

\begin{introthmprime}[Scaling limit and universality of loop-catchers and LERW]
\label{thm:lerw-universality}

Assume the hypotheses of Theorem~\ref{thm:ust-universality}\textup{(a)}. Fix $x\in D$ and let $x_n\in\mathcal D_n$ be any sequence such that $a+(x_n-o)/n\to x$.
Then the following hold. 
\begin{enumerate}[label=\textup{(\alph*)}]
\item
There exists a probability law $\widehat{\nu}_{D,x}^1$, depending only on $(D,x)$, supported on simple oriented curves in $\overline D$ from $x$ to $\partial D$ that
meet the boundary only at their terminal point. The rescaled paths $\eta_{D,n}^{x_n}$ converge in distribution to $\widehat{\nu}_{D,x}^1$ as oriented curves
modulo increasing reparametrization, with respect to the metric \eqref{eq:curve-metric}.  The limiting range law agrees with the scaling limit of
nearest-neighbour LERW on $\Z^3$.

\item
For every fixed $\lambda\in[0,1]$, the rescaled ranges $K_{\lambda,D,n}^{x_n}$ converge in distribution in the Hausdorff topology on compact subsets of $\R^3$ to a
probability law $\nu_{D,x}^{\lambda}$ depending only on $(D,x,\lambda)$.
For $\lambda=1$, $\nu_{D,x}^1$ is the law of the range of a curve
with law $\widehat{\nu}_{D,x}^1$.
\end{enumerate}
If the network is random and the network conditions hold almost surely, both convergence statements hold for almost every fixed environment, with the same deterministic limiting laws.
\end{introthmprime}

The passage from convergence of ranges to convergence of oriented
curves in \textup{(a)} uses \Cref{lem:order}.
For loop-catchers, \textup{(b)} concerns ranges at each fixed intensity
and does not assert joint convergence as a process in $\lambda$.

{\normalcolor\ignorespaces  In particular, for a ball centred at the starting point, the limiting LERW on every network satisfying our hypotheses has almost surely Hausdorff dimension $\beta$, the cubic-lattice growth exponent, by~\cite{ShiraishiHausdorff}. This includes the quenched scaling limit on the supercritical percolation cluster and gives a rigorous counterpart to the numerical observations discussed above. The equality of limiting range laws does not, by itself, imply equality of the growth exponents of the discrete loop-erased walks.}

\begin{remark}[Convergence rates]
Our approach does not directly yield a polynomial rate of
convergence in the L\'evy--Prokhorov metric on laws of compact
sets equipped with the Hausdorff metric.
Such a result would require additional quantitative control
of the reconstruction step in our characterization theorem.
For certain applications, however, a weaker form of
quantitative convergence would suffice.
For instance, in the derivation of sharp one-point estimates
for three-dimensional LERW by Li and Shiraishi
\cite{LiShiraishi19},
the relevant input is a polynomial comparison rate for
macroscopic non-intersection probabilities between random
walk and LERW, including their conditioned counterparts.
The potential-theoretic approach developed in this paper
offers a possible route to such estimates through quantitative
refinements of the Green function, bridge convergence,
hittability and no-near-miss estimates.
It would be interesting to pursue this direction both on
$\mathbb{Z}^3$ and on more general networks satisfying
suitable quantitative versions of our assumptions.
\end{remark}

\paragraph{Characterization of Brownian loop-catchers}

Fix $a\in D$. We now characterize the limiting laws
$\nu_{D,a}^\lambda$ in \Cref{thm:lerw-universality}.
Let $\mathfrak C_{D,a}$ be the space of connected compact subsets
$K\subset\overline D$ containing $a$ and meeting $\partial D$
at exactly one point, equipped with the Hausdorff topology.

For $\lambda\in[0,1]$, let $\mathcal L_D^\lambda$ be a Brownian
loop soup in $D$ of intensity $\lambda$, with the normalization
given in \Cref{subsec:brownian-conventions}.
For a random set $K$ taking values in $\mathfrak C_{D,a}$ and
independent of $\mathcal L_D^\lambda$, define
\begin{equation}\label{eq:decoration}
 \mathcal D_\lambda^D(K)=
 \overline{K\cup\bigcup_{\ell\in\mathcal L_D^\lambda:\,
                                      \ell\cap K\ne\varnothing}\ell}.
\end{equation}
Note that only loops intersecting $K$ itself are added.
Let $W^a$ be standard Brownian motion started at $a$ and
$\tau_D^{\mathrm B}$ its exit time from $D$.
For a compact set $F\Subset D$, let $m_D(K,F)$ denote the
Brownian loop measure of loops in $D$ that intersect both
$K$ and $F$.
\begin{introthm}[Characterization of Brownian loop-catchers]\label{thm:characterization}
For each $\lambda\in[0,1]$, the limiting law $\nu_{D,a}^\lambda$
in \Cref{thm:lerw-universality} is the unique probability law
on $\mathfrak C_{D,a}$ such that
\begin{equation}\label{eq:recovery-main}
 \mathcal D_\lambda^D(K)\stackrel d=W^a[0,\tau_D^{\mathrm B}],
       \qquad K\sim\nu_{D,a}^\lambda.
\end{equation}
Equivalently, it is the unique probability law on
$\mathfrak C_{D,a}$ satisfying
\begin{equation}\label{eq:recovery-transform-main}
 \EE\!\left[\one_{\{K\cap F=\varnothing\}}
                e^{-\lambda m_D(K,F)}\right]
 =\PP\{W^a[0,\tau_D^{\mathrm B}]\cap F=\varnothing\},
       \qquad F\Subset D\text{ compact}.
\end{equation}
The integrand is defined to be zero on $\{K\cap F\ne\varnothing\}$.
\end{introthm}

For $\lambda=1$ the law is supported on simple LERW arcs, and for
$\lambda=0$ it is the law of the stopped Brownian range. {\normalcolor\ignorespaces At intensity one, uniqueness on all of $\mathfrak C_{D,a}$ allows us to
transfer simplicity from $\Z^3$ to every network in Theorem~\ref{thm:lerw-universality}.
We therefore need the quasi-loop estimates only on the reference lattice.}

\begin{remark}[Other settings]\label{rem:on-characterization}
The same Green function test characterizes the limiting laws
of LERW between two distinct interior points and of LERW from
an interior point to the boundary with the terminal weights
specified in \Cref{rem:bdeddomain}.
\end{remark}

\begin{remark}[Loop-erased Brownian motion]
The characterization via the Brownian recovery property provides
an intrinsic justification for referring to the three-dimensional
LERW scaling limit as \emph{loop-erased Brownian motion} (LEBM),
independently of any underlying discrete approximation.
We emphasize, however, that this characterization establishes
uniqueness in law rather than pathwise uniqueness.
Whether almost every Brownian trajectory admits a unique
chronological loop-erasure, up to increasing reparametrization,
remains an open question in both two and three dimensions.
\end{remark}

\begin{remark}[Continuum Laplacian-$1$ motion]
Another natural question is whether three-dimensional LEBM
can be characterized by a local growth rule, as a continuum
version of the Laplacian-$1$ walk discussed by Lawler
\cite[Section~1]{Lawler2006}.
In the discrete setting, conditional on an initial segment $\eta$,
the next-step weights are proportional to
$p(\eta_{\rm tip},y)h_\eta(y)$, where $h_\eta(y)$ is the
probability of reaching the boundary before hitting $\eta$.
For a growing curve $\gamma$ in $D$ and Brownian motion $B^x$
started at $x\in D\setminus\gamma[0,t]$, the continuum analogue is
\[
 h_t(x)=\PP\left(\tau_D^{\mathrm B}<T_{\gamma[0,t]}^{\mathrm B}\right),
 \qquad T_A^{\mathrm B}=\inf\{s\ge0:B_s^x\in A\}.
\]
The difficulty is to make sense of the normalized harmonic
weights at the tip of the growing curve, independently of
the choice of regularization, and to establish existence
and uniqueness of the resulting growth process.
One possible approach to identifying the resulting law is
to establish the Brownian recovery property from the local
growth rule and then appeal to our characterization theorem.
The comparison of harmonic functions developed in the proof
of the boundary Harnack principle for three-dimensional
Brownian slit domains
\cite[Theorem~1.5 and Remark~1.3]{GLLLL24}
may be useful in this direction.
\end{remark}

\paragraph{Whole-space inversion invariance}
Equip $\widehat{\R^3}=\R^3\cup\{\infty\}$ with its spherical metric.
Let $K_\infty$ be the whole-space scaling limit of three-dimensional
LERW from $0$ to $\infty$, viewed as an oriented curve in
$\widehat{\R^3}$; it is obtained from the bounded-domain limits of
\Cref{thm:lerw-universality} by exhaustion, see
\Cref{subsec:whole-space}. Define the inversion
\[ \iota(x)=\frac{x}{|x|^2},\qquad \iota(0)=\infty,\quad \iota(\infty)=0. \]
For $\gamma:[0,1]\to\widehat{\R^3}$, set
$\mathrm{Rev}(\gamma)(t)=\gamma(1-t)$.

\begin{introcor}[Inversion invariance]\label{cor:inversion}
\[ \mathrm{Rev}\bigl(\iota(K_\infty)\bigr)\stackrel d=K_\infty,\]
as oriented curves in $\widehat{\R^3}$ modulo increasing reparametrization.
\end{introcor}

The proof combines a whole-space version of \Cref{thm:characterization} with the inversion invariance of the three-dimensional Brownian range from $0$ to $\infty$~\cite{Yor85} and of the Brownian loop soup~\cite{JegoLupu26}. 

\begin{remark}\label{rem:inversion}
The two-dimensional counterpart follows from reversibility of
whole-plane $\mathrm{SLE}_2$~\cite[Theorem~1.1]{Zhan}, conformal
invariance, and reflection symmetry.
For $0\notin\overline D$, write $D'=\iota(D)$.
Inversion maps the LERW limit between interior points $a,b\in D$
to that between $\iota(a),\iota(b)$ in $D'$.
For an interior-to-boundary path, the inverted law is the law from
$\iota(a)$ in $D'$ weighted by $|z|^{-1}$ at its terminal point
$z\in\partial D'$ and normalized; see \Cref{rem:bdeddomain}.
\end{remark}

\subsection{Proof sketch}\label{subsec:proof-sketch}
We now describe the proof strategy section by section.

\paragraph{The Green function test (\Cref{sec:characterization}, \Cref{thm:characterization})}

Our starting point is the Green function test of~\cite[Section~1.5]{Cai26}.
The entangled multipath LERW construction introduced in~\cite{Cai26} extends the discrete recovery
identity to several independent random walk bridges using
a single independent loop soup (\Cref{prop:finite-probe}).
Passing to the limit on $\delta\Z^3$ gives the corresponding
continuum identity (\Cref{prop:continuum-probe}).

For distinct $x,y\in D$, a Brownian bridge in $D$ from $x$ to $y$,
with duration sampled as in \Cref{subsec:brownian-conventions},
avoids a fixed compact set $K$ with probability
\[
 \frac{G_{D\setminus K}(x,y)}{G_D(x,y)}.
\]
For a random $K$ satisfying Brownian recovery, we use the
multipath identity to express all mixed moments of these ratios
as probabilities that stopped Brownian motion avoids an
independent multipath loop-catcher.
This determines the joint law of the ratios and hence the
law of $K$ (\Cref{lem:np,lem:injective,thm:moments}).
Having established uniqueness, we obtain existence by taking
subsequential loop-catcher limits on $\delta\Z^3$.

{\normalcolor\ignorespaces  For $\lambda=1$, the quasi-loop estimates in the proof of \Cref{lem:reference-simple} show that these limits are simple arcs.}

\paragraph{Recovery on a network (\Cref{sec:loop-limits}, \Cref{thm:lerw-universality})}

Conditions $\mathrm{(A)}$ and $\mathrm{(G2)}$ give a bound on
the distance from points in space to the vertex set and
yield a Brownian approximation for stopped random walks
(\Cref{lem:green-filling,prop:green-approximation}).
{\normalcolor\ignorespaces The key observation is that any limit of the rescaled exit laws
from balls centred at the starting vertex, with radii much larger than $L_n$,
minimizes Newtonian energy on the unit sphere and is therefore uniform.}
To prove convergence of the loop measures, we assign each visit
to a vertex $v$ an independent exponential holding time with
mean $m(v)/\pi(v)$, where $m(v)$ is the volume of the Voronoi
cell of $v$.
The Green density with respect to the vertex measure $m$ remains
$g$, while the rescaled vertex measure converges to Lebesgue
measure (\Cref{lem:voronoi-volume}).

{\normalcolor\ignorespaces  The point of this choice of clock is that it preserves both loop erasure and the unrooted loop-range measure on nonconstant loops, while giving a reference measure with a canonical Euclidean limit. It thus allows us to study loop-measure convergence through the Green operators rather than assume a local central limit theorem for the original walk.}
Convergence of the Green operators, together with bounds on
the tails of loop durations, yields convergence of the loop
measures (\Cref{lem:green-clock-bounds,lem:tails} and \Cref{cor:matching}).

Since Hausdorff convergence alone does not preserve intersections,
we combine the near-miss estimate (\Cref{lem:near-miss}) with
hittability to pass the recovery identity to the limit
(\Cref{thm:decoration,lem:radial-recovery}).
The characterization thus identifies every subsequential limit.
At $\lambda=1$, the limiting range is a simple arc, and
convergence as oriented curves follows from the order of
the loop-erased vertices along the underlying random walk
and the absence of Brownian triple points~\cite{DEKT}
(\Cref{lem:order}).

\paragraph{Hittability (\Cref{sec:potential,sec:hittability})}
The proof of \Cref{thm:main-hittability} is the most technically
involved part of this paper.
This theorem shows that, except on an event of small probability
for LERW, an independent random walk started nearby hits the
loop-erased path with high probability before travelling much farther. {\normalcolor\ignorespaces  A principal difficulty is that the separation estimates used on the cubic lattice cannot be invoked directly under our hypotheses. We overcome this by replacing Euclidean level surfaces with level sets defined through suitable Green functions (\Cref{def:green-level-set}). This allows us to use optional stopping to control random walks conditioned to avoid the past of the loop-erased path (\Cref{lem:green-pole-barrier,lem:green-level-shell}), despite the possible irregularity of the network below the regularity scale.}
Using an idea of Lyons, Peres and Schramm~\cite{LPS}, we also show
that, with probability bounded below independently of the scale,
a newly generated part of the loop-erased path contains a portion
whose capacity is comparable to the spatial scale
(\Cref{lem:local-loop-erasure-capacity}).
Combining these estimates, we show that, unless the past of
the loop-erased path is already hittable, the conditioned random
walk produces a hittable portion of the loop-erased path with
uniformly positive probability
(\Cref{prop:signed-conditioned-crossing-family}).

However, such hittable portions may be erased when the
random walk returns to their vicinity.
We therefore study the order in which the final loop-erased path
crosses successive radial levels (see the proof of
\Cref{lem:annulus-induction}). Combining this information with
bounds on the total number of visits (\Cref{lem:radial-visits}),
we show that, with high probability, the final loop-erased path
contains hittable crossings in many concentric annuli
(\Cref{thm:annular-outward}).
Consequently, the probability that an independent random walk
crosses all these annuli without hitting the loop-erased path
is small.

\paragraph{The full UST (\Cref{sec:ust-universality}, {\normalcolor\ignorespaces  Theorem~\ref{thm:ust-universality}\textup{(a)}})}
Using Wilson's algorithm, we first prove convergence of finite
subtrees (\Cref{prop:ust-finite}).
When adding a new branch, we replace the existing subtree by
a small neighbourhood and apply the LERW convergence result
in its complement. The error arising as the neighbourhood
shrinks is controlled by the hittability estimate
(\Cref{subsec:ust-comparison}).

We then use the hittability estimate again to show that the
entire UST can be approximated by subtrees spanned by sufficiently
fine finite nets. At the finest scale, since no upper bound on
the number of vertices is available, we combine the abelian
property of cycle popping with a capacity estimate to control
the remaining branches (\Cref{subsec:ust-approximation}).
{\normalcolor\ignorespaces The key is to count only those departures from a set that reach a
larger scale before returning. Multiplying the factor $\pi(x)$ in
\eqref{eq:ust-stack-departures} by the escape probability gives, up to
a constant, the equilibrium weight at $x$. Summing over $x$ gives
a bound in terms of capacity.}

\paragraph{Inversion invariance (\Cref{sec:consequences}, \Cref{cor:inversion})}

By exhaustion, we extend the recovery characterization to the
whole space (\Cref{lem:whole-space}).
The inversion invariance of the Brownian range and loop
soup~\cite{JegoLupu26, Yor85}, together with uniqueness in the
characterization, then shows that inversion followed by reversal
of orientation preserves the whole-space LERW scaling limit law.

\paragraph{Examples (\Cref{sec:examples}, \Cref{thm:examples-main}\textup{(b)})}

The case of symmetric finite-range lattice walks follows from
classical Green function asymptotics after a linear change of
coordinates (\Cref{thm:finite-lattice}).
{\normalcolor\ignorespaces For periodic networks, the vertex orbit serves as the finite
internal state of a Markov additive process, to which we apply
\cite[Theorem~1]{Uchiyama07}.}
For i.i.d.~conductance models, Dario and Gu's Green function
estimate~\cite{DG} holds beyond random scales with
stretched-exponential tails.
The Borel--Cantelli lemma gives a polylogarithmic bound on
these scales, uniformly over vertices in $B(o,16n)$,
yielding $\mathrm{(G2)}$.
Combining their estimate with a local resistance bound gives
$\mathrm{(G1)}$ (\Cref{thm:percolation}).
For orthogonal tilings, heat kernel estimates give $\mathrm{(G1)}$,
while a comparison of discrete currents with continuum fluxes
for the potential of a smoothed point source yields
$\mathrm{(G2)}$ (\Cref{prop:orthogonal-tilings}).

\medskip
\noindent\textbf{Acknowledgements.}
During D.S.'s stay at ETH Zurich in 2014--2016,
Alain-Sol Sznitman suggested an approach to
Conjecture~1.3 of \cite{SS}, based on expressing expectations
of a rich class of functions of the candidate scaling limit
solely in terms of Brownian motion.
D.S. thanks him for this suggestion. G.C. and X.L. are supported by the Beijing Natural Science Foundation (JQ26001), the National Key R\&D Program of China (No.~2021YFA1002700) and NSFC (No.~12631006). D.S. was supported in part by JSPS KAKENHI Grant Numbers     JP26K00609 and JP23K22399. D.C. is supported by JSPS Grant-in-Aid for Scientific Research (C) 24K06758, and the Research Institute for Mathematical Sciences, an International Joint Usage/Research Center located in Kyoto University.  

\medskip

\noindent {\bf AI Statement.} 
This paper builds on some of the ideas that the authors have been developing and discussing for more than a decade, and on the Green function test introduced by the first author in~\cite{Cai26}. Commercial large language models (LLMs) were used to assist in proving technical lemmas, polishing the exposition, and proofreading. The authors carefully reviewed and revised the draft to produce the present manuscript and take responsibility for its contents.
\section{Brownian recovery and characterization}\label{sec:characterization}

In this section, we prove \Cref{thm:characterization} by determining the mixed moments of the Green functions in the complement of the random set $K$ from the recovery equation~\eqref{eq:recovery-main}.

\subsection{Brownian bridges and loop measure}\label{subsec:brownian-conventions}

Let $p_D(t,x,y)$ be the transition density of standard Brownian motion killed on leaving $D$, and let $G_D(x,y)=\int_0^\infty p_D(t,x,y)\,\dd t$, and $G_{\R^3}(x,y)=(2\pi|x-y|)^{-1}$. For any open set $U$, we set $G_U(x,y)=0$ if $x\notin U$ or $y\notin U$.
For $x,y\in D$ and $t>0$, write $\PP_D^{x,y;t}$ for the law of the Brownian bridge of duration $t$ conditioned to remain in $D$. For $x\ne y$, define
\[ \mu^D_{x,y}=\int_0^\infty p_D(t,x,y)\PP_D^{x,y;t}\,\dd t, \qquad \Gamma_D^{x,y}\sim\frac{\mu^D_{x,y}}{G_D(x,y)}.\]
The Brownian loop measure \cite{LawlerWernerLoops} is defined as 
\begin{equation}\label{eq:brownian-loop-measure}
 \mu_D^{\mathrm{bl}}=\int_D\int_0^\infty p_D(t,x,x)\PP_D^{x,x;t}\,\frac{\dd t}{t}\,\dd x.
\end{equation}
A Brownian loop soup of intensity $\lambda$ is a Poisson point process with intensity $\lambda\mu_D^{\mathrm{bl}}$. Changing the Brownian covariance from $I$ to $\sigma^2I$ leaves the measure on loop ranges unchanged, by the substitution $s=\sigma^2t$ in \eqref{eq:brownian-loop-measure}. For compact sets $A,F\subset\overline D$, let
\[ m_D(A,F)=\mu_D^{\mathrm{bl}}\{\ell:\ell\cap A\ne\varnothing,\ \ell\cap F\ne\varnothing\}.\]
This mass is finite when $A$ and $F$ are disjoint, since each contributing loop has diameter at least $\dist(A,F)>0$.

\subsection{Random-walk loop-catchers and recovery}\label{subsec:finite-recovery}\label{sec:finite}

Let $E$ be a finite set and $Q$ a nonnegative substochastic matrix with spectral radius less than one. For $R\subset E$, let $Q_R$ be the restriction of $Q$ to $R\times R$, set $\mathcal G_R=(I-Q_R)^{-1}$, and extend $\mathcal G_R$ to be zero outside $R$. If $a,b\in R$ and $\mathcal G_R(a,b)>0$, the normalized random-walk bridge from $a$ to $b$ assigns mass $q(\omega)/\mathcal G_R(a,b)$ to each finite path $\omega:a\to b$ in $R$, where $q(\omega)$ is the product of its transition weights.

For an ordered list of independent random-walk bridges with the laws just defined and endpoint pairs $(a_i,b_i)_{i=1}^r$, denote by $S_{\lambda,\times}$ the range of the multipath random-walk loop-catcher of intensity $\lambda\in[0,1]$ from \cite[Algorithm~2.5]{Cai26}. At intensity zero it retains the original ranges, and for a single path at intensity one it gives chronological loop erasure. The recovery algorithm \cite[Algorithm~2.7]{Cai26} uses an independent random-walk loop soup of intensity $\lambda$.

We assign the weight $q(\ell)/m$ to a rooted random-walk loop $\ell=(\ell_0,\ldots,\ell_m)$ with $\ell_m=\ell_0$ and $m\ge1$. By push-forward under identification by circular shifts, this defines the \emph{(unrooted) random-walk loop measure}. Let $m_R^{\mathrm{rwl}}(A,F)$ be its mass on loops in $R$ that intersect both $A$ and $F$.

The following proposition is from~\cite[Proposition~2.8 and equation~(2.10)]{Cai26}.

\begin{proposition}[Finite recovery]\label{prop:finite-probe}
The recovered paths have the original joint law of independent random-walk bridges. Hence, for every $F\subset R$,
\begin{equation}\label{eq:finite-transform}
 \EE\!\left[\one_{\{S_{\lambda,\times}\cap F=\varnothing\}}e^{-\lambda m_R^{\mathrm{rwl}}(S_{\lambda,\times},F)}\right]
 =\prod_{i=1}^r\frac{\mathcal G_{R\setminus F}(a_i,b_i)}{\mathcal G_R(a_i,b_i)}.
\end{equation}
\end{proposition}

Note that~\eqref{eq:finite-transform} determines the law of the range. Write $p(A)=\PP(S_{\lambda,\times}=A)$ and take $F=R\setminus B$ to obtain
\[ \sum_{A\subseteq B}p(A)e^{-\lambda m_R^{\mathrm{rwl}}(A,R\setminus B)} =\prod_{i=1}^r\frac{\mathcal G_B(a_i,b_i)}{\mathcal G_R(a_i,b_i)}, \qquad B\subseteq R.\]
Ordering subsets by cardinality gives a triangular system with positive diagonal, since the loop measure is finite. The construction in \cite{Cai26} gives existence and the coupling used in \Cref{lem:prefix-witness}.

For a walk stopped on leaving $\mathcal D_n$, first sample its exit edge $(u,u')$. Conditional on this edge, the interior path is the normalized bridge from the starting vertex to $u$ in $\mathcal D_n$. Apply the single-path construction to this bridge and append the exit edge.

By applying \cite[Lemma~2.4]{Cai26} at each recursive step of
Algorithms~2.5 and~2.7 in~\cite{Cai26}, we obtain the following
property of the random-walk loop-catcher.

\begin{lemma}[Loop-erased initial segments]\label{lem:prefix-witness}\label{lem:blc-online-witness}
Fix $\lambda\in[0,1]$. In the recovery coupling, for every vertex $v$ of the random-walk loop-catcher, at least one of the recovered paths has an initial segment whose loop erasure ends at $v$ and is contained in this random-walk loop-catcher. The loop erasure of each complete recovered path is also contained in the random-walk loop-catcher. Both statements hold for the multipath (i.e.~$r\ge1$) case.
\end{lemma}

\subsection{Random-walk bridges on $\delta\Z^3$}\label{sec:bridge-convergence}

Let $D^\delta=D\cap\delta\Z^3$, let $Q^\delta$ be the transition matrix of nearest-neighbour simple random walk killed on leaving $D^\delta$, and put $\mathcal G^\delta=(I-Q^\delta)^{-1}$. Give each step duration $\delta^2/3$ and interpolate linearly. A path $\gamma:[0,T]\to\R^3$ is identified with $(T,\gamma(T\cdot))\in(0,\infty)\times C([0,1],\R^3)$, equipped with the product of the usual and uniform topologies.

\begin{lemma}\label{lem:green-path-limit}
Let $a_\delta,b_\delta\in D^\delta$ tend to distinct points $a,b\in D$. The normalized random-walk bridge from $a_\delta$ to $b_\delta$ converges to $\Gamma_D^{a,b}$ in this topology. Moreover,
\begin{equation}\label{eq:green-normalization}
 \frac{\mathcal G^\delta(a_\delta,b_\delta)}{3\delta}\longrightarrow G_D(a,b),
 \qquad \mathcal G^\delta(u,b_\delta)\le\frac{C\delta}{|u-b_\delta|+\delta}.
\end{equation}
\end{lemma}
\begin{proof}
The local central limit theorem and Brownian approximation in \cite[Theorem~2.1.3 and Section~3.4]{LawlerLimic}, applied to ratios of transition probabilities and the reversed path, give convergence of random-walk bridges on compact duration intervals. Along times $m$ with the parity required by the endpoints and $m\delta^2/3\to t>0$, the killed transition probability is $2\delta^3p_D(t,a,b)+o(\delta^3)$ and the time mesh is $2\delta^2/3$. Summation gives the normalization $3\delta$ and the limiting duration density $p_D(t,a,b)/G_D(a,b)$. Applying the Gaussian tail bound removes the duration cutoffs, and the Green bound in \cite[Theorem~4.3.1]{LawlerLimic} gives the second estimate in \eqref{eq:green-normalization}.
\end{proof}

\subsection{Hittability for finitely many bridges}\label{subsec:reference-hittability-statement}

Let $C_\lambda^\delta$ be the multipath random-walk loop-catcher for a fixed finite list $(a_i,b_i)$ of interior endpoint pairs with $a_i\ne b_i$, approximated by vertices of $\delta\Z^3$. Repeated pairs are allowed. For $U\Subset D$, set
\[ \mathcal H_\delta(C;s,L;U)=\sup_{\substack{z\in U\cap\delta\Z^3\\\dist(z,C)\le s}} \PP^z\{X[0,\tau_{B_\delta(z,L)}]\cap C=\varnothing\}, \qquad B_\delta(z,L)=\delta\Z^3\cap\mathbb B(z,L),\]
where $X$ is simple random walk on $\delta\Z^3$ and an empty supremum equals zero.

We need the following hittability estimate.
\begin{proposition}\label{prop:multipath-hittability}\label{prop:blc-uniform-hittability}
For each fixed $U\Subset D$ and sufficiently small $R_*>0$, there is $\eta_H>0$ such that
\begin{equation}\label{eq:probe-hittability}
 \lim_{\epsilon\downarrow0}\limsup_{\delta\downarrow0}\sup_{0\le\lambda\le1}
 \PP\{\mathcal H_\delta(C_\lambda^\delta;\epsilon^2R_*,\sqrt\epsilon R_*;U)>\epsilon^{\eta_H}\}=0.
\end{equation}
\end{proposition}
We will provide its proof in \Cref{subsec:reference-hittability-proof}, which is based on applying the estimates of \cite[Lemmas~3.2--3.3]{SS} to the loop-erasure of initial segments of random walks, thanks to \Cref{lem:prefix-witness}.

\subsection{Avoidance probabilities in the limit}\label{subsec:continuum-probes}

For compact $A,F\subset\overline D$, define
\[ H_\lambda(A,F)= \begin{cases} e^{-\lambda m_D(A,F)},&A\cap F=\varnothing,\\ 0,&A\cap F\ne\varnothing. \end{cases}\]

According to~\cite{Cai26}, the use of a single loop soup in the multipath construction is essential. For two independent single-path probes $C_1,C_2$ disjoint from $F$, the product of the avoidance factors involves $m_D(C_1,F)+m_D(C_2,F)$. A loop meeting both probes and $F$ is counted twice in this sum, but only once in $m_D(C_1\cup C_2,F)$. The multipath construction gives a single set $C$ for which $\EE_C H_\lambda(C,F)$ is the product of the bridge avoidance probabilities.

From Proposition~\ref{prop:blc-uniform-hittability}, we have the following continuum counterpart of \Cref{prop:finite-probe}. This is the three-dimensional version of \cite[Proposition~4.2]{Cai26}.

\begin{proposition}\label{prop:continuum-probe}
For $\lambda\in[0,1]$ and each finite list of interior pairs $(a_i,b_i)$ with $a_i\ne b_i$, there is a random compact set $C\Subset D$ such that, for every compact $F\subset\overline D$,
\begin{equation}\label{eq:continuum-probe}
 \EE_C H_\lambda(C,F)=\prod_i\frac{G_{D\setminus F}(a_i,b_i)}{G_D(a_i,b_i)}.
\end{equation}
Furthermore, the set $C$ can be coupled with independent paths $\Gamma_D^{a_i,b_i}$ so that $C\subset\bigcup_i\Gamma_D^{a_i,b_i}$.
\end{proposition}
\begin{proof}
Follow the proof of \cite[Proposition~4.2]{Cai26}, using \Cref{prop:finite-probe} and \Cref{lem:green-path-limit} to take a joint subsequential limit $C\subset\bigcup_i\Gamma_D^{a_i,b_i}\Subset D$ of the multipath random-walk loop-catchers and their recovered random-walk bridges on $\delta\Z^3$.
To couple the loop soups independently of the loop-catchers and their limit $C$, we take a ball centred at the origin containing $\overline D$.
By applying \Cref{cor:matching} to $\Z^3$ in this ball with $n=\delta^{-1}$ and then using \Cref{cor:restriction}, we obtain the coupling in $D^\delta$ and $D$.
Finite recovery then passes to the limit by \eqref{eq:probe-hittability} and \Cref{lem:near-miss,thm:decoration}; namely,
\[
 \mathcal D_\lambda^D(C)\stackrel d=\bigcup_i\Gamma_D^{a_i,b_i}.
\]
The Poisson avoidance formula and independence of the Brownian bridges give \eqref{eq:continuum-probe}.
\end{proof}

\subsection{Determining the law from Green functions}\label{subsec:green-reconstruction}

Recall that $\mathfrak C_{D,a}$ consists of connected compact sets $K\subset\overline D$ containing $a$ and meeting $\partial D$ at exactly one point. Every such set is the closure of $K\cap D$. Let $\mathfrak C_{D,a}^{\rm np}$ be the subclass of sets with empty interior that are locally nonpolar in $D$. Explicitly, for balls $W,U$ with rational centres and radii and $\overline W\subset U\Subset D$, we require
\[
 K\cap W\ne\varnothing\quad\Longrightarrow\quad\NCap(K\cap\overline U)>0,
\]
where $\NCap$ denotes Newtonian capacity in $\R^3$. This is a standard Borel class, since capacity is a Borel functional on compact sets and the displayed conditions form a countable family.

\begin{lemma}[Local nonpolarity]\label{lem:np}
If a random $K\in\mathfrak C_{D,a}$ satisfies $\mathcal D_\lambda^D(K)\stackrel d=W^a[0,\tau_D^{\mathrm B}]$ for a finite $\lambda\ge0$, then $K\in\mathfrak C_{D,a}^{\rm np}$ almost surely.
\end{lemma}
\begin{proof}
Since $K\subset\mathcal D_\lambda^D(K)$ and the latter has the law of a Brownian range, $K$ has empty interior.
If $K$ is not almost surely locally nonpolar, then, as in \cite[Section~1.5]{Cai26}, there are fixed balls $W\Subset V\Subset U\Subset D$ such that, with positive probability, $K\cap W\ne\varnothing$ and $K\cap\overline U$ is polar.
Conditional on $K$, Brownian loops avoid this polar set, and with positive probability no loop joins $\overline V$ to $\overline D\setminus U$, since $m_D(\overline V,\overline D\setminus U)<\infty$.
The set $\mathcal D_\lambda^D(K)$ then meets $W$ but has polar intersection with $\overline W$.
This contradicts the positive Newtonian capacity of every Brownian path segment of positive duration, which follows from the finite energy of its occupation measure on rational time intervals.
\end{proof}

Let $\mathcal Z=\Q^3\cap D$. For distinct $x,y\in\mathcal Z$, define
\[
 X_{x,y}(K)=\frac{G_{D\setminus K}(x,y)}{G_D(x,y)}\in[0,1],
 \qquad \Phi(K)=(X_{x,y}(K))_{x\ne y}.
\]
The following lemma is the three-dimensional version of \cite[Lemma~4.4]{Cai26}.
\begin{lemma}\label{lem:injective}
The map $\Phi$ is Borel and injective on $\mathfrak C_{D,a}^{\rm np}$.
\end{lemma}
\begin{proof}
Apply the proof of \cite[Lemma~4.4]{Cai26}, using local nonpolarity to obtain a compact subset of positive Newtonian capacity in a ball meeting one set and disjoint from the other.
\end{proof}

\begin{proposition}[Uniqueness from mixed moments]\label{thm:moments}
Fix a finite $\lambda\ge0$. Suppose that for every finite list of pairs $(x_i,y_i)\in\mathcal Z^2$ with $x_i\ne y_i$, allowing repeated pairs, there is a random compact $C\Subset D$ such that
\begin{equation}\label{eq:reconstruction-probe}
 \EE_C H_\lambda(C,F)=\prod_i X_{x_i,y_i}(F),\qquad F\subset\overline D\text{ compact}.
\end{equation}
Then at most one law on $\mathfrak C_{D,a}$ satisfies the Brownian recovery property~\eqref{eq:recovery-main}.
\end{proposition}
\begin{proof}
Let $K$ have a law satisfying~\eqref{eq:recovery-main} and choose $C$ independently.
As in \cite[Lemma~4.3]{Cai26}, symmetry and Fubini's theorem give
\[
 \EE\prod_iX_{x_i,y_i}(K)
 =\EE_C\EE_K H_\lambda(K,C)
 =\EE_C\PP^a\{W[0,\tau_D^{\mathrm B}]\cap C=\varnothing\}.
\]
These mixed moments determine the law of $K$ by \Cref{lem:np,lem:injective} and the proof of \cite[Theorem~1.5]{Cai26}.
\end{proof}

\begin{proof}[Proof of \Cref{thm:characterization}]
The uniqueness part follows from \Cref{prop:continuum-probe,thm:moments}.
For existence, repeat the proof of \Cref{prop:continuum-probe} for a simple random walk on $\delta\Z^3$ started at $a_\delta\to a$ and killed on leaving $D$.
Proposition~\ref{prop:finite-probe} and the invariance principle give a joint subsequential limit $K\subset W^a[0,\tau_D^{\mathrm B}]$ with $K\in\mathfrak C_{D,a}$.
The estimates of \cite[Lemmas~3.2--3.3]{SS}, applied to the loop-erased initial segments in \Cref{lem:prefix-witness}, give the hittability needed for \Cref{thm:decoration} to obtain the continuum recovery property of $K$.
\end{proof}

\section{Invariance principle, Brownian recovery and universality}\label{sec:loop-limits}\label{sec:near-miss}
In this section, we first prove an invariance principle in \Cref{prop:green-approximation}, assuming $\mathrm{(A)}$ and $\mathrm{(G2)}$. We then state the main result of this section, Proposition~\ref{thm:K-plus-BLS}, and use it to deduce \Cref{thm:lerw-universality}. The rest of this section is dedicated to the proof of Proposition~\ref{thm:K-plus-BLS}.

\subsection{Invariance principle for stopped random walk}\label{subsec:quantitative-invariance-principle}

We begin with the following estimate.

\begin{lemma}[Exit laws and filling from Green asymptotics]\label{lem:green-filling}
Assume $\mathrm{(A)}$ and $\mathrm{(G2)}$.
For $N\ge N(o)$, $a\in B(o,2N)$ and $0<R\le N$, let $\mu_{a,R}$
be the law of $(X_{\tau_{B(a,R)}}-a)/R$ under $\PP^a$. As $N\to\infty$
and $R/L_N\to\infty$, $\mu_{a,R}$ converges weakly to the uniform
probability measure $\sigma$ on $S^2$, uniformly over the admissible data.

There are deterministic constants $C_{\rm fill}\ge1$ and $n_0<\infty$, depending only on the constants and modulus in these hypotheses, such that, for $n\ge N(o)\vee n_0$,
\begin{equation}\label{eq:m-3-13}
 \dist(z,V)\le C_{\rm fill}L_n,
 \qquad z\in\mathbb B(o,16n).
\end{equation}
\end{lemma}
\begin{proof}
Let $U_1,U_2$ be the exit vertices of two independent walks
from $a$ on leaving $B(a,R)$ and write $\mu=\mu_{a,R}$.
The local jump bound puts $\mu$ on $\{1\le |u|\le1+J_N/R\}$. For each possible $U_2$, the function $g(\cdot,U_2)$ is harmonic inside the ball, whence
\[
 \EE g(U_1,U_2)=\EE g(a,U_2)=\frac{\gconst+o(1)}R.
\]
Fix $0<\epsilon<1$. If $|u-v|<\epsilon R$, excessivity and stopping on exit from $B(v,\epsilon R)$ give
\[
 g(u,v)\ge\frac{\gconst-\omega_{\rm G}(\epsilon R)}{\epsilon R+J_N}.
\]
Together with $\mathrm{(G2)}$ for the other pairs, this bounds $Rg(u,v)/\gconst$ below by $(1-o(1))\min\{\epsilon^{-1},R/|u-v|\}$, uniformly over the exit shell. Any weak subsequential limit $\nu$ of $\mu$ therefore satisfies
\[
 \iint\frac{\nu(\dd u)\nu(\dd v)}{|u-v|}\le1
\]
by bounded truncation followed by monotone convergence. The Newtonian energy on probability measures on $S^2$ has unique minimizer $\sigma$, with value $1$, by Newton's theorem and strict positivity of the energy of nonzero signed measures. Thus $\nu=\sigma$.

This argument is uniform in the stated data. In particular, there are deterministic $C,N_0$ such that every such exit law, for $N\ge N(o)\vee N_0$ and $R\ge C L_N$, gives positive mass to each cap $\{u:u\cdot e>3/4\}$, $|e|=1$. Otherwise a sequence with $N\to\infty$, $R/L_N\to\infty$ and converging cap directions contradicts the weak convergence to $\sigma$.

For $z\in\mathbb B(o,16n)$ put $h=\dist(z,V)\le16n$ and choose a nearest vertex $a$. Use $N=16n$ and $R=h$, so $a\in B(o,2N)$. If $h\ge C L_N$, increase $C$ so that $J_N/h\le1/C<1/8$. With $e=(z-a)/h$, each exit vertex $u$ avoids $\mathbb B(z,h)$ and hence
\[
 \frac{u-a}{h}\cdot e\le\frac{|u-a|^2}{2h^2}
 \le\frac{(1+J_N/h)^2}{2}<\frac34.
\]
This contradicts the cap conclusion. Since $L_{16n}\le C_\kappa L_n$, the result follows.
\end{proof}

We enlarge $N(o)$, if necessary, so that \eqref{eq:m-3-13} holds for $n\ge N(o)$.

\begin{proposition}[Stopped-path approximation]\label{prop:green-approximation}
Assume $\mathrm{(A)}$ and $\mathrm{(G2)}$.
There exist a deterministic modulus $e_n\downarrow0$ and a constant
$n_0<\infty$, depending only on the constants and modulus in these hypotheses,
such that the following holds for $n\ge N(o)\vee n_0$. Let $n^{1/3}\le R\le n$, $z\in\R^3$, $B(z,32R)\subset B(o,8n)$ and $x\in B(z,2^{-12}R)$. The walk and a standard Brownian motion $W$, both started at $x$, can be coupled so that
\begin{equation}\label{eq:brownian-curve-approximation}
 \PP_{\rm coup}\!\left\{
 d_{\rm u}\bigl(X[0,\tau_{B(z,6R)}],W[0,\tau^{\rm B}_{\mathbb B(z,6R)}]\bigr)
 >Re_n\right\}
 \le e_n,
\end{equation}
where $\tau_U^{\rm B}=\inf\{t\ge0:W_t\notin U\}$.
\end{proposition}
\begin{proof}
Fix $0<\eta<1/10$, set $N=4n$ and $\ell=\eta R$, and write $W_1$
for the Wasserstein distance with Euclidean cost. For $a\in B(z,8R)$ we have
$a\in B(o,2N)$ and $\ell/L_N\ge\eta n^{1/3}/L_{4n}\to\infty$.
By \Cref{lem:green-filling},
\[
 w_n=w_n(\eta):=\sup W_1(\mu_{a,\ell},\sigma)\longrightarrow0
 \qquad\text{for each fixed }\eta,
\]
where the supremum is over the admissible data, including $a$.
Indeed, by $\mathrm{(A)}$ the rescaled exit laws are eventually supported
on the closed ball of radius two, on which $W_1$ metrizes weak convergence.

Starting both paths at $x$, we consider successive exits from
balls of radius $\ell$ centred at their respective current
positions. At each step, couple the increments optimally and
sample the paths up to the next exits conditional on the exit
points. Continue until the sum of the distances between the
paired increments exceeds $\ell$ or the Brownian exit point
leaves $\mathbb B(z,7R)$. Before this step, the random walk
is started in $B(z,8R)$. Since the successive Brownian exit points form a random walk with increments uniformly distributed on the sphere
of radius $\ell$, the expected number of steps before
leaving $\mathbb B(z,7R)$ is at most $C(R/\ell)^2$.
Since the conditional expected distance between the paired
increments is at most $\ell w_n$, Markov's inequality shows
that their sum exceeds $\ell$ with probability at most
$C\eta^{-2}w_n$. Otherwise, by linearly reparametrizing
the successive excursions, the two paths stay within
$3\ell+J_N$ of each other. After stopping the coupling,
continue both paths according to their respective laws.

Rescale space by $R^{-1}$ about $z$ and Brownian time by
$R^{-2}$, and put $\delta=(3\ell+2J_N)/R$. Under the above
time change, the exit times of both paths from the ball
of radius $6$ lie between the Brownian hitting times
$T_-$ and $T_+$ of the spheres of radii $6-2\delta$
and $6+2\delta$, respectively. By the strong Markov
property, $\EE(T_+-T_-)\le C\delta$. Doob's inequality gives
\[
 \PP\left(\sup_{T_-\le s\le T_+}|W_s-W_{T_-}|
 >\delta^{1/3}\right)\le C\delta^{1/3}.
\]
Reparametrizing the two paths linearly from $T_-$ to their
respective exit times, we obtain a distance at most
$CR\delta^{1/3}$ in $d_{\rm u}$, in the original coordinates,
except with probability at most
$C(\eta^{-2}w_n+\delta^{1/3})$.

Given $\epsilon>0$, by choosing first $\eta$ small and then $n$ large,
we can make both
$C\delta^{1/3}$ and $C(\eta^{-2}w_n+\delta^{1/3})$ smaller
than $\epsilon$, uniformly in $R,z,x$. A diagonal argument
yields the desired sequence $e_n\downarrow0$, which we may
take to satisfy $e_n\ge L_{4n}n^{-1/3}$.
\end{proof}

\subsection{Brownian recovery}

We use the translated domain $D_0=D-a$ from \Cref{subsec:main-results}, and write $D$ for $D_0$ throughout this section. Set
\[
 \iota_n(v)=\frac{v-o}{n},\qquad V_n=\iota_n(V),\qquad D_n=\iota_n(\mathcal D_n),
\]
where $\mathcal D_n$ is the component of $o$ in the graph induced by $V\cap(o+nD)$. Let $P_n$ be the transition matrix in these coordinates, and put $B_n(x,r)=V_n\cap\mathbb B(x,r)$. 

The main result in this section is the following.

\begin{proposition}[Brownian recovery]\label{lem:radial-recovery}\label{thm:K-plus-BLS}
Assume $\mathrm{(A)}$ and $\mathrm{(G)}$. Let $x_n\in\mathcal D_n$ satisfy $\iota_n(x_n)\to x\in D$. For each fixed $\lambda\in[0,1]$, every subsequential limit $K$ of the rescaled random-walk loop-catcher ranges belongs to $\mathfrak C_{D,x}$ and satisfies
\begin{equation}\label{eq:radial-recovery}
 \mathcal D_\lambda^D(K)\stackrel d=W^x[0,\tau_D^{\mathrm B}].
\end{equation}
The set $K$ can be coupled with the stopped Brownian motion so that $K\subset W^x[0,\tau_D^{\mathrm B}]$.
\end{proposition}

We first deduce \Cref{thm:lerw-universality} from Proposition~\ref{thm:K-plus-BLS}.

\begin{proof}[Proof of \Cref{thm:lerw-universality}]
Compactness and \Cref{lem:radial-recovery} show that every subsequential limit satisfies \eqref{eq:radial-recovery}.
The uniqueness in \Cref{thm:characterization} gives convergence to $\nu_{D,x}^\lambda$, jointly with the terminal vertex.

For $\lambda=1$, the limiting range is a simple arc by \Cref{thm:characterization,lem:reference-simple}.
After passing to a further subsequence, \Cref{prop:green-approximation} and the exterior cone condition give a joint coupling in which the underlying stopped random walks converge to stopped Brownian motion up to increasing reparametrization.
Note that the Brownian path $W^x[0,\tau_D^{\mathrm B}]$ has no triple points \cite{DEKT}.
Since the LERW vertices occur in order along the random walk, \Cref{lem:order} gives the convergence in $d_{\rm u}$.
\end{proof}

The next lemma upgrades the Hausdorff convergence above to convergence in $d_{\rm u}$, which will also be used in \Cref{sec:ust-universality}.

\begin{lemma}[Convergence as oriented curves]\label{lem:order}
Let $w_n,w:[0,T]\to\R^3$ be continuous paths with $w_n\to w$ uniformly, and suppose that $w$ has no point attained at three distinct times. Let $\eta_n$ be polygonal paths whose ordered vertices are $w_n(t_{n,0}),\ldots,w_n(t_{n,k_n})$ for increasing times $t_{n,j}$, and whose maximal edge lengths tend to zero. If their ranges converge in Hausdorff distance to a simple arc $K$ with distinct endpoints $u,v$, and their initial and terminal vertices converge to $u,v$, respectively, then $\eta_n$ converge in $d_{\rm u}$ to $K$. Their subpaths with converging endpoints also converge to the corresponding subarcs, uniformly in the choice of endpoints. 
\end{lemma}
\begin{proof}
Let $\kappa:[0,1]\to K$ be a homeomorphism with $\kappa(0)=u$ and $\kappa(1)=v$, and extend $\kappa^{-1}$ to a continuous function $f:\R^3\to[0,1]$. Hausdorff convergence gives
\begin{equation}\label{eq:coordinate-error}
 \sup_{z\in\eta_n}|z-\kappa(f(z))|\longrightarrow0.
\end{equation}
We first show that $\max_{i\le j}\{f(w_n(t_{n,i}))-f(w_n(t_{n,j}))\}\to0$. Otherwise there are two ordered vertices with coordinate limits $b>a$. For $c\in(a,b)$, the path crosses level $c$ before, between and after these vertices, because its endpoint coordinates tend to zero and one. The vanishing edge lengths give three vertices whose coordinates tend to $c$. Along a subsequence the corresponding times satisfy
\[
 s_1\le t_b\le s_2\le t_a\le s_3,\qquad
 w(s_i)=\kappa(c),\quad w(t_b)=\kappa(b),\quad w(t_a)=\kappa(a).
\]
The distinct spatial values make all four inequalities strict, giving a triple point of $w$. Uniform continuity of $f$ extends this estimate to all ordered pairs of points on the polygonal path.

Parametrize $\eta_n$ on $[0,1]$. Adjust $f\circ\eta_n$ affinely at its endpoints and truncate to $[0,1]$, obtaining $f_n$ with endpoints zero and one and $\|f_n-f\circ\eta_n\|_\infty\to0$. With $b_n=\sup_{s\le t}(f_n(s)-f_n(t))\to0$, the running maximum $M_n(t)=\max_{s\le t}f_n(s)$ satisfies $0\le M_n-f_n\le b_n$. For $0<\epsilon_n<1$ with $\epsilon_n\downarrow0$,
\[
 \phi_n(t)=(1-\epsilon_n)M_n(t)+\epsilon_nt
\]
is an increasing homeomorphism. By \eqref{eq:coordinate-error}, $\sup_t|\eta_n(t)-\kappa(\phi_n(t))|\to0$. Restricting these time changes to subpaths gives the last assertion. 
\end{proof}

We now prove Proposition~\ref{thm:K-plus-BLS} using the hittability
estimates in \Cref{cor:all-prefix-annuli,thm:main-hittability}.

\subsection{Stopped random walks and domain approximation}\label{subsec:green-approximation}

For this subsection and the loop arguments below, choose a fixed
$C_D$ large enough to contain all the domain approximations and their
fixed enlargements in $B(o,8C_Dn)$, and write $J=J_{C_Dn}$.
In particular, $J/n\le L_{C_Dn}/n\to0$.

To pass the finite recovery identity to the limit, we need joint convergence of the stopped random walk and the loops intersecting the random-walk loop-catcher. We first apply \Cref{prop:green-approximation} to the walk stopped on leaving a fixed domain.

\begin{lemma}\label{lem:stopped-walk-limit}
Assume $\mathrm{(A)}$ and $\mathrm{(G2)}$. If $x_n\in\mathcal D_n$ and $\iota_n(x_n)\to x\in D$, the rescaled random walk stopped on leaving $\mathcal D_n$ converges in distribution to Brownian motion from $x$ stopped on leaving $D$, in the metric $d_{\rm u}$. Its terminal vertex converges jointly. The same assertion holds for the component containing $x_n$ in any fixed smooth subdomain of $D$ containing $x$.
\end{lemma}
\begin{proof}
Apply \Cref{prop:green-approximation} in an enclosing ball and couple the paths to converge uniformly after increasing time changes.
Compact segments before the exit time of the Brownian motion remain inside $D$, while the exterior cone condition gives immediate entrance into the open exterior after exit.
Thus the reparametrized exit times converge.
The jump bound $J/n\to0$ gives convergence of the stopped paths and terminal vertices.
Killing on the starting component agrees with killing on the full induced vertex set, and the same argument applies to a smooth subdomain.
\end{proof}

This proof also applies to a bounded open set $U$ whenever Brownian motion started at a point of $\partial U$ enters $\R^3\setminus\overline U$ immediately. In particular, it applies to the interiors of finite unions of closed cubes.

\begin{lemma}\label{lem:component}
Under $\mathrm{(A)}$ and $\mathrm{(G)}$, every compact $K\subset D$ satisfies $V\cap(o+nK)\subset\mathcal D_n$ for all sufficiently large $n$.
\end{lemma}
\begin{proof}
Apply the assumptions at scale $C_Dn$, with $C_D$ large enough to contain the sets below. Fix a ball $\mathbb B(z,16\rho)\Subset D$. By \Cref{lem:green-filling}, choose $w_n\in V$ with $|w_n-o-n(z+4\rho(1,0,0))|=O(L_{C_Dn})$. For large $n$, every $x\in V\cap(o+n\mathbb B(z,\rho))$ satisfies $2\rho n\le|x-w_n|\le6\rho n$, whereas every exit vertex $y$ from $U_n=V\cap(o+n\mathbb B(z,16\rho))$ satisfies $|y-w_n|\ge11\rho n$. The strong Markov property and $\mathrm{(G2)}$ give
\[
 g_{U_n}(x,w_n)=g(x,w_n)-\EE^x g(X_{\tau_{U_n}},w_n)
 \ge\frac1{\rho n}\left(\frac{\mathfrak g}{6}-\frac{\mathfrak g}{11}+o(1)\right)>0.
\]
Thus the vertices of the inner ball lie in one graph component of $U_n$. Cover $K$ by finitely many such balls and join their centres to $0$ by polygonal paths in $D$. Subdivision gives chains of overlapping inner balls whose enlarged balls remain in $D$. Choose overlaps containing open balls, so that each contains a vertex for large $n$ by \Cref{lem:green-filling}. The resulting graph paths connect every vertex in $V\cap(o+nK)$ to $o$ inside $o+nD$.
\end{proof}

We use Voronoi cell volumes to choose the holding times of the walk.
For $v\in V$, let
\begin{equation}\label{eq:voronoi-cell-volume}
 \operatorname{Vor}(v)=\{z\in\R^3:|z-v|\le |z-w|\text{ for every }w\in V\},
 \qquad m(v)=\operatorname{Leb}(\operatorname{Vor}(v)).
\end{equation}
Two distinct cells meet only on the bisector plane of their sites. Write
$m(A)=\sum_{v\in A}m(v)$ for $A\subset V$.

\begin{lemma}[Voronoi cell volumes]\label{lem:voronoi-volume}
Assume $\mathrm{(A)}$ and $\mathrm{(G2)}$. Every $m(v)$ is positive and finite.
For each fixed $M<\infty$, there is a constant $C_M$ such that, for all
sufficiently large $n$, with $L=L_{C_Mn}\asymp L_n$, every cell meeting
$\mathbb B(o,Mn)$ has diameter at most $C_ML$. Consequently,
\begin{equation}\label{eq:voronoi-volume-bounds}
 m(B(z,R))\le C_M(R+L)^3,\qquad
 m(B(z,R))\ge C_M^{-1}R^3\quad\text{if }R\ge C_ML,
\end{equation}
whenever $\mathbb B(z,R)\subset\mathbb B(o,Mn)$. Moreover,
\begin{equation}\label{eq:voronoi-measure-limit}
 m_n:=n^{-3}\sum_{v\in V}m(v)\delta_{(v-o)/n}\ \longrightarrow\ \operatorname{Leb}
 \quad\text{locally weakly on }\R^3.
\end{equation}
\end{lemma}
\begin{proof}
Local finiteness implies that each cell contains a ball of positive radius about its site and that every point has a nearest vertex.
By \Cref{lem:green-filling}, $\dist(z,V)=O((\log(2+|z-o|))^{\kappa_{\log}})$
as $|z-o|\to\infty$. Since $|z-v|=\dist(z,V)$ on $\operatorname{Vor}(v)$,
each cell is bounded.

By \Cref{lem:green-filling}, $\dist(z,V)\le h=CL_{C_Mn}=o(n)$ on $\mathbb B(o,(M+1)n)$.
If a cell meets $\mathbb B(o,Mn)$, its site $v$ lies within $h$ of that ball. If the cell reached distance $2h$ from $v$, convexity would give a point $z$ in the cell at that distance. For large $n$, this point lies in $\mathbb B(o,(M+1)n)$, contradicting $|z-v|=\dist(z,V)\le h$.
The union of the cells with sites in $B(z,R)$ therefore lies in $\mathbb B(z,R+2h)$ and contains
$\mathbb B(z,(R-2h)_+)$. Taking volumes gives
\eqref{eq:voronoi-volume-bounds}, after increasing $C_M$.

Let $f$ be continuous with compact support in $\mathbb B(0,M)$. For $z\in\operatorname{Vor}(v)$, compare $f((z-o)/n)$ with $f((v-o)/n)$. If either is nonzero, the cell meets $\mathbb B(o,Mn)$, so the two arguments differ by at most $2h/n$.
Uniform continuity and integration over these cells, whose rescaled union lies in $\mathbb B(0,M+1)$ for large $n$, give \eqref{eq:voronoi-measure-limit}.
\end{proof}

At each visit to $v$, give the random walk an independent exponential holding time of mean $m(v)/\pi(v)$. On a finite vertex set $E$, let $Y$ denote this continuous-time walk killed on leaving $E$. Its generator is
\begin{equation}\label{eq:holding-time-generator}
 (\mathcal L^{m,E} f)(v)=\frac1{m(v)}\sum_{w\in V}c(v,w)(f(w)-f(v)),
 \qquad v\in E,
\end{equation}
where $f=0$ outside $E$.

Write $\tau_E^m$ for the lifetime and
$q_t^{E,m}(v,w)=\PP^v(Y_t=w,\ t<\tau_E^m)/m(w)$.
Each visit to $w$ contributes mean occupation time $m(w)/\pi(w)$. Hence the Green density of $Y$ with respect to $m$ satisfies
\begin{equation}\label{eq:occupation-density}
 \int_0^\infty q_t^{E,m}(v,w)\,\dd t
 =\frac1{m(w)}\EE^v\!\int_0^{\tau_E^m}\one_{\{Y_t=w\}}\,\dd t
 =g_E(v,w).
\end{equation}
The jump chain is the original random walk killed on leaving $E$, so it has the same loop erasure and the same probabilities of hitting vertices before exit.

\subsection{Convergence of loop measures}

We use the continuous-time walk $Y$ from \Cref{subsec:green-approximation} to compare the random-walk and Brownian loop measures.

Let $H$ be a compact ball containing $\overline D$ and $D_n$ for all
sufficiently large $n$. Let $\K(H)$ be the space of nonempty compact subsets of $H$ with the Hausdorff metric $\Hd$. Let $\mu_n$
be the loop measure of $Y$ killed on leaving $\mathcal D_n$, with space
rescaled by $\iota_n$, and let $T$ denote the unscaled duration of a loop.
For every nonnegative functional $F$ invariant under a change of root, note that
\[
 \mu_n(F)=\sum_{x\in\mathcal D_n}\int_0^\infty
 \frac1t\EE^x\!\left[
 F(\iota_nY[0,t],t)\one_{\{Y_t=x,\ t<\tau^m_{\mathcal D_n}\}}
 \right]\dd t.
\]
On loops with at least one jump, $\mu_n$ is obtained from the
unrooted random-walk loop measure by assigning each visit to $v$
an independent exponential holding time of mean $m(v)/\pi(v)$.

Let $\mathscr U$ consist of $D$, the empty set, and the interiors of finite
unions of closed axis-aligned cubes with rational vertices, compactly
contained in $D$. This family is countable and closed under finite
intersections. Every open subset of $D$ is an increasing union of members
of $\mathscr U$.

\begin{lemma}[Heat kernel and exit-time estimates]\label{lem:heat-kernel-exit-times}\label{lem:green-clock-bounds}
Assume $\mathrm{(A)}$ and $\mathrm{(G)}$. Fix $M<\infty$. In the original
coordinates, for every $E\subset B(o,Mn)$ and all sufficiently large $n$,
\begin{equation}\label{eq:killed-return-green}
 \sup_{u,v\in E}q_t^{E,m}(u,v)\le C_Mn t^{-2},\qquad t>0.
\end{equation}
If $B(w,R)\subset B(o,Mn)$, $w\in V$ and $R\le Mn$, then, for
$L=L_{C_M'n}$ with $C_M'$ sufficiently large,
\begin{equation}\label{eq:mean-exit-green}
 \sup_{u\in B(w,R)}\EE^u\tau_{B(w,R)}^m
 \le C_M(R^2+n^{\delta_G}L^3).
\end{equation}
For every fixed $r>0$,
\begin{equation}\label{eq:short-exit-probability}
 \lim_{a\downarrow0}\limsup_{n\to\infty}
 \sup_{u\in B(o,Mn)}
 \PP^u\bigl(\tau_{B(u,rn)}^m\le an^2\bigr)=0.
\end{equation}
\end{lemma}
\begin{proof}
By (G1), symmetry and the Cauchy--Schwarz inequality, $g(u,v)\le Cn^{\delta_G}$ for
$u,v\in B(o,C_M'n)$. For $|u-v|\ge L$, (G2) gives
$g(u,v)\le C/|u-v|$. Sum $g_E(u,v)^2m(v)$ over $B(u,L)$ and then over
dyadic annuli about $u$. By \Cref{lem:voronoi-volume},
\[
 \sup_{u\in E}\sum_{v\in E}g_E(u,v)^2m(v)
 \le C_M(n^{2\delta_G}L^3+n)\le C_M'n.
\]
For $E=B(w,R)$ we have $\EE^u\tau_E^m=\sum_{v\in E}g_E(u,v)m(v)$.
Summing over $B(u,L)$ and the dyadic annuli gives \eqref{eq:mean-exit-green}.

Set $A_E=-\mathcal L^{m,E}$. This operator is positive and self-adjoint
on $\ell^2(E,m)$, and its inverse has kernel $g_E$.
Since $e^{-t\lambda}\le Ct^{-2}\lambda^{-2}$ for $\lambda>0$, the
spectral theorem bounds $q_t^{E,m}(u,u)$ by $Ct^{-2}\sum_v g_E(u,v)^2m(v)$.
Splitting the semigroup at $t/2$ and applying the Cauchy--Schwarz inequality gives
\eqref{eq:killed-return-green} for all $u,v$.

For $n^{1/3}\le s\le Cn$, \eqref{eq:m-3-8} gives
$g_{B(u,s)}(u,v)\ge c/s$ for $v\in B(u,s/2)$. This inner ball has
$m$-mass at least $cs^3$ by \Cref{lem:voronoi-volume}, so
$\EE^u\tau^m_{B(u,s)}\ge cs^2$. By \eqref{eq:mean-exit-green} and the
strong Markov property, $\EE^u[(\tau^m_{B(u,s)})^2]\le Cs^4$.
The Paley--Zygmund inequality now gives $c_0,c_1>0$ such that
\[
 \PP^u(\tau^m_{B(u,s)}\ge c_0s^2)\ge c_1.
\]
Fix an integer $k$ and set $s=rn/(2k)$. Start the random walk at $u\in B(o,Mn)$
and centre a ball of radius $s$ at $u$. At each exit, centre the next ball
at the exit point. For all sufficiently large $n$, (A) bounds each jump
up to the first $k$ exits by less than $s$. The first $k$ balls therefore
lie in $B(o,(M+2r)n)$, and the walk must exit at least $k$ of them to
travel distance $rn$. Given the path up to each exit, the next exit takes
at least $c_0s^2$ with probability at least $c_1$. The number of the first $k$
balls in which the walk spends at least $c_0s^2$ thus stochastically
dominates a binomial variable with parameters $k,c_1$.
For $a<c r^2/k$, the probability that the first $k$ exits take at most
$an^2$ is at most $e^{-c'k}$. First taking $n\to\infty$, then
$a\downarrow0$, and finally $k\to\infty$ proves
\eqref{eq:short-exit-probability}.
\end{proof}

\begin{lemma}[Loop durations]\label{lem:tails}
Assume $\mathrm{(A)}$ and $\mathrm{(G)}$. For each $r>0$,
\begin{align}
 \lim_{a\downarrow0}\limsup_{n\to\infty}
 \mu_n\{\diam\ell\ge r,\ T<an^2\}&=0,
 \label{eq:short-tail}\\
 \limsup_{n\to\infty}\mu_n\{T>bn^2\}&\le Cb^{-2},\qquad b>0.
 \label{eq:long-tail}
\end{align}
For Brownian loops in $D$, the mass of loops of diameter at least $r$ and
duration less than $a$ tends to zero as $a\downarrow0$, and the mass of
loops of duration greater than $b$ tends to zero as $b\uparrow\infty$.
\end{lemma}
\begin{proof}
Integrating \eqref{eq:killed-return-green} over $t>bn^2$ in the formula
for $\mu_n$ and summing over the root gives, since $m(\mathcal D_n)\le Cn^3$,
\[
 \mu_n\{T>bn^2\}
 \le Cn^4\int_{bn^2}^\infty t^{-3}\dd t\le Cb^{-2}.
\]

For the short-duration bound, fix $0<r\le\diam H$ and a large constant $K$, and set $h=rn/(20K)$.
Cover $\mathcal D_n$ by $O_{D,r}(1)$ balls $B(z,h)$ with centres in $V$.
Take a loop of diameter at least $rn$ and choose a ball in the cover that meets it.
The loop visits both
$A=\mathcal D_n\cap B(z,h)$ and $S=V\setminus B(z,Kh)$, since
$2Kh<rn$. Let $N_A$ be the number of its excursions from $A$ that reach $S$ before
returning to $A$. For every nonnegative $F$ invariant under changes
of root and supported on loops with at least one jump, rooting the
loop at the start of each such excursion gives
\[
 \mu_n(N_AF)=\sum_{x\in A}\sum_{\omega:x\to x}
 p(\omega)\EE_{\omega}\!\left[
 \one_{\{T_S(\omega)<T_A^+(\omega)\}}F\right],
\]
where the inner sum runs over jump sequences $\omega=(x_0,\ldots,x_k)$
in $\mathcal D_n$ with $x_0=x_k=x$ and $k\ge1$,
$p(\omega)=\prod_{j=0}^{k-1}p(x_j,x_{j+1})$, and $\EE_\omega$ is expectation
over the independent holding times given $\omega$.

By \eqref{eq:m-3-19}, $\capacity(A)\le Ch$. The last-exit identity then
gives $\sup_{y\in\partial^+B(z,Kh)}\PP^y(T_A<\infty)\le1/2$ if $K$
is chosen sufficiently large. Applying the strong Markov property at $T_S$ gives
\begin{equation}\label{eq:loop-excursion-capacity}
 \sum_{x\in A}\pi(x)\PP^x(T_S<T_A^+)
 \le2\sum_{x\in A}\pi(x)\PP^x(T_A^+=\infty)
 =2\capacity(A)\le Ch.
\end{equation}
Let $y$ be the first vertex of the excursion in $S$, and let $w$ be the
first vertex in $B(z,Kh/2)$ visited after $y$. The loop must visit this
inner ball before returning to $x$. By (A), the jump into the ball has
length $o(h)$, so $|w-x|\ge ch$. Summing the weights of all paths from
$w$ to $x$ over all numbers of jumps gives $\pi(x)g(w,x)\le C\pi(x)/h$.
From $y$ to $w$ the walk travels at least $ch$. Fix $M$ so that all
possible $y$ lie in $B(o,Mn)$ for large $n$, and let $\varepsilon_n(a)$
be the supremum over $y\in B(o,Mn)$ of the probability that the walk
travels distance $ch$ from $y$ within time $an^2$. Since $h=rn/(20K)$,
\eqref{eq:short-exit-probability} gives
$\lim_{a\downarrow0}\limsup_n\varepsilon_n(a)=0$.
If $T<an^2$, the random walk takes time less than $an^2$ from $y$ to $w$. Imposing the
time bound only between these two visits and applying the strong Markov
property at both, we bound the mass of such loops visiting $A$ and $S$ by
\[
 \frac{C\varepsilon_n(a)}h
 \sum_{x\in A}\pi(x)\PP^x(T_S<T_A^+)
 \le C\varepsilon_n(a).
\]
Summing over the balls in the cover proves \eqref{eq:short-tail}.
For Brownian loops, integrate \eqref{eq:brownian-loop-measure} over $t>b$
using the free heat kernel bound $Ct^{-3/2}$. For $t<a$, a free Brownian
bridge of duration $t$ has diameter at least $r$ with probability at most
$C e^{-cr^2/t}$, which gives the short-duration estimate.
\end{proof}

\begin{proposition}[Convergence and coupling of large loops]\label{cor:matching}
Assume $\mathrm{(A)}$ and $\mathrm{(G)}$. Let $r>0$ satisfy
$\mu_D^{\mathrm{bl}}\{\diam\ell=r\}=0$. Restrict $\mu_n$ to loops of
diameter at least $r$ and take their vertex ranges. The resulting finite
measures on $\K(H)$ converge weakly to the Brownian loop-range measure
in $D$ with the same restriction. For any fixed finite intensity, the two
soups can be coupled so that, for each $\epsilon>0$, with probability
tending to one, there is a bijection between their loops of diameter at
least $r$ under which paired ranges are at Hausdorff distance at most
$\epsilon$. This coupling can be constructed independently of a given auxiliary random variable. Moreover, for every $r>0$,
\begin{equation}\label{eq:collar}
 \lim_{\eta\downarrow0}\limsup_{n\to\infty}
 \mu_n\{\diam\ell\ge r,\ \dist(\ell,\partial D)\le\eta\}=0.
\end{equation}
\end{proposition}
\begin{proof}
Fix a nonempty $U\in\mathscr U$ and put $E_n=D_n\cap U$.
Write $A_n=A_{o+nE_n}$ in rescaled spatial coordinates and set
$K_n=n^{-2}A_n^{-1}$. By \Cref{lem:component,lem:voronoi-volume}
and $|\partial U|=0$, $m_{n,U}=\one_{E_n}m_n\Rightarrow\one_U\dd x$.
For $x_n,y_n\in E_n$ tending to distinct $x,y\in U$, the Green kernels
with respect to $m_{n,U}$ and Lebesgue measure satisfy
\begin{equation}\label{eq:trace-killed-green-limit}
 k_n(x_n,y_n)=n g_{o+nE_n}(o+nx_n,o+ny_n)
 \longrightarrow k(x,y)=2\pi\gconst G_U(x,y),
\end{equation}
where $G_U$ is the Green density of standard Brownian motion.
Indeed, apply (G2) and \Cref{lem:stopped-walk-limit} to
$g_E(v,w)=g(v,w)-\EE^v[g(X_{\tau_E},w)]$ with $E=o+nE_n$.
When $y$ stays in a compact subset of $U$, $y_n$ stays a positive distance from the rescaled exit vertices, so the rescaled Green function at exit is bounded. For $U\in\mathscr U$ formed from cubes, the exit points converge by the boundary regularity used in \Cref{lem:stopped-walk-limit}. The convergence in \eqref{eq:trace-killed-green-limit} is
uniform on compact subsets of $U^2$ away from the diagonal.

Write $K$ for the operator with kernel $k$ on $L^2(U,\dd x)$.
For $L=L_{C_Dn}$, summing over dyadic annuli as in the proof of
\Cref{lem:heat-kernel-exit-times} gives
\begin{equation}\label{eq:trace-kernel-diagonal}
 \sup_x\int_{|x-y|\le\epsilon}k_n(x,y)^2\,
 m_{n,U}(\dd y)
 \le C\epsilon+C n^{2\delta_G-1}L^3.
\end{equation}
For the Brownian kernel, $\sup_x\int_{|x-y|\le\epsilon}k(x,y)^2\,\dd y\le C\epsilon$. The integrals of
$k_n(x,\cdot)^2$ and $k(x,\cdot)^2$ over $U$ are uniformly bounded.
Thus the integral of $k_n^2$ over a strip $S\times U$ along the boundary
is at most $C m_{n,U}(S)$, and the bound for $k$ is $C|S|$. By symmetry
the same bounds hold on $U\times S$.
Let $K_{n,\delta}$ and $K_\delta$ be the operators obtained by
multiplying $k_n$ and $k$ by the same continuous cutoff taking values in $[0,1]$.
The cutoff vanishes within distance $\delta$ of the diagonal or
$\partial(U^2)$ and equals one at distance at least $2\delta$ from both.
For fixed $\delta$, the products of $j$ kernels
in the trace integrals converge uniformly, and the product measures
converge weakly. 
By \eqref{eq:trace-kernel-diagonal} and $|\partial U|=0$, $\lim_{\delta\downarrow0}\limsup_{n\to\infty}\|K_n-K_{n,\delta}\|_{\rm HS}=0$ and $\|K-K_\delta\|_{\rm HS}\to0$ as $\delta\downarrow0$.
Let $M$ be a common bound on the Hilbert--Schmidt norms of these operators and of $K_n,K$.
Expanding $K_n^j-K_{n,\delta}^j$ and applying Cauchy--Schwarz gives
\[ \big|\Tr(K_n^j)-\Tr(K_{n,\delta}^j)\big|\le j M^{j-1}\|K_n-K_{n,\delta}\|_{\rm HS}. \]
The same bound holds for $K$ and $K_\delta$. Taking $n\to\infty$ and then $\delta\downarrow0$ gives
\begin{equation}\label{eq:trace-green-powers}
 \Tr(K_n^j)\longrightarrow\Tr(K^j),\qquad j\ge2.
\end{equation}

For $0<a<b$, define $F_{a,b}(0)=0$ and
\[
 F_{a,b}(u)=\int_a^b e^{-s/u}\,\frac{\dd s}{s},\qquad u>0.
\]
The spectra of $K_n,K$ lie in a common compact interval.
The function $F_{a,b}(u)/u^2$ extends continuously to zero.
Since one can approximate it uniformly by polynomials on this interval,
by \eqref{eq:trace-green-powers} and the uniform bound on
$\Tr(K_n^2)$, we obtain $\Tr F_{a,b}(K_n)\to\Tr F_{a,b}(K)$.

Let $\nu_n,\nu$ be the loop measures restricted to durations
$a\le T/n^2\le b$ and $a\le2\pi\gconst T_{\mathrm B}\le b$,
respectively, where $T_{\mathrm B}$ denotes Brownian loop duration.
For loops contained in $U$, integration over roots gives the trace of
the killed semigroup. Integrating $\Tr(e^{-sK_n^{-1}})$ against
$\dd s/s$ from $a$ to $b$, and using the Brownian formula in $U$, gives
\[
 \nu_n(\mathcal O_U)=\Tr F_{a,b}(K_n)
 \longrightarrow\Tr F_{a,b}(K)=\nu(\mathcal O_U),
 \qquad\mathcal O_U=\{K\in\K(H):K\subset U\}.
\]
Taking $U=D$ gives convergence of total masses. Let $\nu_*$ be a weak
subsequential limit on $\K(H)$. For $V\in\mathscr U$ with
$\overline V\subset U$, apply the Portmanteau theorem to the open set
$\mathcal O_U$ and the closed set $\{K:K\subset\overline V\}$ to get
$\nu(\mathcal O_V)\le\nu_*(\mathcal O_U)\le\nu(\mathcal O_U)$.
Exhausting $U$ by such $V$ gives $\nu_*(\mathcal O_U)=\nu(\mathcal O_U)$.
In particular $\nu_*$ has full mass on $\mathcal O_D$.
The events $\mathcal O_V$, $V\in\mathscr U$, form a determining
$\pi$-system there, since for every open $U\subset D$, $\mathcal O_U$
is the union of the $\mathcal O_V$ with $\overline V\subset U$.
Hence $\nu_n\Rightarrow\nu$.

The assumption on $r$ gives $\nu\{K:\diam K=r\}=0$, so convergence
holds after restriction to $\diam K\ge r$. Let $a\downarrow0$ and
$b\uparrow\infty$ and apply \Cref{lem:tails} to remove the duration
restrictions. On loops of positive diameter, integration over the
holding times gives the original random-walk loop-range measure. The asserted coupling then follows from Skorokhod's representation theorem.

For \eqref{eq:collar}, choose $0<r'<r$ with
$\mu_D^{\mathrm{bl}}\{\diam\ell=r'\}=0$. After restriction to
$\{\diam\ell\ge r'\}$, the Portmanteau theorem bounds the limsup by
the Brownian loop measure of the closed set
$\{K:\diam K\ge r,\ \dist(K,\partial D)\le\eta\}$.
This measure tends to zero as $\eta\downarrow0$, since it is finite
and every loop in $D$ has positive distance from $\partial D$.
\end{proof}

\begin{corollary}[Restriction to subdomains]\label{cor:restriction}
Let $U\subset D$ be open with $|\partial U|=0$, and suppose that Brownian
motion started at any point of $\partial U$ enters
$\R^3\setminus\overline U$ immediately. For every $r>0$ with
$\mu_D^{\mathrm{bl}}\{\diam\ell=r\}=0$, the weak convergence in
\Cref{cor:matching} holds after restriction to loops contained in $U$.
In particular, this applies to the fixed smooth subdomains used in finitely many steps of Wilson's algorithm.
\end{corollary}
\begin{proof}
Every $K\in\partial\mathcal O_U$ lies in $\overline U$ and meets
$\partial U$. Since $|\partial U|=0$, roots on $\partial U$ contribute
zero loop mass. A Brownian bridge from an interior root that hits
$\partial U$ enters $\R^3\setminus\overline U$ immediately.
Thus $\mathcal O_U$ is a continuity set, and the restrictions of the range measures to $\mathcal O_U$ converge weakly.
\end{proof}

\subsection{Adding loops to convergent random sets}\label{subsec:decoration-stability}

Let $X$ be the rescaled jump chain with transition matrix $P_n$.
Let $U_0\Subset U_1\Subset D$ be open, and let $A_n\subset D_n$ be a
random set independent of the random-walk loop soup $\mathcal L_n$ of
fixed finite intensity $\lambda\ge0$. As in the previous subsection, assign independent exponential holding times to the visits of each loop, with mean $m(v)/\pi(v)$ at the original vertex $v$. For $s,L,q>0$, define
\[
 E_n(s,L,q)=\left\{\sup_{\substack{z\in U_1\cap V_n\\
 \dist(z,A_n)\le2s}}
 \PP^z\{X[0,\tau_{B_n(z,L)}]\cap A_n=\varnothing\}\le q\right\}.
\]
Here $\PP^z$ is the law of $X$ with $A_n$ fixed. Put
$A^{+r}=\{z:\dist(z,A)<r\}$. For fixed $L>0$, applying
\eqref{eq:mean-exit-green} to $B(o+nz,Ln)$ gives
\[
 \sup_{z\in U_1\cap V_n}
 \EE^{o+nz}\tau^m_{B(o+nz,Ln)}\le CL^2n^2
\]
for all sufficiently large $n$.

\begin{lemma}[Loops that come close to $A_n$ without hitting it]\label{lem:near-miss}
Fix $0<a<b$, $0<s<L$, and $U_0^{+3L}\Subset U_1$.
On $E_n(s,L,q)$, the $\mu_n$-mass of loops $\ell\subset U_0$ with
$T/n^2\in[a,b]$, $\dist(\ell,A_n)\le s$ and $\ell\cap A_n=\varnothing$
is at most
\begin{equation}\label{eq:near-miss}
 C_{a,b,U_0,U_1}(q+L^2/a)+o_n(1),
\end{equation}
as $n\to\infty$ with $s,L,q$ fixed.
\end{lemma}
\begin{proof}
Condition on $A_n$. Fix a root $x\in\mathcal D_n$ and a duration
$t\in[an^2,bn^2]$. By reversibility, it suffices to bound twice the probability of a return to $x$ at time $t$ along a loop as in the lemma that comes within $ns$ of $o+nA_n$ by time $t/2$.
Let $\sigma$ be the first time $Y$ visits a vertex $v\in o+nU_0$
within distance $ns$ of $o+nA_n$. On $\{\sigma\le t/2\}$, stop $Y$
when it exits $B(v,Ln)$ or at time $\sigma+t/4$, whichever comes first.
On $E_n(s,L,q)$, the probability from $v$ of exiting the ball without
hitting $o+nA_n$ is at most $q$. By the mean exit time estimate and
Markov's inequality, the probability that $Y$ stays in the ball for
$t/4$ is at most $CL^2/a$.

Write $\theta$ for this stopping time. Since $t-\theta\ge t/4$,
\eqref{eq:killed-return-green} bounds
$q_{t-\theta}^{\mathcal D_n,m}(Y_\theta,x)$ by $C_an^{-3}$.
By the strong Markov property, the probability that $Y$ follows
such a loop and returns to $x$ at time $t$ is at most
$2(q+CL^2/a)C_an^{-3}m(x)$. Sum over $x$, using
$m(\mathcal D_n)\le Cn^3$, and integrate $\dd t/t$ over
$[an^2,bn^2]$ to obtain \eqref{eq:near-miss}.
\end{proof}

By local hittability we mean that for every open $U_1\Subset D$ there are
$s_j,L_j,q_j\downarrow0$ with $s_j<L_j$ such that
$\lim_{j\to\infty}\limsup_{n\to\infty}\PP(E_n(s_j,L_j,q_j)^c)=0$.

For a compact set $A$, let $\mathcal D_\lambda(A)=\mathcal D_\lambda^D(A)$ be the closure of its union with all loops of an independent Brownian loop soup of intensity $\lambda$ that intersect $A$, as in \eqref{eq:decoration}. Let $\mathcal D_\lambda^n(A_n)$ be the analogous discrete set, with intersections tested before interpolation.

\begin{proposition}[Convergence after adding loops]\label{thm:decoration}
Suppose $A_n\to A$ in Hausdorff distance. Suppose the loop soups admit the coupling in \Cref{cor:matching}, and that, for every $r>0$,
\begin{equation}\label{eq:no-miss}
 \lim_{s\downarrow0}\limsup_{n\to\infty}\PP\bigl(\exists\ell\in\mathcal L_n:
 \diam\ell\ge r,\ \dist(\ell,A_n)\le s,\ \ell\cap A_n=\varnothing\bigr)=0.
\end{equation}
Then
\[
 (A_n,\mathcal D_\lambda^n(A_n))\Rightarrow(A,\mathcal D_\lambda(A)).
\]
If $(A_n,Z_n)\Rightarrow(A,Z)$, where $Z_n,Z$ take values in a
Polish space, and the loop soups are independent of the corresponding
pairs, then
\[
 (A_n,\mathcal D_\lambda^n(A_n),Z_n)
 \Rightarrow (A,\mathcal D_\lambda(A),Z).
\]
Local hittability estimates, \Cref{lem:tails,lem:near-miss} and \eqref{eq:collar} imply \eqref{eq:no-miss}.
\end{proposition}
\begin{proof}
Keep all loops of diameter at least $r$, where $r>0$ is a continuity cutoff in \Cref{cor:matching}.
By Skorokhod's representation theorem, we may assume that
$(A_n,Z_n)\to(A,Z)$ almost surely, taking $Z_n=Z$ constant for the
first assertion. We couple the loop ranges as in \Cref{cor:matching},
independently of these pairs.
If paired loop ranges and $A_n,A$ are within Hausdorff distance $\rho$, every Brownian loop meeting $A$ has its paired random-walk loop come within distance $2\rho$ of $A_n$. By \eqref{eq:no-miss}, these random-walk loops meet $A_n$ with probability tending to one.
Conversely, if a random-walk loop meets $A_n$, its paired Brownian loop comes within distance $2\rho$ of $A$.
Conditional on $A$, the finite mass of loops approaching $A$ but avoiding it tends to zero with $\rho$, since disjoint compact sets have positive distance.
Thus, with probability tending to one, the pairing matches the loops meeting $A_n$ with those meeting $A$.

Discarding the added loops of diameter below $r$ changes Hausdorff distance by at most $r+J/n$, which vanishes as $n\to\infty$ and then $r\downarrow0$.

For the last assertion, fix $r>0$. By \eqref{eq:collar} and
\Cref{lem:tails}, we can discard an arbitrarily small mass of loops of
diameter at least $r$ so that the remaining discrete loops lie in
$U_0\Subset D$ and have $an^2\le T\le bn^2$. Keep $U_0,a,b$ fixed,
choose $U_0\Subset U_1\Subset D$, and apply \Cref{lem:near-miss} on
$E_n(s,L,q)$. Local hittability lets us take $s,L,q$ so that
$q+L^2/a$ and $\limsup_n\PP(E_n(s,L,q)^c)$ tend to zero.
The Poisson bound $\PP(N\ge1)\le\EE N$ gives \eqref{eq:no-miss}
after the initial mass error tends to zero.
\end{proof}

\Cref{thm:decoration} and the Poisson avoidance formula give the following corollary.

\begin{corollary}\label{cor:recovery}
Under the hypotheses of \Cref{thm:decoration}, if $\mathcal D_\lambda^n(A_n)\stackrel d=R_n$ and $R_n\Rightarrow R$, then $\mathcal D_\lambda(A)\stackrel d=R$. For every deterministic compact $F\subset\overline D$,
\[
 \EE\!\left[\one_{\{A\cap F=\varnothing\}}e^{-\lambda m_D(A,F)}\right]=\PP(R\cap F=\varnothing).
\]
\end{corollary}
\begin{proof}[Proof of \Cref{lem:radial-recovery}]
In the coupling of \Cref{prop:finite-probe}, the random-walk loop-catcher is connected and contained in the recovered stopped walk, with the same endpoints.
By \Cref{lem:stopped-walk-limit} and compactness, their joint limits satisfy $K\subset W^x[0,\tau_D^{\mathrm B}]$.
Thus $K\in\mathfrak C_{D,x}$, and the terminal vertices converge jointly to the unique point of $K\cap\partial D$.

For $\lambda=1$, \Cref{thm:main-hittability} gives local hittability.
For general $\lambda$, use the complete loop erasure near the starting point and the loop erasure of an initial segment of the random walk ending at each other vertex of the random-walk loop-catcher.
These paths lie in the random-walk loop-catcher by \Cref{lem:prefix-witness}.
The simultaneous estimate in \Cref{cor:all-prefix-annuli} and the covering by $O(\epsilon^{-6})$ balls in the proof of \Cref{thm:main-hittability} give local hittability uniformly over $\lambda\in[0,1]$.
Apply \Cref{thm:decoration,cor:recovery} to the interior vertices of the random-walk loop-catcher, using an independent random-walk loop soup, the coupling in \Cref{cor:matching} and the estimate in \Cref{lem:near-miss}.
Reinstating the terminal edge changes Hausdorff distance by at most $J/n$.
By finite recovery, $\mathcal D_\lambda^D(K)$ has the law of the stopped Brownian range, proving \eqref{eq:radial-recovery}.
\end{proof}

\section{Potential estimates and loop erasure}\label{sec:potential}\label{sec:m-sec2}
In this section, we collect the hitting and exit estimates,
which will be used in
Sections~\ref{sec:hittability} and~\ref{sec:ust-universality}.

\subsection{Chronological loop erasure}\label{subsec:chronological-loop-erasure}
For a finite vertex sequence $\omega=(\omega_0,\ldots,\omega_N)$, write
\begin{equation}\label{eq:m-2-3}
 \len\omega=N,\qquad \omega_{\mathrm{end}}=\omega_N,
 \qquad \omega[i,j]=(\omega_i,\ldots,\omega_j).
\end{equation}
The concatenation $\alpha\oplus\beta$ includes their common endpoint once, whereas $\alpha\app\beta$ lists all vertices of $\alpha$ and then all vertices of $\beta$. A \emph{simple sequence} has distinct vertices. For such a sequence $\lambda$, $\Res_A(\lambda)$ is the subsequence of vertices in $A$, in their original order. Discrete intersections concern vertex sets. Among finitely many candidates, we choose vertices lexicographically and vertex sequences first by length, then lexicographically.

The chronological loop erasure is defined by
\[
 s_0=0,\qquad u_j=\max\{k\in\{s_j,\ldots,N\}:\omega_k=\omega_{s_j}\},\qquad s_{j+1}=u_j+1.
\]
The first index $m$ with $u_m=N$ gives
\[
 \LE(\omega)=(\omega_{s_0},\ldots,\omega_{s_m}).
\]
The stack after step $k$ is $\LE(\omega[0,k])$. We record the following basic properties; see e.g.~\cite[Section~9.5]{LawlerLimic}.

\begin{lemma}\label{lem:stack}\label{lem:simple-prefix-splicing}\label{lem:restriction-stack}
The following three statements hold.
\begin{enumerate}
    \item If $\LE(\omega[0,k-1])=(v_0,\ldots,v_m)$, then
\[
 \LE(\omega[0,k])=
 \begin{cases}
 (v_0,\ldots,v_m,\omega_k),&\omega_k\notin\{v_0,\ldots,v_m\},\\
 (v_0,\ldots,v_j),&\omega_k=v_j.
 \end{cases}
\]
\item Let \(\Gamma=(\gamma_0,\ldots,\gamma_m)\) be a simple sequence and let \(\omega=(\omega_0,\ldots,\omega_N)\) be a path with \(\omega_0=\gamma_m\). If $\omega[1,N]\cap \Gamma\subset\{\gamma_m\}$, then $ \LE(\Gamma\oplus\omega)=\Gamma\oplus\LE(\omega)$.
\item Let \(A\subset V\), let \(\widehat\gamma\) be a finite simple graph path ending at \(v\in A\), and set \(\gamma=\Res_A(\widehat\gamma)\). Let \(Y=(Y_0,\ldots,Y_N)\) be a finite path such that \(Y_0=v\) and \(Y\subset A\). Then, for every \(0\le t\le N\),
\begin{equation}
 \Res_A\!\left(\LE(\widehat\gamma\oplus Y[0,t])\right)
 =\LE(\gamma\oplus Y[0,t]).
\label{eq:m-2-6}
\end{equation}
\end{enumerate}
\end{lemma}

For two independent random walks $X^1,X^2$, write their hitting and exit times as
\begin{equation}\label{eq:m-2-7}
 T_A^{(i)}=\inf\{k\ge0:X_k^i\in A\},\qquad
 \tau_U^{(i)}=\inf\{k\ge0:X_k^i\notin U\}.
\end{equation}
Write $\PPone^x,\EEone^x$ for probability and expectation under the law of $X^1$ and $\PPtwo^x$ for the law of $X^2$. For the walk from $o$ stopped on leaving $B(o,n)$, write
\begin{equation}\label{eq:m-2-8}
 \tau_n^{(1)}=\tau_{B(o,n)}^{(1)},\qquad
 \eta_n=\LE(X^1[0,\tau_n^{(1)}]).
\end{equation}

\subsection{Green functions and capacity}\label{subsec:green-consequences}
In the estimates at scale $n$ below, $J$ denotes $J_n\le L_n$.
Recall that $g_U(x,y)=\pi(y)^{-1}\EE^x\sum_{k<\tau_U}\one_{\{X_k=y\}}$ and $g=g_V$. The regularity scale is $L_n=(\log n)^{\kappa_{\log}}$, and $N_A(o)=N(o)$ is the threshold in the assumptions.

\begin{lemma}\label{lem:green-derived}
Assume $\mathrm{(A)}$ and $\mathrm{(G)}$. After increasing $C_G$ in \eqref{eq:green-diagonal} if necessary, we can choose $c_G>0$ and a deterministic $n_0<\infty$ such that the following bounds hold for $n\ge N_A(o)\vee n_0$. For $x,y\in B(o,16n)$,
\begin{equation}\label{eq:m-3-7}
 g(x,y)\le C_G/|x-y|\quad(|x-y|\ge L_n),\qquad
 g(x,y)\le C_Gn^{\delta_G}.
\end{equation}
If
\begin{equation}\label{eq:m-3-4}
 z\in V,\quad L_n\le R\le n,\qquad B(z,32R)\subset B(o,8n),
\end{equation}
then
\begin{equation}\label{eq:m-3-8}
 g_{B(z,16R)}(x,y)\ge c_G/R
 \quad\bigl(x\in B(z,R),\ y\in B(z,8R)\bigr),
\end{equation}
and
\begin{equation}\label{eq:killed-inner-comparison}
 g_{B(z,8R)}(x,y)\ge c_G/R
 \quad\bigl(x\in B(z,R/6),\ y\in B(z,5R)\bigr).
\end{equation}
All bounds are uniform in the displayed variables.
\end{lemma}

\begin{proof}
The upper bounds follow from $\mathrm{(G1)}$--$\mathrm{(G2)}$ and $g(x,y)^2\le g(x,x)g(y,y)$. For $F=B(z,AR)$, reversibility and the strong Markov identity of \cite[Proposition~1.6]{SznitmanOccupation} give
\begin{equation}\label{eq:pole-subtraction}
 g_F(x,y)=g(y,x)-\EE^y g(X_{\tau_F},x).
\end{equation}
If $|x-z|\le\alpha R$, $|y-z|\le\beta R$ and $|x-y|\ge L_n$, then $\mathrm{(G2)}$ bounds the right-hand side below by
\[
 \frac1R\left(\frac{\mathfrak g-\omega_{\rm G}(L_n)}{\alpha+\beta}
 -\frac{\mathfrak g+\omega_{\rm G}(L_n)}{A-\alpha}\right).
\]
For $(\alpha,\beta,A)=(1,8,16)$ and $(1/6,5,8)$, this is at least $c/R$ once $n$ is large. The local jump bound keeps the exit vertices in $B(o,16n)$. If $|x-y|<L_n$, stop the walk from $y$ on leaving $B(x,L_n)$. Its exit vertex $v\in F$ satisfies $L_n\le|v-x|\le2R$, so \eqref{eq:pole-subtraction} and $A-\alpha>2$ give $g_F(v,x)\ge c/R$. The strong Markov property yields the bound at $y$.
\end{proof}

For the rest of this subsection and the next two, we enlarge
$N_A(o)=N(o)$ if necessary so that $N_A(o)\ge n_0$ and assume
$n\ge N_A(o)$ in all estimates at scale $n$.

For a finite vertex set $U$, let
\begin{equation}\label{eq:m-3-10}
 \partial^+U=\{y\notin U:c(x,y)>0\text{ for some }x\in U\},\qquad
 \overline U=U\cup\partial^+U.
\end{equation}
Thus $\partial^+U$ is the outer vertex boundary of $U$. For a finite set $A\subset V$, its equilibrium measure and capacity are
\begin{equation}\label{eq:m-3-17}
 e_A(y)=\pi(y)\PP^y(T_A^+=\infty)\one_{\{y\in A\}},\qquad
 \capacity(A)=\sum_{y\in A}e_A(y).
\end{equation}
The next lemma is the last-exit decomposition, with its immediate capacity bound obtained from \eqref{eq:m-3-8}. See \cite[Proposition~4.6.4]{LawlerLimic} for the decomposition.

\begin{lemma}\label{lem:equilibrium-potential}
Assume Conditions \(\mathrm{(A)}\) and \(\mathrm{(G)}\). For every finite set \(A\subset V\) and every \(x\in V\),
\begin{equation}
 \PP^x(T_A<\infty)=\sum_{y\in A}g(x,y)e_A(y).
\label{eq:m-3-18}
\end{equation}
Moreover, if \(n\ge N_A(o)\), \(z\in V\), \(L_n\le r\le n\), and \(B(z,32r)\subset B(o,8n)\), then
\begin{equation}
 \capacity(B(z,r))\le C_{\mathrm{cap}}r,
 \qquad C_{\mathrm{cap}}:=c_G^{-1},
\label{eq:m-3-19}
\end{equation}
where \(c_G\) is the constant in the killed Green lower bound \eqref{eq:m-3-8}.
\end{lemma}

For finite $K\subset D\subset V$, the equilibrium measure and capacity for the walk killed on leaving $D$ are
\begin{equation}\label{eq:m-6-1}
 e_{K,D}(x)=\pi(x)\PP^x(\tau_D<T_K^+)\one_{\{x\in K\}},\qquad
 \capacity_D(K)=\sum_{x\in K}e_{K,D}(x).
\end{equation}
For finite signed measures $\mu,\nu$ on $D$, define
\begin{equation}\label{eq:m-6-2}
 \cE_D(\mu,\nu)=\sum_{x,y\in D}g_D(x,y)\mu(x)\nu(y),\qquad
 \cE_D(\mu)=\cE_D(\mu,\mu).
\end{equation}
We record the following basic facts from \cite[Propositions~1.8 and~1.9]{SznitmanOccupation}.

\begin{lemma}\label{lem:last-exit}\label{lem:energy-capacity}
For finite sets \(K\subset D\subset V\) and \(x\in D\),
\begin{equation}
 \PP^x(T_K<\tau_D)=\sum_{y\in K}g_D(x,y)e_{K,D}(y).
\label{eq:m-6-3}
\end{equation}
Furthermore, let \(\mu\) be a nonzero finite positive measure supported on \(K\). Then
\begin{equation}
 \capacity_D(K)\ge \frac{\mu(K)^2}{\cE_D(\mu)}.
\label{eq:m-6-4}
\end{equation}
\end{lemma}

\subsection{Hitting and exit estimates in annuli}
For distinct $v,w\in V$, put $e=(w-v)/|w-v|$ and define
\begin{equation}\label{eq:m-3-35}
 U_{\rm G}(v,\ell)=B(v,\ell/2),\qquad
 M_{\rm G}(v,\ell,e)=\{y\in\partial^+U_{\rm G}(v,\ell):e\cdot(y-v)\ge\ell/512\}.
\end{equation}
The next lemma controls the exit point of a walk conditioned to avoid an obstacle. For simple random walk on $\Z^3$, the corresponding geometric estimate is \cite[Claim~3.4]{SS}.

\begin{lemma}
\label{lem:green-pole-barrier}\label{rem:green-pole-bhp}
Assume Conditions \(\mathrm{(A)}\) and \(\mathrm{(G)}\). There exist constants \(b_{\mathrm G}>0\) and \(N_{\mathrm G}<\infty\) such that the following holds. Suppose that \(n\ge N_A(o)\vee N_{\mathrm G}\), \(v,w\in V\),
\begin{equation}
 256C_{\mathrm{fill}}L_n\le\ell\le n,
 \qquad
 B(v,16\ell)\subset B(o,8n),
\label{eq:m-3-36}
\end{equation}
and
\begin{equation}
 6\ell\le d(v,w)\le10\ell.
\label{eq:m-3-37}
\end{equation}
Let \(F\subset V\setminus\{v\}\) be finite and assume that
\begin{equation}
 g(y,w)\le g(v,w)
 \qquad(y\in F).
\label{eq:m-3-38}
\end{equation}
Set \(U=U_{\mathrm G}(v,\ell)\), \(M=M_{\mathrm G}(v,\ell,e)\), and
\begin{equation}
 A_{F,U}:=\{X[1,\tau_U]\cap F=\varnothing\}.
\label{eq:m-3-39}
\end{equation}
If \(\PP^v(A_{F,U})>0\), then
\begin{equation}
 \PP^v(X_{\tau_U}\in M\mid A_{F,U})\ge b_{\mathrm G}.
\label{eq:m-3-40}
\end{equation}
\end{lemma}

\begin{proof}

Put $h=g(\cdot,w)$ and $d_0=|v-w|$. The pole lies outside
$\overline U$, so $h$ is harmonic in $U$. For $y\in\partial^+U$,
$\ell/2\le|y-v|\le\ell/2+J$ and $5\ell\le|y-w|\le11\ell$.
If $y\notin M$, then
\[
 |y-w|^2-d_0^2=|y-v|^2-2d_0e\cdot(y-v)\ge c\ell^2.
\]
Consequently $|y-w|\ge d_0+c'\ell$, and (G2) gives constants
$\kappa,C>0$ such that
\[
 \sup_{\partial^+U\setminus M}h\le h(v)-\kappa/\ell,
 \qquad\sup_{\partial^+U}h\le C/\ell.
\]
Write $q=\PP^v(A_{F,U})$ and
$p=\PP^v(A_{F,U},X_{\tau_U}\in M)$.
Optional stopping at $T_F^+\wedge\tau_U$, using
\eqref{eq:m-3-38} on $F$, gives
\[
 h(v)\le h(v)(1-q)+(h(v)-\kappa/\ell)(q-p)+(C/\ell)p.
\]
Hence $\kappa q\le(\kappa+C)p$, as required.

\end{proof}

The last-exit formula \eqref{eq:m-6-3}, together with \eqref{eq:m-3-7} and \eqref{eq:killed-inner-comparison}, compares hitting probabilities from different points in the inner ball.

\begin{lemma}\label{lem:annular-hit-comparison}
Under $\mathrm{(A)}$ and $\mathrm{(G)}$, let $R\ge3L_n$ satisfy \eqref{eq:m-3-4}, and let $F\subset B(z,5R)\setminus B(z,R/3)$ be finite. For $u_F(x)=\PP^x(T_F<\tau_{B(z,8R)})$,
\begin{equation}\label{eq:annular-hit-comparison}
 \inf_{x\in B(z,R/6)}u_F(x)\ge c_{\rm hit}u_F(z),
 \qquad c_{\rm hit}>0.
\end{equation}
\end{lemma}

\subsection{Energy of a connected set}
The following energy bound, combined with \Cref{lem:energy-capacity},
will give the capacity estimate \eqref{eq:ust-small-capacity}
in \Cref{subsec:ust-approximation}.

\begin{lemma}\label{lem:connected-energy}
Assume Conditions \(\mathrm{(A)}\) and \(\mathrm{(G)}\). Let \(n\ge N_A(o)\), \(z\in V\), \(L_n\le R\le n\), \(B(z,32R)\subset B(o,8n)\), let \(D\) be finite, and let \(C\subset V\) be connected in $\cG$. Suppose that
\[
 C\subset B(z,4R)\subset D\subset B(o,8n)
\]
and
\begin{equation}
 \diam C\ge \rho,
 \qquad
 \rho\ge64L_n.
\label{eq:m-6-5}
\end{equation}
Then there exists a probability measure \(\nu_C\) supported on \(C\) such that
\begin{equation}
 \cE_D(\nu_C)
 \le C_{\mathrm{en}}\frac{n^{\delta_G}L_n+\log(2+\rho/L_n)}{\rho},
\label{eq:m-6-6}
\end{equation}
where \(C_{\mathrm{en}}<\infty\) depends only on the constants in Conditions \(\mathrm{(A)}\) and \(\mathrm{(G)}\).
\end{lemma}

\begin{proof}
Choose $x_0,x_1\in C$ with $|x_0-x_1|\ge\rho$ and a graph path $\gamma$ in $C$ joining them. Set $m=\lfloor\rho/(16L_n)\rfloor$. For $0\le j\le m$, let $z_j$ be the first vertex of $\gamma$ at distance at least $8jL_n$ from $x_0$. The local jump bound implies
\begin{equation}\label{eq:m-6-7}
 |z_i-z_j|\ge4(j-i)L_n\qquad(0\le i<j\le m).
\end{equation}
For $\nu_C=(m+1)^{-1}\sum_{j=0}^m\delta_{z_j}$, \Cref{lem:green-derived} gives
\begin{equation*}
\cE_D(\nu_C)\le\frac{C n^{\delta_G}}{m+1}+
 \frac{C}{(m+1)^2L_n}\sum_{k=1}^m\frac{m+1-k}{k}\le C\frac{n^{\delta_G}L_n+\log(2+\rho/L_n)}{\rho}.\qedhere
\end{equation*}
\end{proof}

\subsection{Boundary estimates}\label{subsec:boundary-control}
We finally provide estimates on the probability that a random walk started near the boundary reaches a macroscopic distance before leaving the domain, which will be used in \Cref{sec:ust-universality}.

\begin{definition}\label{def:polyhedral-domain}\label{def:domain}
For a bounded connected open set $D\subset\R^3$, $z_D\in D$ and $o\in V$, let $D_0=D-z_D$, $\mathcal U_n=o+nD_0$, and let $\mathcal D_n$ be the component of $o$ in the induced graph on $V\cap\mathcal U_n$. Write $\tau_{D,n}=\tau_{\mathcal D_n}$, $R_D=1+\sup_{y\in D}|y-z_D|$, and $n_D^\sharp=64R_Dn$. In this subsection set $J=J_{n_D^\sharp}$. For $x\in\mathcal D_n$ set $\eta_{D,n}^{x}=\LE(X[0,\tau_{D,n}])$ under $\PP^x$. Write $\eta_{D,n}=\eta_{D,n}^{o}$. For $u,v>0$ and a finite target $A\subset V$, define
\begin{equation}\label{eq:local-hittability-functional}
 H^{(n,D)}_{u,v}(A)=
 \sup_{\substack{y\in\mathcal D_n:\dist(y,A)\le u}}
 \PP^y\{X[0,\tau_{B(y,v)}]\cap A=\varnothing\}.
\end{equation}
The empty supremum is zero. Write $H^{(n)}_{u,v}$ for the same supremum with $y\in B(o,n)$.
\end{definition}

\begin{lemma}\label{lem:polyhedral-boundary-survival}
Assume $\mathrm{(A)}$ and $\mathrm{(G2)}$, and suppose that $D$ satisfies \eqref{eq:domain-cone}. There are constants $c_D,C_D,\theta_D>0$ such that, for all sufficiently large $n$, $(n_D^\sharp)^{1/2}\le r\le c_Dn$, $a>0$ and $x\in\mathcal D_n$ with $d(x,\mathcal U_n^c)\le a$,
\begin{equation}\label{eq:boundary-spatial}
 \PP^x(\tau_{B(x,r)}<\tau_{\mathcal D_n})
 \le C_D\left(\frac{a}{r}+e_{n_D^\sharp}\right)^{\theta_D}
       +C_De_{n_D^\sharp}.
\end{equation}
Here $e_n$ is the modulus in \Cref{prop:green-approximation}.
\end{lemma}

\begin{proof}
Let $W$ be Brownian motion from $x$, with hitting and exit times $T_A^{\rm B}$ and $\tau_U^{\rm B}$.
For $0<h<r/2$, put $\mathcal U_n^{+h}=\{y:\dist(y,\mathcal U_n)<h\}$.
The exterior cone contains a ball of comparable radius at every scale above $C_D(a+h)$. Brownian scaling, the Harnack inequality and the strong Markov property, iterated over geometric scales, give
\[
 \PP^x\{\tau_{\mathbb B(x,r-h)}^{\rm B}<T_{(\mathcal U_n^{+h})^c}^{\rm B}\}
 \le C_D((a+h)/r)^{\theta_D}.
\]
Apply \Cref{prop:green-approximation} at scale $n_D^\sharp$, with centre $x$ and radius $4r$. 
Outside an event of probability at most $e_{n_D^\sharp}$, the interpolated walk and $W$
are within $4re_{n_D^\sharp}$ after an increasing reparametrization. Set
$h=8re_{n_D^\sharp}+2J<r/2$ for large $n$. If the walk leaves $B(x,r)$ before leaving
$\mathcal D_n$, its interpolation up to that exit is within distance $J$ of $\mathcal U_n$.
The Brownian path thus reaches radius $r-h$ before leaving $\mathcal U_n^{+h}$.
Since $J/r\le e_{n_D^\sharp}$, the Brownian estimate gives \eqref{eq:boundary-spatial}.
\end{proof}

\section{Hittability}
\label{sec:hittability}\label{sec:scale-free-hittability}

We write $J=J_n$, with $J_n$ as in \eqref{eq:m-3-2}.
Our main result in this section, \Cref{thm:main-hittability}, shows that,
except on an event of small probability for the
loop-erased random walk, an independent random walk (the test
random walk) hits the loop-erased path with high probability
before travelling much farther, uniformly over nearby starting
points of the test random walk. 
The proof proceeds in three steps.
\begin{itemize}
\item
In \Cref{sec:m-sec8}, we use Green function level sets
(\Cref{def:green-level-set}) to control a random walk conditioned
to avoid the past of the loop-erased random walk.
In particular, \Cref{prop:signed-conditioned-crossing-family}
shows that if the test random walk is unlikely to hit the past,
the conditioned random walk produces a hittable portion of the
loop-erased path with probability bounded below by a positive
constant independent of the scale.

\item
By applying \Cref{prop:signed-conditioned-crossing-family} repeatedly,
we obtain a hittability estimate for radial crossings in a single
annulus with an arbitrarily small probability of failure
(\Cref{sec:finite-conditioning}).
However, the underlying random walk may later return to the
annulus and erase part of such a crossing. We therefore use
the order in which the final loop-erased path crosses
successive radial levels to identify a hittable part that
survives (\Cref{lem:annulus-induction}).

\item
Given an annulus, we bound the total number of visits of the
random walk to a family of concentric annuli inside it
(\Cref{lem:radial-visits}).
Together with the estimates for radial crossings, this bound
shows that, with high probability, any initial segment of the
loop-erased path is hittable at many scales if it crosses the
given annulus.
At each such scale, the test random walk has at least a fixed
positive probability of hitting the path.
The strong Markov property then gives \Cref{thm:annular-outward},
and a covering argument yields \Cref{thm:main-hittability}.
\end{itemize}

The final subsection proves \Cref{prop:multipath-hittability}, the
hittability estimate for loop-catchers constructed from several
random walk bridges on $\delta\Z^3$. It also shows that subsequential
scaling limits of lattice LERW are simple arcs
(\Cref{lem:reference-simple}).

\subsection{Random walks conditioned to avoid a given path}
\label{sec:m-sec8}

The separation estimate in \cite[Claim~3.4]{SS} plays a key role in
the proof of hittability for loop-erased random walk on $\Z^3$.
It controls the behaviour of a random walk conditioned to avoid
a given set. However, it would be difficult to prove the same
estimate under Conditions $\mathrm{(A)}$ and $\mathrm{(G)}$,
since these conditions allow irregularities below the scale $L_n$.
We therefore use \Cref{lem:green-pole-barrier} instead.
The comparison of Green function values needed there follows from
\Cref{lem:green-level-shell} and the definition of the level sets
in \Cref{def:green-level-set}.

\subsubsection{Separation by Green function level sets}

We write
\begin{equation}
 A_2(z,r):=B(z,5r)\setminus B(z,r/3).
\label{eq:m-8-1}
\end{equation}
We also put
\begin{equation}
 H^-_{\varsigma}(z,s):=\{x\in V:\varsigma(d(x,z)-s)\le J\}.
\label{eq:m-8-2}
\end{equation}
The signs \(\varsigma=-1\) and \(\varsigma=+1\) correspond to inward
and outward crossings, respectively.

\begin{definition}[Green function level sets]
\label{def:green-level-set}
For \(0<\varepsilon<10^{-3}\), we put
\begin{equation}
 \lambda_{\mathrm p}:=8,
 \qquad
 \lambda_0(\varepsilon):=\lambda_{\mathrm p}-\frac\varepsilon4.
\label{eq:m-8-3}
\end{equation}
For fixed \(n\ge N_A(o)\), \(z\in V\), \(r>0\),
\(s\in[r,2r]\), \(\varsigma\in\{-1,+1\}\), and \(\ell>0\),
we define
\begin{equation}
 \mathcal W_{\varsigma}(z,r,s,\ell;\varepsilon)
 :=\left\{w\in V:
 \frac r4\le d(w,z)\le6r,\quad
 \varsigma(d(w,z)-s)\ge\lambda_0(\varepsilon)\ell-C_{\mathrm{fill}}L_n
 \right\}.
\label{eq:m-8-4}
\end{equation}
When \(\mathcal W_{\varsigma}(z,r,s,\ell;\varepsilon)\) is nonempty,
we write
\begin{equation}
 \Phi_{\varsigma,s,\ell}(x)
 :=\max_{w\in\mathcal W_{\varsigma}(z,r,s,\ell;\varepsilon)}g(x,w),
 \qquad
 a_\ell:=\frac{\mathfrak g}{\lambda_{\mathrm p}\ell}.
\label{eq:m-8-8}
\end{equation}
The \emph{Green function level set} is then defined by
\begin{equation}
 \mathscr H_{\varsigma}(z,r,s,\ell;\varepsilon)
 :=\{x\in A_2(z,r):\Phi_{\varsigma,s,\ell}(x)\le a_\ell\}.
\label{eq:m-8-9}
\end{equation}
\end{definition}

The next lemma shows that the level set in \eqref{eq:m-8-9}
closely approximates the set
\(\{x\in A_2(z,r):\varsigma(d(x,z)-s)<0\}\).

Some of the lemmas, propositions and theorems stated between here
and the end of \Cref{sec:hittability-bounded-domains} involve a
fairly elaborate setup. In such cases, we specify the setting and
notation \textup{(S)} and list the hypotheses \textup{(H)} before
stating the result.
The hypotheses for \Cref{lem:green-level-shell} are as follows.
\begin{enumerate}[label=\textup{(H\arabic*)},ref=H\arabic*,start=1,
leftmargin=*,itemsep=0pt,topsep=3pt,parsep=0pt]
\item\label{set:green-shell:1} \(n\ge N_A(o)\), \(z\in V\), \(n^{1/2}\le r\le n\), and
\(B(z,32r)\subset B(o,8n)\).
\item\label{set:green-shell:2} \(s\in[r,2r]\), \(\varsigma\in\{-1,+1\}\), and \(\ell\ge L_n\).
\end{enumerate}
The constants \(\varepsilon_{\mathrm{gh}},\kappa_{\mathrm{gh}}\) and
\(N_{\mathrm{gh}}\) in that lemma depend only on
\(\kappa_{\log},C_{\mathrm{fill}},C_G,\delta_G,\mathfrak g\) and
\(\omega_{\mathrm G}\), as specified in
\eqref{eq:m-3-1}, \eqref{eq:m-3-2}, \eqref{eq:m-3-13},
\eqref{eq:green-diagonal} and \eqref{eq:m-3-15}.

\begin{lemma}
\label{lem:green-level-shell}
Assume Conditions \(\mathrm{(A)}\) and \(\mathrm{(G)}\). There exist constants
\begin{equation}
 0<\varepsilon_{\mathrm{gh}}<10^{-6},
 \qquad
 0<\kappa_{\mathrm{gh}}<2^{-14},
 \qquad N_{\mathrm{gh}}<\infty
\label{eq:m-8-10}
\end{equation}
such that, under \eqref{set:green-shell:1}--\eqref{set:green-shell:2}, if
\(n\ge N_{\mathrm{gh}}\) and
\begin{equation}
 \frac\ell r\le\varepsilon_{\mathrm{gh}}^4,
 \qquad
 \frac{C_{\mathrm{fill}}L_n}{\ell}
 +\frac{\omega_{\mathrm G}((\lambda_{\mathrm p}-1)\ell)}{\mathfrak g}
 \le\varepsilon_{\mathrm{gh}}^4,
\label{eq:m-8-11}
\end{equation}
then \(\mathcal W_\varsigma(z,r,s,\ell;\varepsilon_{\mathrm{gh}})\ne\varnothing\)
and \(\mathscr H_s:=\mathscr H_{\varsigma}(z,r,s,\ell;\varepsilon_{\mathrm{gh}})\) satisfies
\begin{equation}
 A_2(z,r)\cap
 \{x:\varsigma(d(x,z)-s)\le-\varepsilon_{\mathrm{gh}}\ell\}
 \subset \mathscr H_s
 \subset
 A_2(z,r)\cap
 \{x:\varsigma(d(x,z)-s)<0\}.
\label{eq:m-8-12}
\end{equation}

Furthermore, let \(y\in\mathscr H_s\),
\(v\in A_2(z,r)\setminus\mathscr H_s\), and \(c(y,v)>0\).
For any \(w\in\mathcal W_{\varsigma}(z,r,s,\ell;\varepsilon_{\mathrm{gh}})\)
satisfying
\begin{equation}
 g(v,w)=\Phi_{\varsigma,s,\ell}(v),
\label{eq:m-8-13}
\end{equation}
we have
\begin{align}
 &-\varepsilon_{\mathrm{gh}}\ell
 <\varsigma(d(v,z)-s)\le J,
 \qquad g(x,w)\le a_\ell<g(v,w)\quad(x\in\mathscr H_s),
\label{eq:m-8-14}\\
 &6\ell\le d(v,w)\le10\ell,\qquad
 \left|\frac{w-v}{d(v,w)}
 -\varsigma\frac{v-z}{d(v,z)}\right|\le\kappa_{\mathrm{gh}}.
\label{eq:m-8-16}
\end{align}
Finally, if \(s'=s+\varsigma\Delta\in[r,2r]\) and
\(\Delta\ge0\), then
\begin{equation}
 \mathscr H_{\varsigma}(z,r,s,\ell;\varepsilon_{\mathrm{gh}})
 \subset
 \mathscr H_{\varsigma}(z,r,s',\ell;\varepsilon_{\mathrm{gh}}).
\label{eq:m-8-18}
\end{equation}
\end{lemma}

\begin{proof}
We write \(\varepsilon=\varepsilon_{\mathrm{gh}}\),
\(\lambda_0=\lambda_0(\varepsilon)\), and
\(h=C_{\mathrm{fill}}L_n\), and put
\begin{equation}
 q_t(x):=\varsigma(d(x,z)-t),
 \qquad t\in\mathbb R,\quad x\in\mathbb R^3.
\label{eq:m-8-19}
\end{equation}
For \(x,w\in B(z,7r)\) with \(d(x,w)\ge7\ell\ge L_n\), Condition
\(\mathrm{(G2)}\) and \eqref{eq:m-8-11} give
\begin{equation}\label{eq:m-8-21}
 8(1-\varepsilon^4)\ell
 \le d(x,w)\,g(x,w)/a_\ell
 \le 8(1+\varepsilon^4)\ell.
\end{equation}

For \(x\in\mathbb R^3\) with \(r/3\le d(x,z)\le5r\) and \(q_s(x)\ge0\),
we set \(a=x+\varsigma\lambda_0\ell(x-z)/d(x,z)\).
Since \(\ell/r\le\varepsilon^4\) and \(h\le\varepsilon^4\ell\),
we have \(r/4+h<d(a,z)<6r-h\) and \(a\in\mathbb B(o,14n)\).
Thus \Cref{lem:green-filling} gives a vertex \(w\) with
\begin{equation}\label{eq:m-8-22}
 d(a,w)\le h,\qquad q_s(w)\ge q_s(x)+\lambda_0\ell-h\ge\lambda_0\ell-h.
\end{equation}
In particular, \(w\in\mathcal W_\varsigma(z,r,s,\ell;\varepsilon)\).
Taking \(d(x,z)=s\) proves that this set is nonempty. Moreover,
\begin{equation}\label{eq:m-8-23}
 7\ell\le\lambda_0\ell-h\le d(x,w)\le\lambda_0\ell+h\le(8-\varepsilon/8)\ell.
\end{equation}
Hence, for \(x\in A_2(z,r)\) with \(q_s(x)\ge0\), \eqref{eq:m-8-21} gives
\(\Phi_{\varsigma,s,\ell}(x)\ge g(x,w)>a_\ell\).
On the other hand, if \(x\in A_2(z,r)\) and \(q_s(x)\le-\varepsilon\ell\),
then every \(w\in\mathcal W_\varsigma(z,r,s,\ell;\varepsilon)\) satisfies
\begin{equation}\label{eq:m-8-20}
 d(x,w)\ge q_s(w)-q_s(x)\ge\lambda_0\ell-h+\varepsilon\ell
 \ge(8+\varepsilon/2)\ell.
\end{equation}
Thus \(g(x,w)<a_\ell\) by \eqref{eq:m-8-21}, proving \eqref{eq:m-8-12}.
For \(\Delta\ge0\), we have \(q_{s'}=q_s-\Delta\), so \eqref{eq:m-8-4} gives
\(\Phi_{\varsigma,s',\ell}\le\Phi_{\varsigma,s,\ell}\) and hence \eqref{eq:m-8-18}.

For \(y,v,w\) as in the lemma, \eqref{eq:m-8-14} now follows from
\eqref{eq:m-8-12}, the jump bound and the choice of \(w\) in \eqref{eq:m-8-13}.
Writing \(A=q_s(w)-q_s(v)\) and \(d_0=d(v,w)\), we obtain
\begin{equation}\label{eq:m-8-25}
 d_0\ge A\ge\lambda_0\ell-h-J\ge(8-2\varepsilon)\ell.
\end{equation}
Since \(g(v,w)>a_\ell\), \eqref{eq:m-8-21} yields
\begin{equation}\label{eq:m-8-26}
 d_0\le8(1+\varepsilon^4)\ell.
\end{equation}
Finally, expanding \(|w-z|^2=|(v-z)+(w-v)|^2\) gives
\begin{equation}\label{eq:m-8-29}
 \left|\frac{w-v}{d_0}-\varsigma\frac{v-z}{d(v,z)}\right|^2
 =\frac{d_0-A}{d_0}\left(2+\varsigma\frac{d_0+A}{d(v,z)}\right)
 \le C\varepsilon
\end{equation}
by \eqref{eq:m-8-25}--\eqref{eq:m-8-26} and \(d(v,z)\ge r/3\).
Choosing \(\kappa_{\mathrm{gh}}\in(0,2^{-14})\) and then
\(\varepsilon_{\mathrm{gh}}\) sufficiently small proves \eqref{eq:m-8-16}.
\end{proof}

\subsubsection{Comparison of hitting probabilities}
In \Cref{lem:signed-obstacle-transfer}, we compare the probabilities
of hitting $F$ from $z$ and $x$. We fix $z\in V$ and use the
following notation and hypotheses.
\begin{enumerate}[label=\textup{(S\arabic*)},ref=S\arabic*,start=1,
leftmargin=*,itemsep=0pt,topsep=3pt,parsep=0pt]
\item\label{set:obstacle-transfer:2} For $D=B(z,8r)$ and $F\subset D$, we write
\begin{equation}\label{eq:m-8-30}
 u_F(x)=\PP^x(T_F<\tau_D).
\end{equation}
\end{enumerate}
\begin{enumerate}[label=\textup{(H\arabic*)},ref=H\arabic*,start=3,
leftmargin=*,itemsep=0pt,topsep=3pt,parsep=0pt]
\item\label{set:obstacle-transfer:1}
$n\ge N_A(o)$, $n^{1/2}\le r\le n$, $B(z,32r)\subset B(o,8n)$ and $F\subset B(z,5r)$.
\item\label{set:obstacle-transfer:3} The vertex $x\in D$ and the number $b$ satisfy
\begin{equation}\label{eq:m-8-31}
 d(x,F)\ge b\ge L_n.
\end{equation}
\end{enumerate}

\begin{lemma}\label{lem:signed-obstacle-transfer}
Assume Conditions $\mathrm{(A)}$ and $\mathrm{(G)}$.
Under \eqref{set:obstacle-transfer:1}, for all sufficiently large $n$ we have
\begin{equation}\label{eq:m-8-33}
 u_F(z)\ge\frac{c_G}{r}\capacity_D(F).
\end{equation}
If \eqref{set:obstacle-transfer:3} also holds, then
\[
 u_F(x)\le C\frac r b\,u_F(z).
\]
\end{lemma}
\begin{proof}
For $y\in F$, \eqref{eq:killed-inner-comparison} and \eqref{eq:m-3-7} give
$g_D(z,y)\ge c_G/r$ and, under \eqref{eq:m-8-31},
$g_D(x,y)\le g(x,y)\le C_G/b$, with $c_G,C_G$ as in \Cref{lem:green-derived}.
The last exit formula \eqref{eq:m-6-3} now yields both bounds with $C=C_G/c_G$.
\end{proof}

\subsubsection{Conditioned crossing estimate}

To prove \Cref{prop:signed-conditioned-crossing-family} below,
we first need a lower bound on the capacity of a segment of the
loop-erased path when the random walk is unconditioned.
The hypotheses and notation for \Cref{lem:local-loop-erasure-capacity}
are as follows.
\begin{enumerate}[label=\textup{(H\arabic*)},ref=H\arabic*,start=5,
leftmargin=*,itemsep=0pt,topsep=3pt,parsep=0pt]
\item\label{set:local-capacity:1} \(n\ge N_A(o)\), \(a\in V\),
\(n^{1/3}\le R\le n/2\), and \(B(a,32R)\subset B(o,8n)\).
\item\label{set:local-capacity:2} \(\Omega\) is a finite set with
\(B(a,4R)\subset\Omega\subset B(o,8n)\).
\item\label{set:local-capacity:3} \(\alpha\) is a finite graph path contained in \(B(a,R/64)\)
and ending at \(a\).
\end{enumerate}
\begin{enumerate}[label=\textup{(S\arabic*)},ref=S\arabic*,start=2,
leftmargin=*,itemsep=0pt,topsep=3pt,parsep=0pt]
\item\label{set:local-capacity:times} For a random walk \(X\) started from \(a\), we put
\begin{align}
 T&=\tau_\Omega,\qquad \sigma=\tau_{B(a,R/2)},\qquad
 \lambda=\LE(\alpha\oplus X[0,\sigma]),\notag\\
 k&=\min\{j:\lambda_j\in X[\sigma,T]\},\qquad
 K=\lambda[0,k].
\label{eq:local-capacity-set}
\end{align}
\end{enumerate}

In the next lemma, we estimate the capacity of $K$, defined as
above. The proof uses an idea of Lyons, Peres and Schramm in
\cite[proof of Lemma~4.1]{LPS}.

\begin{lemma}\label{lem:local-loop-erasure-capacity}
Assume Conditions $\mathrm{(A)}$ and $\mathrm{(G)}$.
There exist constants $c_{\mathrm{cap}},q_{\mathrm{cap}}>0$ and
$N_{\mathrm{cap}}<\infty$ such that, under \eqref{set:local-capacity:1}--\eqref{set:local-capacity:3}
and for $n\ge N_{\mathrm{cap}}$, the set $K$ and time $\sigma$ in
\eqref{eq:local-capacity-set} satisfy
\begin{equation}
 K\subset B(a,R/2+J),\quad
 \sigma<\tau_{B(a,3R)},\quad
 K\subset\LE(\alpha\oplus X[0,t])
 \quad(\sigma\le t\le T,\ t\in\mathbb Z),
\label{eq:local-capacity-persistence}
\end{equation}
and
\begin{equation}\label{eq:local-capacity-probability}
 \PP^a\{\capacity(K)\ge c_{\mathrm{cap}}R\}
 \ge q_{\mathrm{cap}}.
\end{equation}
\end{lemma}

\begin{proof}
Since $\lambda_{\len\lambda}=X_\sigma$, the minimum in
\eqref{eq:local-capacity-set} exists and
\[
 X[\sigma,T]\cap\{\lambda_j:0\le j<k\}=\varnothing.
\]
It follows from \Cref{lem:stack}\textup{(1)} that $K$ remains an initial
segment of $\LE(\alpha\oplus X[0,t])$ for $\sigma\le t\le T$.
The jump bound and $J<R/2$ give the other two assertions.

We write $m(u)$ for the Voronoi cell volume defined in
\eqref{eq:voronoi-cell-volume}
and put $A=B(a,R/2)$ and $D_*=B(a,2R)$. Since $R\ge n^{1/3}$,
\eqref{eq:voronoi-volume-bounds} with $M=10$ gives
\begin{equation}\label{eq:local-capacity-volume}
 m(B(a,R/32))\ge cR^3,\qquad
 m(B(x,t))\le C(t+L_n)^3\quad(x\in B(a,R),\ 0<t\le2R).
\end{equation}
By \Cref{lem:green-filling}, we can choose $y\in V$ within
$C_{\mathrm{fill}}L_n$ of $a+(7R/8,0,0)$, so $3R/4<|y-a|<R$.
For an independent random walk $Y$ started from $y$, we use $T^Y$ and
$\tau^Y$ for its hitting and exit times. Under the joint law
$\PP=\PP^a\otimes\PP^y$ with expectation $\EE$, we set
\begin{equation}\label{eq:local-intersection-count}
 Z=\sum_{i<\sigma}\sum_{\ell<\tau_{D_*}^Y}
       \frac{m(X_i)}{\pi(X_i)^2}\one_{\{X_i=Y_\ell\}},
 \qquad E=\{T_K^Y<\tau_\Omega^Y\}.
\end{equation}
By symmetry and \eqref{eq:m-3-8} at radii $R/32$ and $R/8$,
$a_u=g_A(a,u)$ and $b_u=g_{D_*}(y,u)$ are both at least $c/R$
on $B(a,R/32)$. Thus independence and \eqref{eq:local-capacity-volume} give
\begin{equation}\label{eq:local-intersection-first-moment}
 \EE Z=\sum_{u\in A}m(u)a_ub_u\ge cR.
\end{equation}

For a finite set $Q$ and a random walk from $x$, we write
$L_Q(u)=\sum_{j<\tau_Q}\one_{\{X_j=u\}}$.
Ordering the two visit times gives
\[
 \EE^x[L_Q(u)L_Q(v)]
 \le\pi(u)\pi(v)g_Q(u,v)\{g_Q(x,u)+g_Q(x,v)\}.
\]
Since $A\subset B(x,2R)$ for $x\in B(a,R)$, we sum over $B(x,L_n)$
and $B(x,2t_j\wedge2R)\setminus B(x,t_j)$ for $t_j=2^jL_n<2R$, $j\ge0$.
Then \eqref{eq:m-3-7} and \eqref{eq:local-capacity-volume} give
\[
 M_2:=\sup_{x\in B(a,R)}\sum_{u\in A}m(u)g(x,u)^2
 \le C\Bigl(n^{2\delta_G}L_n^3+\sum_{t_j<2R}t_j\Bigr)\le CR,
\]
since $\delta_G<1/6$ and $R\ge n^{1/3}$.
By applying the occupation bound to both random walks and using
$(a_u+a_v)(b_u+b_v)\le a_u^2+a_v^2+b_u^2+b_v^2$, we obtain
\begin{equation}\label{eq:local-intersection-second-moment}
 \EE Z^2\le\sum_{u,v\in A}m(u)m(v)g(u,v)^2(a_u+a_v)(b_u+b_v)
 \le4M_2^2\le CR^2.
\end{equation}

For fixed integers $i,\ell\ge0$, on the event
$\{i<\sigma,\ \ell<\tau_{D_*}^Y,\ X_i=Y_\ell\}$, we write
$\eta^i=\LE(\alpha\oplus X[0,i])$ and define
\[
 j_X(i)=\min\{j:\eta^i_j\in X[i,T]\},\qquad
 j_Y(i,\ell)=\min\{j:\eta^i_j\in Y[\ell,\tau_\Omega^Y]\}.
\]
Both indices are well defined since $\eta^i_{\len(\eta^i)}=X_i=Y_\ell$.
By \Cref{lem:stack}, $\eta^i[0,j_X(i)]$ remains an initial segment of
the loop erasure up to time $T$, in particular at time $\sigma$.
Since $X[\sigma,T]\subset X[i,T]$, we have $k\ge j_X(i)$ and hence
$\eta^i[0,j_X(i)]\subset K\subset\Omega$.
Thus $j_Y(i,\ell)\le j_X(i)$ implies $E$.
Conditionally on $X[0,i]$ and $Y[0,\ell]$, both remaining paths are
independent random walks from the same vertex stopped on leaving $\Omega$, so
\begin{equation}\label{eq:local-intersection-comparison}
 \PP(E\mid X[0,i],Y[0,\ell])
 \ge\PP\{j_Y(i,\ell)\le j_X(i)\mid X[0,i],Y[0,\ell]\}\ge\tfrac12.
\end{equation}
Since the corresponding summand in \eqref{eq:local-intersection-count}
is determined by these two initial paths, summation and Cauchy--Schwarz give
\[
 cR\le\tfrac12\EE Z\le\EE[Z\one_E]
 \le(\EE Z^2)^{1/2}\PP(E)^{1/2}\le CR\,\PP(E)^{1/2}.
\]

Consequently $\PP(E)\ge c_0>0$. As $|y-u|\ge R/4-J\ge R/8$ for $u\in K$,
\eqref{eq:m-3-18} and \eqref{eq:m-3-7} give
\[
 \PP(E\mid X[0,T])\le\PP^y(T_K^Y<\infty)
 =\sum_{u\in K}g(y,u)e_K(u)\le\frac CR\capacity(K).
\]
For $c_{\mathrm{cap}}=c_0/(2C)$, it follows that
\[
 c_0\le\PP(E)\le c_0/2+\PP^a\{\capacity(K)\ge c_{\mathrm{cap}}R\},
\]
which proves \eqref{eq:local-capacity-probability} with $q_{\mathrm{cap}}=c_0/2$.
Moreover, $\capacity_D(K)\ge\capacity(K)$ for every finite $D$ containing
$K$, since $e_{K,D}\ge e_K$ by \eqref{eq:m-3-17} and \eqref{eq:m-6-1}.
\end{proof}

With $\Lambda\ge64$ fixed and $\varepsilon_{\mathrm{gh}}$ as in
\eqref{eq:m-8-10}, we choose an integer \(Q_{\mathrm{loc}}\) depending
only on \(\Lambda\) and \(\varepsilon_{\mathrm{gh}}\) such that
\begin{equation}
 Q_{\mathrm{loc}}\ge2^{16},\qquad
 \frac{10^{-4}}{2^{14}\Lambda Q_{\mathrm{loc}}}
 \le\varepsilon_{\mathrm{gh}}^4.
\label{eq:m-8-35}
\end{equation}

We now turn to \Cref{prop:signed-conditioned-crossing-family},
in which the random walk is conditioned to avoid the past of the
loop-erased path. We use the following hypotheses and notation.
\begin{enumerate}[label=\textup{(H\arabic*)},ref=H\arabic*,start=8,
leftmargin=*,itemsep=0pt,topsep=3pt,parsep=0pt]
\item\label{set:conditioned-crossing:1} \(n\ge N_A(o)\), \(z\in V\), \(r\in[n^{1/2},n]\),
\(B(z,32r)\subset B(o,8n)\), \(s\in[r,2r]\),
\(\varsigma\in\{-1,+1\}\), and \(\zeta\in(0,10^{-4})\).
\item\label{set:conditioned-crossing:2} \(\Omega\) is a finite subset of \(B(z,8r)\),
\(\Gamma=(\gamma_0,\ldots,\gamma_m=v)\subset B(z,5r)\)
is a finite simple sequence, and
\(B(v,4\zeta r)\subset\Omega\).
\end{enumerate}
\begin{enumerate}[label=\textup{(S\arabic*)},ref=S\arabic*,start=3,
leftmargin=*,itemsep=0pt,topsep=3pt,parsep=0pt]
\item\label{set:conditioned-crossing:law} We put $D_{\mathrm{ann}}=B(z,8r)$.
For a random walk \(Y\) started from \(v\) and stopped at \(\tau_\Omega\),
we write
\begin{equation}
 A_{\Gamma,\Omega}
 :=\{Y[1,\tau_\Omega]\cap(\Gamma\setminus\{v\})=\varnothing\},
 \qquad
 \PP^{v}_{\Gamma,\Omega}(\cdot)
 :=\PP^v(\cdot\mid A_{\Gamma,\Omega}).
\label{eq:m-8-36}
\end{equation}
In \eqref{eq:m-8-45}, $\PP^y$ is the law of an independent test random walk
with $K$ held fixed.
\item\label{set:conditioned-crossing:3} We put
\begin{equation}
 R_\zeta=\frac{\zeta r}{2^{14}\Lambda},\quad
 \ell_\zeta=\frac{R_\zeta}{Q_{\mathrm{loc}}},\quad
 U_\zeta=U_{\mathrm G}(v,\ell_\zeta),\quad
 D_\zeta=B(v,16\zeta r),\quad
 F_\Gamma:=\Gamma\setminus\{v\}.
\label{eq:m-8-37}
\end{equation}
\end{enumerate}
\begin{enumerate}[label=\textup{(H\arabic*)},ref=H\arabic*,start=10,
leftmargin=*,itemsep=0pt,topsep=3pt,parsep=0pt]
\item\label{hyp:conditioned-crossing:past} The set \(F_\Gamma\) and the endpoint \(v\) satisfy
\begin{equation}
 F_\Gamma\subset H^-_{\varsigma}(z,s),\quad
 -2\varepsilon_{\mathrm{gh}}\ell_\zeta
 <\varsigma(d(v,z)-s)\le J,\quad
 \PP^v(A_{\Gamma,\Omega})>0.
\label{eq:m-8-39}
\end{equation}
\item\label{set:conditioned-crossing:4} There is a pole \(w\in V\) satisfying
\begin{equation}
 6\ell_\zeta\le d(v,w)\le10\ell_\zeta,\quad
 \left|\frac{w-v}{d(v,w)}
 -\varsigma\frac{v-z}{d(v,z)}\right|\le\kappa_{\mathrm{gh}},\quad
 g(y,w)\le g(v,w)\quad(y\in F_\Gamma).
\label{eq:m-8-42}
\end{equation}
\end{enumerate}

The next proposition shows that if the past $F_\Gamma$ is hard to
hit from $z$, there is a positive chance that a hittable part of
the loop erasure near $v$ survives until $\tau_\Omega$.

\begin{proposition}
\label{prop:signed-conditioned-crossing-family}
Assume Conditions $\mathrm{(A)}$ and $\mathrm{(G)}$.
There exist constants $q_{\mathrm{cb}},h_{\mathrm{cb}},c_{\mathrm{cb}}>0$
such that, for every $\zeta\in(0,10^{-4})$, one can choose
$\delta_{\mathrm{cb}}(\zeta)>0$ and $N_{\mathrm{cb}}(\zeta)<\infty$
so that, under \eqref{set:conditioned-crossing:1}--\eqref{set:conditioned-crossing:4}, if
$r\ge N_{\mathrm{cb}}(\zeta)$ and
\begin{equation}
 u_{F_\Gamma}(z)\le\delta_{\mathrm{cb}}(\zeta),
\label{eq:m-8-40}
\end{equation}
then there is a set $K$, measurable with respect to the stopped random
walk $Y[0,\tau_\Omega]$, such that
\begin{align}
 \PP^v_{\Gamma,\Omega}\Bigl(&
 K\subset \LE(\Gamma\oplus Y[0,\tau_\Omega]),
 \quad K\subset B(v,\zeta r/100),
\notag\\[-1mm]
 &\capacity_{D_\zeta}(K)\ge\capacity(K)\ge c_{\mathrm{cb}}R_\zeta,
 \quad
 \inf_{y\in B(v,\zeta r)}
 \PP^y(T_K<\tau_{D_\zeta})\ge h_{\mathrm{cb}}
 \Bigr)
 \ge q_{\mathrm{cb}}.
\label{eq:m-8-45}
\end{align}
Moreover, on the event inside the probability in \eqref{eq:m-8-45}, one
can choose an integer $t_{\mathrm{comp}}<\tau_{B(v,\zeta r/8)}$ such that
\begin{equation}
 K\subset \LE(\Gamma\oplus Y[0,t])
 \qquad(t_{\mathrm{comp}}\le t\le\tau_\Omega,\ t\in\mathbb Z).
\label{eq:m-8-46}
\end{equation}
\end{proposition}

\begin{proof}
We write $\ell=\ell_\zeta$, $R=R_\zeta$, $F=F_\Gamma$ and $e=(w-v)/|w-v|$.
With the notation of \eqref{eq:m-3-35}, we have
\[
 U_\zeta=B(v,\ell/2),\qquad
 M:=M_{\mathrm G}(v,\ell,e)
 =\{y\in\partial^+ U_\zeta:e\cdot(y-v)\ge\ell/512\}.
\]
Since $r\le n\le r^2$ and $J\le L_n=(\log n)^{\kappa_{\log}}$, we can choose
$N_{\mathrm{cb}}(\zeta)$ so that, for $r\ge N_{\mathrm{cb}}(\zeta)$,
$n$ is sufficiently large for
\Cref{lem:green-pole-barrier,lem:signed-obstacle-transfer,lem:local-loop-erasure-capacity}
and the scales satisfy
\begin{equation}\label{eq:conditioned-crossing-scales}
 n^{1/3}\le R\le n/2,\qquad
 \ell\ge\max\{256C_{\mathrm{fill}},4096\}L_n.
\end{equation}
Moreover, \eqref{eq:m-8-37} and \eqref{eq:m-8-39} give
$B(v,32\zeta r)\subset B(z,4r)\subset B(o,8n)$.

For $x\in M$, the jump bound \eqref{eq:m-3-2} gives $|x-v|\le\ell/2+J$.
Writing $d_x=|x-z|-|v-z|$, we have
\[
 0\le d_x-\frac{v-z}{|v-z|}\cdot(x-v)
 =\frac{|x-v|^2-d_x^2}{2|v-z|}\le\ell^2/r.
\]
Hence \eqref{eq:m-3-35}, \eqref{eq:m-8-39} and \eqref{eq:m-8-42} yield
\[
 \varsigma(|x-z|-s)\ge
 -2\varepsilon_{\mathrm{gh}}\ell+\ell/512-\kappa_{\mathrm{gh}}\ell-\ell^2/r
 \ge\ell/2048,
\]
where we used \eqref{eq:m-8-10} and $\ell/r\le\varepsilon_{\mathrm{gh}}^4$
from \eqref{eq:m-8-35} and \eqref{eq:m-8-37}.
Thus \eqref{eq:m-8-2} gives $d(x,F)\ge\ell/2048-J\ge\ell/4096$.
Since $\ell/r$ depends only on $\zeta$ and the fixed constants, we may
take $\delta_{\mathrm{cb}}(\zeta)>0$ sufficiently small.
The second bound in \Cref{lem:signed-obstacle-transfer} with $b=\ell/4096$
and \eqref{eq:m-8-40} then yield
\begin{equation}\label{eq:conditioned-crossing-obstacle-smallness}
 \sup_{x\in M}\PP^x(T_F<\tau_{D_{\mathrm{ann}}})
 \le 4096C(r/\ell)\delta_{\mathrm{cb}}(\zeta)\le q_{\mathrm{cap}}/2.
\end{equation}

We put $\sigma=\tau_{U_\zeta}$ and
$A_0=\{Y[1,\sigma]\cap F=\varnothing\}$.
Since $U_\zeta\subset\Omega$, we have $A_{\Gamma,\Omega}\subset A_0$,
so $\PP^v(A_0)>0$ by \eqref{eq:m-8-39}.
By applying \eqref{eq:m-3-40} with the pole $w$ from
\eqref{eq:m-8-42}, we obtain
$\PP^v(Y_\sigma\in M\mid A_0)\ge b_{\mathrm G}$.

We now write $x=Y_\sigma$, $\alpha=Y[0,\sigma]$ and $Z=Y[\sigma,\tau_\Omega]$.
By \eqref{eq:m-3-2} and \eqref{eq:conditioned-crossing-scales},
we have $d(x,v)\le\ell/2+J<\ell$. Hence \eqref{eq:m-8-35}
and \eqref{eq:m-8-37} give
\[
 \alpha\subset B(x,4\ell)\subset B(x,R/64),\qquad
 B(x,32R)\subset B(v,\zeta r/8)\subset\Omega.
\]
By the strong Markov property, conditionally on $\alpha$, $Z$ is a random
walk from $x$ stopped on leaving $\Omega$.
With $a=x$ and $X=Z$ in \eqref{eq:local-capacity-set}, we denote
$\sigma$ and $K$ there by $t_0$ and $K_0$, respectively, and set
\[
 E=A_{\Gamma,\Omega}\cap\{x\in M,\ \capacity(K_0)\ge c_{\mathrm{cap}}R\}.
\]
Since $F,\Omega\subset D_{\mathrm{ann}}$, we have
$\{T_F\le\tau_\Omega\}\subset\{T_F<\tau_{D_{\mathrm{ann}}}\}$.
Thus, on $A_0\cap\{x\in M\}$, \Cref{lem:local-loop-erasure-capacity}
and \eqref{eq:conditioned-crossing-obstacle-smallness} give
\begin{equation}\label{eq:conditioned-crossing-success-avoidance}
 \PP^v(E\mid\alpha)
 \ge q_{\mathrm{cap}}-\PP^x(T_F<\tau_{D_{\mathrm{ann}}})
 \ge q_{\mathrm{cap}}/2.
\end{equation}
Averaging over $\alpha$ gives
\[
 \PP^v_{\Gamma,\Omega}(E)
 \ge\frac{q_{\mathrm{cap}}}{2}
 \frac{\PP^v(A_0,\ Y_\sigma\in M)}{\PP^v(A_{\Gamma,\Omega})}
 \ge b_{\mathrm G}q_{\mathrm{cap}}/2=:q_{\mathrm{cb}}.
\]

We set $K=K_0$ on $E$ and $K=\varnothing$ otherwise.
When $E$ occurs, \eqref{eq:local-capacity-persistence} gives
\[
 K\subset B(x,R/2+J)\subset B(v,\zeta r/100),\qquad
 t_{\mathrm{comp}}:=\sigma+t_0<\tau_{B(v,\zeta r/8)},
\]
since $\alpha$ and $B(x,3R)$ lie in $B(v,\zeta r/8)$.
Moreover, for $t_{\mathrm{comp}}\le t\le\tau_\Omega$,
\eqref{eq:local-capacity-persistence} and \Cref{lem:stack}\textup{(2)} give
\[
 K\subset\LE(Y[0,t])\subset\Gamma\oplus\LE(Y[0,t])
 =\LE(\Gamma\oplus Y[0,t]),
\]
as $E\subset A_{\Gamma,\Omega}$.

Finally, on $E$ we have $\capacity_{D_\zeta}(K)\ge\capacity(K)\ge c_{\mathrm{cap}}R$.
By applying \eqref{eq:m-3-8} with centre $v$ and radius $\zeta r$,
we obtain
$g_{D_\zeta}(y,k)\ge c_G/(\zeta r)$ for $y\in B(v,\zeta r)$ and $k\in K$.
The last exit formula \eqref{eq:m-6-3} and the capacity definition
\eqref{eq:m-6-1} now give
\[
 \PP^y(T_K<\tau_{D_\zeta})
 \ge \frac{c_G}{\zeta r}\capacity_{D_\zeta}(K)
 \ge \frac{c_Gc_{\mathrm{cap}}}{2^{14}\Lambda}=:h_{\mathrm{cb}}.
\]
Thus, with $c_{\mathrm{cb}}=c_{\mathrm{cap}}$, the event in
\eqref{eq:m-8-45} is exactly $E$, since $K=\varnothing$ on $E^c$.
\end{proof}

\subsection{Conditioning on finite paths and an estimate in a single annulus}\label{sec:finite-conditioning}\label{sec:m-sec9}

In this subsection, we use \Cref{prop:signed-conditioned-crossing-family}
at several intermediate radii during a single crossing of an annulus.
Each radius gives us another chance to find a hittable part of the
loop-erased path.

For finite vertex sequences $P$ and $L$, we write $P\preceq L$ if
$P$ is an initial segment of $L$. We also set
\begin{equation}
 A_1(z,r):=B(z,2r)\setminus B(z,r),\qquad
 \Omega_2(z,r):=\{x\in V:r/2\le d(x,z)<4r\}.
\label{eq:m-9-13}
\end{equation}
We recall from \eqref{eq:m-8-1} that
$A_2(z,r)=B(z,5r)\setminus B(z,r/3)$.
Under \eqref{set:refresh:1}, any graph path $Y$ starting in $A_1(z,r)$
and stopped at its first exit $T$ from $\Omega_2(z,r)$ satisfies,
for $r\ge6J$,
\begin{equation}
 Y[0,T]\subset A_2(z,r),\qquad
 d(Y_T,z)\in[r/2-J,r/2)\cup[4r,4r+J)
\label{eq:m-9-14}
\end{equation}
by the jump bound \eqref{eq:m-3-2}.

The following hypotheses and notation describe the crossing
considered in \Cref{prop:signed-refresh}.
\begin{enumerate}[label=\textup{(H\arabic*)},ref=H\arabic*,start=12,
leftmargin=*,itemsep=0pt,topsep=3pt,parsep=0pt]
\item\label{set:refresh:1} $\varepsilon_{\mathrm{lev}}\in(0,1/10)$,
$n\ge N_A(o)$, $z\in V$, $r\in[n^{1/2},n]$,
$B(z,32r)\subset B(o,8n)$, and $\varsigma\in\{-1,+1\}$.
\item\label{set:refresh:2} Both $s$ and $s+\varsigma\varepsilon_{\mathrm{lev}}r$ lie in $[r,2r]$.
\item\label{set:refresh:3} $\widehat\gamma$ is a finite simple graph path
ending at $v\in A_1(z,r)$.
\end{enumerate}
\begin{enumerate}[label=\textup{(S\arabic*)},ref=S\arabic*,start=5,
leftmargin=*,itemsep=0pt,topsep=3pt,parsep=0pt]
\item\label{set:refresh:gamma} We put
\begin{equation}
 \gamma=\Res_{A_2(z,r)}(\widehat\gamma).
\label{eq:m-9-16}
\end{equation}
\item\label{set:refresh:4} We denote by $Y$ a random walk started from $v$ and stopped
at $T=\tau_{\Omega_2(z,r)}$. For $H=A_2(z,r)\cap H^-_\varsigma(z,s)$, we put
\begin{equation}\label{eq:m-9-17}
 \xi_t=\LE(\gamma\oplus Y[0,t]),\qquad L=\xi_T,\qquad
 \theta_H=\inf\{0\le t\le T:\xi_t\subset H\},
\end{equation}
where $\inf\varnothing=\infty$.
\item\label{set:refresh:5} We define
\begin{equation}
 Q_\varsigma
 :=\{x\in V:\varsigma(d(x,z)-s)\ge\varepsilon_{\mathrm{lev}}r\}.
\label{eq:refresh-terminal-set}
\end{equation}
We write $L'$ for the initial segment of $L$ ending at its first vertex
in $Q_\varsigma$, with $L'=L$ if $L\cap Q_\varsigma=\varnothing$.
\item\label{set:refresh:6} For $\delta>0$, we define $\mathcal X_\varsigma(\delta)$
as the intersection of the following three events.
\begin{enumerate}[label=\textup{(R\arabic*)},ref=R\arabic*]
\item\label{cond:refresh-R1} $\theta_H\le T$,
\item\label{cond:refresh-R2} $L\cap Q_\varsigma\ne\varnothing$,
\item\label{cond:refresh-R3}\label{set:refresh:7}
\begin{equation}
 u_{L'}(z)=\PP^z(T_{L'}<\tau_{B(z,8r)})<\delta,
\label{eq:m-9-18}
\end{equation}
where $u_{L'}$ is as in \eqref{eq:m-8-30} and $\PP^z$ refers to an
independent test random walk with $Y$ held fixed.
\end{enumerate}
\end{enumerate}

The probability of a crossing for which $L'$ is hard to hit from
$z$ can be made arbitrarily small, as the following proposition shows.

\begin{proposition}
\label{prop:signed-refresh}
Assume Conditions $\mathrm{(A)}$ and $\mathrm{(G)}$.
For every $p_{\mathrm{fail}},\varepsilon_{\mathrm{lev}}\in(0,1/10)$,
there exist
$\delta_{\mathrm{ref}}=\delta_{\mathrm{ref}}(p_{\mathrm{fail}},\varepsilon_{\mathrm{lev}})>0$
and
$N_{\mathrm{ref}}=N_{\mathrm{ref}}(p_{\mathrm{fail}},\varepsilon_{\mathrm{lev}})<\infty$
such that, under \eqref{set:refresh:1}--\eqref{set:refresh:3} and for
$r\ge N_{\mathrm{ref}}$, we have
\begin{equation}
 \PP^v\bigl(\mathcal X_\varsigma(\delta_{\mathrm{ref}})\bigr)
 \le p_{\mathrm{fail}}.
\label{eq:m-9-19}
\end{equation}
\end{proposition}

\begin{proof}
We choose an integer $m\ge3$ so large that $(1-q_{\mathrm{cb}})^m<p_{\mathrm{fail}}$
and $\zeta:=\varepsilon_{\mathrm{lev}}/[64(m+2)]<10^{-4}$. Using
$\ell_\zeta$ from \eqref{eq:m-8-37}, we define
\begin{equation}\label{eq:refresh-scales}
 \ell=\ell_\zeta,\qquad \Delta=64\zeta r,\qquad
 s_i=s+\varsigma i\Delta\quad(0\le i\le m+2).
\end{equation}
Since $s_0=s$ and $s_{m+2}=s+\varsigma\varepsilon_{\mathrm{lev}}r$
both lie in $[r,2r]$ by \eqref{set:refresh:2}, we have
\[
 r+\Delta\le s_i\le 2r-\Delta\qquad(1\le i\le m+1).
\]
We take $N_{\mathrm{ref}}\ge N_{\mathrm{gh}}\vee N_{\mathrm{cb}}(\zeta)$
such that, whenever $r\ge N_{\mathrm{ref}}$, $n$ is large enough
for \Cref{lem:signed-obstacle-transfer} and the parameters satisfy
\begin{equation}\label{eq:refresh-scale-conditions}
 r\ge6J,\quad \ell\ge L_n,\quad
 J+2\varepsilon_{\mathrm{gh}}\ell<\Delta/4,\quad
 \frac{C_{\mathrm{fill}}L_n}{\ell}
 +\frac{\omega_{\mathrm G}(7\ell)}{\mathfrak g}
 \le\varepsilon_{\mathrm{gh}}^4.
\end{equation}
Indeed, $J\le L_n\le(2\log r)^{\kappa_{\log}}$ by $n\le r^2$,
$\ell/r$ is fixed with $\ell/r\le\varepsilon_{\mathrm{gh}}^4$ by
\eqref{eq:m-8-35}, and $\omega_{\mathrm G}(7\ell)\to0$.
The sets $\mathscr H_i:=\mathscr H_\varsigma(z,r,s_i,\ell;\varepsilon_{\mathrm{gh}})$, $1\le i\le m+1$,
satisfy $\mathscr H_1\subset\cdots\subset\mathscr H_{m+1}$ by \eqref{eq:m-8-18}.

With $D=B(z,8r)$ and $u_C(z)$ as in \eqref{eq:m-8-30}, we set
$\delta_{\mathrm{ref}}=\min\{\delta_{\mathrm{cb}}(\zeta),c_Gc_{\mathrm{cb}}\zeta/(2^{14}\Lambda)\}$.
By \eqref{eq:m-8-12} and $\Delta>J+\varepsilon_{\mathrm{gh}}\ell$, we have
$H\subset\mathscr H_1$ and $Q_\varsigma\cap\mathscr H_{m+1}=\varnothing$.
On $\{\theta_H\le T\}$, the first vertex $\gamma_0$ of $L$ lies in $\xi_{\theta_H}\subset H$.
For $1\le i\le m+1$, we put
\begin{equation}\label{eq:annulus-initial-segments}
 E_i=\bigcup_P\{\theta_H\le T,\ P\preceq L\},
 \qquad P=F\app(x),\quad F\subset\mathscr H_i,\quad
 x\notin\mathscr H_i,\quad u_P(z)<\delta_{\mathrm{ref}},
\end{equation}
where $P$ ranges over simple sequences in $A_2(z,r)$ with $F\ne\varnothing$.
If $P\preceq L$, then $P$ ends at the first exit of $L$ from $\mathscr H_i$,
so the union is disjoint. On $\mathcal X_\varsigma(\delta_{\mathrm{ref}})$,
$L'$ exits $\mathscr H_{m+1}$ by \eqref{cond:refresh-R2}.
Thus \eqref{cond:refresh-R1} and \eqref{cond:refresh-R3}, together with
monotonicity under truncation at earlier exits, give
\begin{equation}\label{eq:annulus-small-hitting}
 \mathcal X_\varsigma(\delta_{\mathrm{ref}})\subset E_{m+1}\subset\cdots\subset E_1.
\end{equation}

For $1\le i\le m$ and each $P$ in \eqref{eq:annulus-initial-segments},
we have $\{\theta_H\le T,\ P\preceq L\}=\bigcup_{t\ge0} E_{t,P}$, where
\begin{equation}\label{eq:inherited-law-decomposition}
 E_{t,P}=\{\theta_H\le t<T,\ \xi_t=F,\ Y_{t+1}=x,\ Y[t+1,T]\cap F=\varnothing\}.
\end{equation}
Indeed, on $\{\theta_H\le T,\ P\preceq L\}$ there is a last $t\ge\theta_H$
with $P\npreceq\xi_t$, since $x\notin H$ and $P\preceq\xi_T$.
By \Cref{lem:stack}\textup{(1)}, the next
step appends $x$ to $F$. Any later visit to $F$ would erase $x$,
so $Y[t+1,T]\cap F=\varnothing$. Conversely,
on $E_{t,P}$, $L=\LE(P\oplus Y[t+1,T])$ starts with $P$ by
\Cref{lem:stack}\textup{(1), (2)}, and $t$ is the last visit to $F$.
In particular, the events $E_{t,P}$ are disjoint for distinct $t$.

If $\PP^v(E_{t,P})>0$, then $c(F_{\mathrm{end}},x)>0$ since
$(Y_t,Y_{t+1})=(F_{\mathrm{end}},x)$ on $E_{t,P}$.
For $\Gamma=P$, $v=x$ and $s=s_i$, \Cref{lem:green-level-shell}
therefore gives the first two conditions in \eqref{eq:m-8-39}
and a pole satisfying \eqref{eq:m-8-42}.
Also, by \eqref{eq:refresh-scales}--\eqref{eq:refresh-scale-conditions}
and \eqref{eq:m-8-14}, we have $x\in A_1(z,r)$ and
$B(x,4\zeta r)\subset\Omega:=\Omega_2(z,r)$.

Since $\theta_H$ is a stopping time, the only condition in $E_{t,P}$
involving steps after $t+1$ is $Y[t+1,T]\cap F=\varnothing$.
As $x\notin F$, this is $A_{P,\Omega}$ in \eqref{eq:m-8-36} for the
random walk from $x$. The Markov property at the fixed time $t+1$ therefore
gives $\PP^x(A_{P,\Omega})>0$ and, conditionally on $E_{t,P}$,
\[
 Z:=Y[t+1,T]\sim\PP^x_{P,\Omega},\qquad
 L=\LE(P\oplus Z).
\]
Moreover, $u_F(z)\le u_P(z)<\delta_{\mathrm{ref}}\le\delta_{\mathrm{cb}}(\zeta)$.
By applying \Cref{prop:signed-conditioned-crossing-family} to $Z$ with $s=s_i$,
we obtain a random set $K$ for which the event in \eqref{eq:m-8-45}
has conditional probability at least $q_{\mathrm{cb}}$ given $E_{t,P}$.

For $y\in B(x,\zeta r/8)$, we have
\[
 \varsigma(d(y,z)-s_{i+1})\le J+\zeta r/8-\Delta
 <-\varepsilon_{\mathrm{gh}}\ell.
\]
By \eqref{eq:m-8-12}, this implies $P\cup B(x,\zeta r/8)\subset\mathscr H_{i+1}$.
On the event in \eqref{eq:m-8-45}, $Z$ stays in $B(x,\zeta r/8)$
through time $t_{\mathrm{comp}}$, so \eqref{eq:m-8-46} gives
\[
 K\subset\LE(P\oplus Z[0,t_{\mathrm{comp}}])\subset\mathscr H_{i+1}.
\]
For each $y\in K$, the initial segment ending at $y$ remains unchanged
throughout the rest of $Z$, since its first change would erase $y$ by
\Cref{lem:stack}\textup{(1)}, contradicting \eqref{eq:m-8-46}.
Thus, if $L$ leaves $\mathscr H_{i+1}$, it visits all of $K$ before its first exit.

Since $K\subset B(z,5r)$, the capacity bound in \eqref{eq:m-8-45},
together with \eqref{eq:m-8-33}, \eqref{eq:m-3-17} and
\eqref{eq:m-6-1}, gives
\begin{equation}\label{eq:refresh-ball-hitting}
 u_K(z)\ge(c_G/r)\capacity_D(K)\ge(c_G/r)\capacity(K)\ge\delta_{\mathrm{ref}}.
\end{equation}
This excludes $E_{i+1}$. Hence, by \eqref{eq:m-8-45},
$\PP^v(E_{i+1}\mid E_{t,P})\le 1-q_{\mathrm{cb}}$.
Since $E_{i+1}\subset E_i$, summing over the disjoint events in
\eqref{eq:annulus-initial-segments} and \eqref{eq:inherited-law-decomposition} yields
\begin{equation}\label{eq:refresh-conditional-failure}
 \PP^v(E_{i+1})=\sum_{P,t}\PP^v(E_{i+1}\cap E_{t,P})
 \le(1-q_{\mathrm{cb}})\PP^v(E_i).
\end{equation}
Iteration and \eqref{eq:annulus-small-hitting} give
$\PP^v(\mathcal X_\varsigma(\delta_{\mathrm{ref}}))\le(1-q_{\mathrm{cb}})^m<p_{\mathrm{fail}}$.
\end{proof}

\subsection{Hittability in annuli}\label{sec:m-sec10}

A loop-erased path crossing a wide annulus must also cross many
smaller concentric annuli. In this subsection, we show that the
path is typically hittable in a positive fraction of these annuli.

For $z\in V$ and $0<R_1<\cdots<R_I$, we write $A_{1,i}=A_1(z,R_i)$.
We assume that the sets $\Omega_2(z,R_i)$ in \eqref{eq:m-9-13}
are pairwise disjoint.

\subsubsection{Bounds on the number of visits}

\begin{definition}[Visits to concentric annuli]\label{def:radial-level-processes}
For a finite or infinite path $\omega$, we set $U_0=0$ and define
the entrance and exit times for $j\ge1$ by
\begin{equation}\label{eq:annulus-visit-times}
 S_j=\inf\Bigl\{k\ge U_{j-1}:\omega_k\in\bigcup_{i=1}^I A_{1,i}\Bigr\},
 \qquad
 U_j=\inf\{k>S_j:\omega_k\notin\Omega_2(z,R_{i(j)})\}.
\end{equation}
Here $k$ ranges over the indices of $\omega$, with $\inf\varnothing=\infty$.
If $S_j=\infty$, we set $U_j=\infty$.
Otherwise $\omega_{S_j}\in A_{1,i(j)}$ determines $i(j)$ uniquely, and
$\ell(j)=\#\{1\le k\le j:i(k)=i(j)\}$ counts visits to this annulus up to $S_j$.
\end{definition}

We state \Cref{lem:radial-visits} using the following hypotheses
and notation.
\begin{enumerate}[label=\textup{(H\arabic*)},ref=H\arabic*,start=15,
leftmargin=*,itemsep=0pt,topsep=3pt,parsep=0pt]
\item\label{set:radial-visits:1} $n\ge N_A(o)$, $z\in V$ and $I$ is a positive integer.
\item\label{set:radial-visits:2}
The sets $\Omega_2(z,R_i)$ are pairwise disjoint,
$n^{1/2}\le R_1<\cdots<R_I\le n$ and
$B(z,32R_I)\subset B(o,8n)$.
\end{enumerate}
\begin{enumerate}[label=\textup{(S\arabic*)},ref=S\arabic*,start=9,
leftmargin=*,itemsep=0pt,topsep=3pt,parsep=0pt]
\item\label{set:radial-visits:3} For $\omega=X[0,\infty)$, we write $N=\#\{j\ge1:S_j<\infty\}$ for the total number of visits.
\end{enumerate}

The next lemma bounds $N$ and hence the number of annuli visited
many times.

\begin{lemma}\label{lem:radial-visits}
Assume Conditions $\mathrm{(A)}$ and $\mathrm{(G)}$.
There exist $C<\infty$, $\rho\in(0,1)$ and $N_{\rm visits}<\infty$
such that, under \eqref{set:radial-visits:1} and \eqref{set:radial-visits:2},
for $n\ge N_{\rm visits}$ we have
\begin{equation}\label{eq:m-10-12}
 \sup_{x\in V}\PP^x(N\ge m)
 \le C\sqrt{R_I/R_1}\,\rho^{m-1}\qquad(m=1,2,\ldots).
\end{equation}
\end{lemma}

\begin{proof}
We set $\mathcal F_k=\sigma(X_i:0\le i\le k)$ for $0\le k\le\infty$
and $H_k=g(X_k,z)$ for finite $k$.
By \eqref{eq:green-normalization-network},
\[
 M_k:=H_k+\frac{1}{\pi(z)}\sum_{i=0}^{k-1}\one_{\{X_i=z\}}
\]
is a martingale. For stopping times $S\le T$, so is
$(M_{k\wedge T})_{k\ge0}$.
Since $M_k-H_k$ is nondecreasing,
$(H_{k\wedge T})_{k\ge0}$ is a nonnegative supermartingale.
With $H_\infty=0$, conditional Fatou's lemma gives, on $\{S=k\}$ for each finite $k$,
\[
 \EE^x(H_T\mid\mathcal F_k)
 \le\liminf_{m\to\infty}\EE^x(H_{m\wedge T}\mid\mathcal F_k)\le H_k.
\]
As $T=\infty$ on $\{S=\infty\}$, it follows that
$\EE^x(H_T\mid\mathcal F_S)\le H_S$. By concavity, the same inequality
holds for $\sqrt H$.

On $\{S_j<\infty\}$, $U_j<\infty$
almost surely since $\Omega_2(z,R_{i(j)})$ is finite. By
\eqref{eq:m-9-14}, $d(X_{U_j},z)/d(X_{S_j},z)$ is at most $1/2$
or at least $2$. Both distances are at least $n^{1/2}/3$ for large
$n$, so \eqref{eq:m-3-15} gives, uniformly in $j$,
\[
 D_j:=H_{U_j}/H_{S_j}\notin(2/3,3/2),\qquad
 \frac{2\sqrt{D_j}}{1+D_j}
 =\frac{2}{\sqrt{D_j}+1/\sqrt{D_j}}\le\frac{2\sqrt6}{5}=:\rho<1.
\]
Since $S_j\le U_j\le S_{j+1}$, optional sampling yields
\[
 \EE^x\bigl(\sqrt{H_{S_{j+1}}}\mid\mathcal F_{S_j}\bigr)
 \le\EE^x\bigl(\sqrt{H_{U_j}}\mid\mathcal F_{S_j}\bigr)
 \le\frac{\rho\sqrt{H_{S_j}}}{2}
 \bigl(1+\EE^x(D_j\mid\mathcal F_{S_j})\bigr)
 \le\rho\sqrt{H_{S_j}},
\]
where we set $D_j=0$ on $\{S_j=\infty\}$.
On $\{N\ge j\}=\{S_j<\infty\}$, \eqref{eq:m-3-15} gives
$c/\sqrt{R_I}\le\sqrt{H_{S_j}}\le C/\sqrt{R_1}$, so iteration proves
\eqref{eq:m-10-12}.
\end{proof}

\subsubsection{Annulus visits and crossings of the final loop erasure}

In \Cref{lem:annulus-induction}, we consider a finite graph path
$\omega$ and an initial segment $L_*=(v_0,\ldots,v_\ell)$ of
$\LE(\omega)$. The assumptions and notation are as follows.
\begin{enumerate}[label=\textup{(H\arabic*)},ref=H\arabic*,start=17,
leftmargin=*,itemsep=0pt,topsep=3pt,parsep=0pt]
\item\label{set:annulus-induction:1}
$n\ge N_A(o)$, $z\in V$, $n^{1/2}\le R\le n$, $B(z,32R)\subset B(o,8n)$,
$M\ge9$ is an integer, $\varsigma\in\{-1,+1\}$ and $\delta_{\mathrm{ref}}>0$.
\end{enumerate}
\begin{enumerate}[label=\textup{(S\arabic*)},ref=S\arabic*,start=10,
leftmargin=*,itemsep=0pt,topsep=3pt,parsep=0pt]
\item\label{set:annulus-induction:radii} We put
\begin{equation}\label{eq:m-10-20}
 A_1=A_1(z,R),\qquad A_2=A_2(z,R),\qquad
 \varepsilon_M=(M+2)^{-1},\qquad \Delta=\varepsilon_M R.
\end{equation}
\item\label{set:annulus-induction:2} For a single radius $R$, we denote the times
$S_j,U_j$ in \eqref{eq:annulus-visit-times} by $\sigma_j,\tau_j$, respectively,
and put $N_R=\#\{j:\sigma_j\le\len\omega\}$.
For $1\le j\le N_R$, we say that the $j$th visit is \emph{completed}
if $\tau_j\le\len\omega$.
\item\label{set:annulus-induction:levels} We define
\begin{equation}\label{eq:m-10-25}
 q(x)=\varsigma d(x,z),\qquad
 h_0=\begin{cases}R,&\varsigma=+1,\\-2R,&\varsigma=-1,\end{cases}
 \qquad h_m=h_0+m\Delta\quad(1\le m\le M).
\end{equation}
\end{enumerate}
\begin{enumerate}[label=\textup{(H\arabic*)},ref=H\arabic*,start=18,
leftmargin=*,itemsep=0pt,topsep=3pt,parsep=0pt]
\item\label{hyp:annulus:cross} We assume that $\Delta>2J$ and that $L_*$ satisfies
\begin{equation}\label{eq:m-10-34}
 q(v_0)\le h_0,\qquad \max_{x\in L_*}q(x)\ge h_0+R.
\end{equation}
\end{enumerate}
\begin{enumerate}[label=\textup{(S\arabic*)},ref=S\arabic*,start=13,
leftmargin=*,itemsep=0pt,topsep=3pt,parsep=0pt]
\item\label{set:annulus-induction:3} For each completed visit $j\le M$,
$\mathcal X_j^\varsigma$ denotes the event in \eqref{set:refresh:6} with
$\delta=\delta_{\mathrm{ref}}$, $r=R$, $\varepsilon_{\mathrm{lev}}=\varepsilon_M$ and
\begin{equation}\label{eq:m-10-26}
 s=\varsigma h_{j-1},\qquad
 \widehat\gamma=\LE(\omega[0,\sigma_j]),\qquad Y=\omega[\sigma_j,\tau_j].
\end{equation}
\end{enumerate}
\begin{enumerate}[label=\textup{(H\arabic*)},ref=H\arabic*,start=19,
leftmargin=*,itemsep=0pt,topsep=3pt,parsep=0pt]
\item\label{hyp:annulus:visits} The visits satisfy
\begin{equation}\label{eq:m-10-35}
 N_R\le M,\qquad
 \tau_j\le\len\omega\quad\text{and}\quad
 \mathcal X_j^\varsigma\text{ does not occur}\qquad(1\le j\le N_R).
\end{equation}
\end{enumerate}

A later visit to the annulus may erase a hittable segment.
In the proof of the next lemma, we find one that survives by
looking at where $L_*$ first crosses each radial level in
\eqref{eq:m-10-25}.

\begin{lemma}\label{lem:annulus-induction}
Under \eqref{set:annulus-induction:1}--\eqref{hyp:annulus:visits}, we have
\begin{equation}\label{eq:m-10-37}
 \PP^z(T_{A_2\cap L_*}<\tau_{B(z,8R)})\ge\delta_{\mathrm{ref}}.
\end{equation}
\end{lemma}

\begin{proof}
For $0\le m\le M$, we put
\begin{equation}\label{eq:m-9-1}
 k_m=\min\{k:q(v_k)>h_m\},\qquad t_m=\max\{t:\omega_t=v_{k_m}\}.
\end{equation}
By \eqref{eq:m-10-34}, we have $1\le k_m\le\ell$. Since the edge from
$v_{k_m-1}$ to $v_{k_m}$ has an endpoint in $B(z,2R)$ for either sign,
\eqref{eq:m-3-2} gives
\begin{equation}\label{eq:annulus-first-level}
 h_m<q(v_{k_m})=\max_{0\le k\le k_m}q(v_k)\le h_m+J.
\end{equation}
Thus $k_0<\cdots<k_M$ and $v_{k_m}\in A_1$, since $h_M=h_0+R-2\Delta$.
By the definition of $s_i$ and $u_i$ immediately before \Cref{lem:stack},
$v_{k_m}=\omega_{s_{k_m}}$ and
\[
 t_m=\max\{t:s_{k_m}\le t\le\len\omega,\ \omega_t=\omega_{s_{k_m}}\}=u_{k_m}.
\]
In particular, $t_0<\cdots<t_M$. Truncating $\omega$ at $t_m$ preserves the indices
$u_0,\ldots,u_{k_m}$, and $\omega_t\notin L_*[0,k_m]$ for $t_m<t\le\len\omega$.
It follows from \Cref{lem:stack}\textup{(1)} that
\begin{equation}\label{eq:final-initial-segment}
 \LE(\omega[0,t_m])=L_*[0,k_m]\preceq\LE(\omega[0,t])\qquad(t_m\le t\le\len\omega).
\end{equation}

The visit numbers $b_m$ determined by $\sigma_{b_m}\le t_m<\tau_{b_m}$
satisfy $1\le b_0\le\cdots\le b_M\le N_R\le M$.
Hence $j=\min\{0\le m\le M:b_m\le m\}$ exists and $j\ge1$.
By minimality, $b_{j-1}>j-1$, so
\[
 j\le b_{j-1}\le b_j\le j,\qquad
 \sigma_j\le t_{j-1}<t_j<\tau_j.
\]
For this visit, \eqref{eq:m-10-26} and \eqref{eq:m-9-14} give
$Y\subset A_2$. By \Cref{lem:stack}\textup{(1)} and \eqref{eq:m-2-6},
\begin{equation}\label{eq:visit-restriction}
 \xi_{t-\sigma_j}=\Res_{A_2}\bigl(\LE(\omega[0,t])\bigr)
 \qquad(\sigma_j\le t\le\tau_j).
\end{equation}
Here $H=A_2\cap\{q\le h_{j-1}+J\}$ and $Q_\varsigma=\{q\ge h_j\}$
by \eqref{eq:m-8-2} and \eqref{eq:refresh-terminal-set}.
Combining \eqref{eq:annulus-first-level}--\eqref{eq:visit-restriction}, we obtain
\[
 \xi_{t_{j-1}-\sigma_j}\subset H,\qquad
 v_{k_j}\in Q_\varsigma,\qquad
 \Res_{A_2}(L_*[0,k_j])\preceq\xi_{\tau_j-\sigma_j}.
\]
Consequently \eqref{cond:refresh-R1} and \eqref{cond:refresh-R2} hold,
and the definition of $L'$ in \eqref{set:refresh:5} gives
$L'\preceq\Res_{A_2}(L_*[0,k_j])$.
Since \eqref{eq:m-10-35} rules out \eqref{cond:refresh-R3},
$L'\subset A_2\cap L_*$ implies \eqref{eq:m-10-37}.
\end{proof}

\subsubsection{Inward and outward estimates}

It remains to estimate the probability that the test random walk
misses the path at every scale. The setting for
\Cref{thm:annular-outward} is as follows.
\begin{enumerate}[label=\textup{(H\arabic*)},ref=H\arabic*,start=20,
leftmargin=*,itemsep=0pt,topsep=3pt,parsep=0pt]
\item\label{set:annular-estimates:1} The parameters satisfy
\[
 n\ge N_A(o),\qquad z\in B(o,4n),\qquad
 n\ge r>s\ge n^{1/2},\qquad B(z,32r)\subset B(o,8n).
\]
\item\label{set:annular-estimates:2} $X^1$ and $X^2$ are independent
copies of the random walk.
\end{enumerate}
\begin{enumerate}[label=\textup{(S\arabic*)},ref=S\arabic*,start=14,
leftmargin=*,itemsep=0pt,topsep=3pt,parsep=0pt]
\item\label{set:annular-estimates:filtration} The filtration of $X^1$ is given by
$\mathcal F_k^{(1)}:=\sigma(X^1_0,\ldots,X^1_k)$ for $k\ge0$.
\item\label{set:annular-estimates:3} For each integer $T\ge0$, we put
$\mathcal L_T=\LE(X^1[0,T])$. We say that $L_*\preceq \mathcal L_T$ crosses
$A=B(z,r)\setminus B(z,s)$ if
\begin{equation}\label{eq:m-10-59}
 L_*\cap B(z,s)\ne\varnothing,\qquad L_*\not\subset B(z,r).
\end{equation}
For each such segment we write
\begin{equation}\label{eq:m-10-60}
 \psi(L_*)=\sup_{y\in B(z,s)}\PPtwo^y\bigl(
 X^2[0,\tau_{B(z,r)}^{(2)}]\cap L_*\cap A=\varnothing\bigr).
\end{equation}
\end{enumerate}

The next theorem shows that, with high probability, every
initial segment of $\mathcal L_T$ crossing $A$ is hittable,
simultaneously for all times $T$.

\begin{theorem}\label{thm:annular-inward}\label{thm:annular-outward}\label{cor:all-prefix-annuli}
Assume Conditions $\mathrm{(A)}$ and $\mathrm{(G)}$.
For every $K>0$, there exist deterministic constants
$\chi_K>0$, $C_K<\infty$ and $N_K<\infty$
such that, under \eqref{set:annular-estimates:1} and \eqref{set:annular-estimates:2},
for $n\ge N_K$ and every $x_0\in V$ we have
\begin{equation}\label{eq:m-10-81}
 \PPone^{x_0}\bigl(\exists\,T\ge0,\ \exists\,L_*\preceq \mathcal L_T\text{ crossing }A
 \text{ with }\psi(L_*)>(s/r)^{\chi_K}\bigr)\le C_K(s/r)^K.
\end{equation}
\end{theorem}

\begin{proof}
We set
\begin{equation}\label{eq:m-10-61}
 b=64,\qquad I=\left\lfloor\log_b\frac{r}{32s}\right\rfloor.
\end{equation}
If $I<6$, then $s/r>1/(32b^6)$, so \eqref{eq:m-10-81} holds with
$C_K=(32b^6)^K$. We therefore assume $I\ge6$ and put
\begin{equation}\label{eq:m-10-62}
 R_i=b^is,\qquad A_{2,i}=A_2(z,R_i)
 \qquad(1\le i\le I).
\end{equation}
Since $b=64$ and $R_I\le r/32$, the sets $A_{2,i}$ are pairwise
disjoint and satisfy
\begin{equation}\label{eq:m-10-80}
 A_{2,i}\subset B(z,r)\setminus B(z,s)\qquad(1\le i\le I).
\end{equation}

We use \Cref{def:radial-level-processes} and \eqref{set:radial-visits:3}
for $X^1[0,\infty)$ and put
$\mathcal F_\infty^{(1)}=\sigma(X^1_k:k\ge0)$.
With $\rho$ from \Cref{lem:radial-visits}, we choose an integer $\lambda\ge1$
and $p_{\mathrm{fail}}\in(0,1/10)$ so that
\begin{equation}\label{eq:m-10-68}
 b^{1/2}\rho^\lambda\le b^{-K},\qquad
 2^\lambda p_{\mathrm{fail}}^{1/12}\le b^{-K}.
\end{equation}
For $M=24\lambda$ and $\varepsilon_M=(M+2)^{-1}$, we take
$\delta_{\mathrm{ref}}$ from \Cref{prop:signed-refresh} with parameters
$(p_{\mathrm{fail}},\varepsilon_M)$. For $N_K\ge N_{\rm visits}$
sufficiently large, $n\ge N_K$ implies
$n^{1/2}>N_{\mathrm{ref}}(p_{\mathrm{fail}},\varepsilon_M)$ and
$n^{1/2}>2(M+2)L_n$.
Since $R_I/R_1=b^{I-1}$, \eqref{eq:m-10-12} gives
\begin{equation}\label{eq:m-10-66}
 \PPone^{x_0}(N>\lambda I)
 \le C b^{(I-1)/2}\rho^{\lambda I}\le C b^{-KI}.
\end{equation}

The sign $\varsigma_i$ is $+1$ if $x_0\in B(z,R_i)$ and $-1$ otherwise.
For $1\le j\le\lambda I$ with $U_j<\infty$ and $\ell(j)\le M$, we set
\begin{equation}\label{eq:m-10-69}
 Z_j=\one_{\mathcal X_{\ell(j)}^{\varsigma_{i(j)}}},
 \qquad R=R_{i(j)},\qquad \omega=X^1[0,U_j]
\end{equation}
in the notation of \eqref{set:annulus-induction:3}, with $Z_j=0$ otherwise.
On $\{S_j<\infty\}$, the indices $i(j)$ and $\ell(j)$ are known at $S_j$,
and $U_j<\infty$ almost surely. Since the sets $\Omega_2(z,R_i)$
are pairwise disjoint, on this event we have
$(\sigma_{\ell(j)},\tau_{\ell(j)})=(S_j,U_j)$ for $R=R_{i(j)}$.
The strong Markov property and \Cref{prop:signed-refresh} therefore give
\begin{equation}\label{eq:m-10-70}
 \EEone^{x_0}(Z_j\mid\mathcal F^{(1)}_{S_j})\le p_{\mathrm{fail}}.
\end{equation}
As $Z_j$ is measurable with respect to $\mathcal F^{(1)}_{U_j}$
and $U_j\le S_{j+1}$, iteration yields
$\PPone^{x_0}(Z_j=1\text{ for all }j\in D)\le p_{\mathrm{fail}}^{\#D}$ for
every $D\subset\{1,\ldots,\lambda I\}$. A union bound gives
\begin{equation}\label{eq:m-10-71}
 \PPone^{x_0}\biggl(\sum_{j=1}^{\lambda I}Z_j\ge I/12\biggr)
 \le 2^{\lambda I}p_{\mathrm{fail}}^{I/12}\le b^{-KI}.
\end{equation}

Outside the events in \eqref{eq:m-10-66} and \eqref{eq:m-10-71}, we consider
any $T\ge0$ and $L_*\preceq \mathcal L_T$ satisfying \eqref{eq:m-10-59}.
We discard annuli with more than $M$ visits or a visit with $Z_j=1$,
as well as those with $x_0$ or $X^1_T$ in $\Omega_2(z,R_i)$.
The last condition excludes at most two indices, so the remaining set
$\mathcal G_T$ satisfies
\begin{equation}\label{eq:m-10-72}
 \#\mathcal G_T\ge I-N/M-\sum_{j=1}^{\lambda I}Z_j-2
 \ge I-I/24-I/12-2\ge I/2.
\end{equation}
For $i\in\mathcal G_T$, $X^1_T\notin\Omega_2(z,R_i)$, so each visit
with $\sigma_j\le T$ satisfies $\tau_j\le T$ for $R=R_i$.
Since either $d(x_0,z)<R_i$ or $d(x_0,z)\ge2R_i$, the inequalities
$s<R_i<2R_i<r$ and \eqref{eq:m-10-59} imply \eqref{eq:m-10-34}
with $\varsigma=\varsigma_i$.
Thus \Cref{lem:annulus-induction} gives
\begin{equation}\label{eq:m-10-73}
 F_i=L_*\cap A_{2,i},\qquad
 \PPtwo^z(T_{F_i}^{(2)}<\tau_{B(z,8R_i)}^{(2)})\ge\delta_{\rm ref}.
\end{equation}
For each such realization of $X^1$, \Cref{lem:annular-hit-comparison} yields
\begin{equation}\label{eq:m-10-74}
 \inf_{y\in B(z,R_i/6)}\PPtwo^y(T_{F_i}^{(2)}<\tau_{B(z,8R_i)}^{(2)})
 \ge q_{\rm hit}:=\min\{c_{\rm hit}\delta_{\rm ref},1/2\}>0.
\end{equation}
Since $s<R_1/6$, $8R_i+J<R_{i+1}/6$ for $i<I$ and $8R_I+J<r$,
the strong Markov property at the successive exits from $B(z,8R_i)$,
$i\in\mathcal G_T$ in increasing order, gives
\begin{equation}\label{eq:m-10-78}
 \sup_{y\in B(z,s)}\PPtwo^y\left(
 X^2[0,\tau_{B(z,r)}^{(2)}]\cap\bigcup_{i\in\mathcal G_T}F_i=\varnothing
 \right)
 \le(1-q_{\rm hit})^{I/2}.
\end{equation}
As $r/s<32b^{I+1}\le b^{2I}$, we obtain
\begin{equation}\label{eq:m-10-79}
 (1-q_{\rm hit})^{I/2}\le(s/r)^{\chi_K},\qquad
 \chi_K=\frac{-\log(1-q_{\rm hit})}{4\log b}>0.
\end{equation}
Since $\bigcup_{i\in\mathcal G_T}F_i\subset L_*\cap A$, this bounds $\psi(L_*)$
simultaneously for all $T$ and all such $L_*$. The exceptional probability is at most
$(C+1)b^{-KI}$ by \eqref{eq:m-10-66} and \eqref{eq:m-10-71}, and
$b^{-KI}\le (32b)^K(s/r)^K$ by \eqref{eq:m-10-61}.
\end{proof}

\subsection{Hittability in bounded domains}
\label{sec:hittability-bounded-domains}

In this subsection, we prove that a test random walk started near
the loop-erased path is likely to hit it before travelling far.
To make this estimate uniform in the starting point, we combine
\Cref{thm:annular-outward} with a covering argument.
We use the following hypotheses and notation in
\Cref{thm:main-hittability}.
\begin{enumerate}[label=\textup{(H\arabic*)},ref=H\arabic*,start=22,
leftmargin=*,itemsep=0pt,topsep=3pt,parsep=0pt]
\item\label{set:domain-hit:1}
$D$ is a bounded connected open subset of $\R^3$, $z_D\in D$,
$K>0$ and $J_0$ is a compact subset of $D_0=D-z_D$.
\end{enumerate}
\begin{enumerate}[label=\textup{(S\arabic*)},ref=S\arabic*,start=16,
leftmargin=*,itemsep=0pt,topsep=3pt,parsep=0pt]
\item\label{set:domain-hit:2}
We use $\mathcal D_n$, $\eta_{D,n}^x$, $H^{(n,D)}_{u,v}$ and
$H^{(n)}_{u,v}$ as in \Cref{def:domain}, and $\eta_n$ as in
\eqref{eq:m-2-8}.
\end{enumerate}

\begin{theorem}\label{thm:main-hittability}\label{cor:polyhedral-hittability}
Assume Conditions $\mathrm{(A)}$ and $\mathrm{(G)}$.
Under \eqref{set:domain-hit:1}, there are $\chi>0$,
$\varepsilon_0>0$ and $C<\infty$ such that, for
each fixed $0<\varepsilon<\varepsilon_0$ and all sufficiently large
$n$, we have, uniformly over $x\in\mathcal D_n$ with $(x-o)/n\in J_0$,
\begin{equation}\label{eq:general-hittability}
 \PP^x\{H^{(n,D)}_{\varepsilon^2n,\sqrt\varepsilon n}
                   (\eta_{D,n}^{x})>\varepsilon^\chi\}
 \le C\varepsilon^K.
\end{equation}
For $D=\mathbb B(0,1)$, $z_D=0$ and $J_0=\{0\}$, we also have
the bound
\[
 \PP^o\{H^{(n)}_{\varepsilon^2n,\sqrt\varepsilon n}(\eta_n)>
 \varepsilon^\chi\}\le C\varepsilon^K,
\]
where the supremum in $H^{(n)}$ is over all $y\in B(o,n)$
with $d(y,\eta_n)\le\varepsilon^2n$.
\end{theorem}

The values of $\chi,\varepsilon_0$ and $C$ may depend on $D,z_D,J_0,K$,
on $\kappa_{\log}$ in \eqref{eq:m-3-1} and on the constants in
\Cref{def:condition-A,def:condition-G}. For the threshold on $n$,
we also allow dependence on $o,\varepsilon$ and, in the quenched
case, the environment.

\begin{proof}
We consider a random walk $X^1$ started from $x$ and an independent
test random walk $X^2$. With $T=\tau_{\mathcal D_n}^{(1)}$, we put
$L=\LE(X^1[0,T])=\eta_{D,n}^{x}$ and
$\mathcal L_t=\LE(X^1[0,t])$ for $0\le t\le T$.
For a finite set $F\subset V$, we define
\[
 p_F(y):=\PPtwo^y\bigl(X^2[0,\tau_{B(y,\sqrt\varepsilon n)}^{(2)}]
                    \cap F=\varnothing\bigr).
\]
Thus the functional in \eqref{eq:general-hittability} is the
supremum of $p_L(y)$ over $y\in\mathcal D_n$ with $d(y,L)\le\varepsilon^2n$.

In the coupling used in the proof of \Cref{lem:radial-recovery},
we first sample the exit edge $(X^1_{T-1},X^1_T)=(u,u')$ according
to its law. Given this edge, $X^1[0,T-1]$ is a random walk bridge
from $x$ to $u$ in $\mathcal D_n$.
By \Cref{prop:finite-probe}, we may therefore take $X^1[0,T]$
to be the recovered bridge followed by $(u,u')$.
We write $F$ for the vertex set of the loop-catcher with $u'$
adjoined. Since $u'\notin\mathcal D_n$, \Cref{lem:blc-online-witness}
gives $L\subset F$ and, for each $w\in F$, a time $t\le T$
such that $X^1_t=w$ and $\mathcal L_t\subset F$.
In particular, if $w$ is a vertex of $F$ closest to $y$, then
\[
 d(y,\mathcal L_t)=d(y,F),\qquad
 p_F(y)\le\min\{p_L(y),p_{\mathcal L_t}(y)\}.
\]
Near $x$ we use $p_L(y)$. Farther from $x$, we estimate
$p_{\mathcal L_t}(y)$ simultaneously for all $t\le T$, since the
choice of $t$ may depend on the entire recovered path.

We put
\[
 a=\varepsilon^2n,\qquad s=2a,\qquad r=2\varepsilon n,\qquad
 s_0=4\varepsilon n,\qquad r_0=\sqrt\varepsilon n/2.
\]
For sufficiently small $\varepsilon$ and then sufficiently large $n$, we have
\[
 (n_D^\sharp)^{1/2}\le s<r<s_0<r_0<n\dist(J_0,D_0^c),\qquad
 r_0+s_0<\sqrt\varepsilon n.
\]
Since $n_D^\sharp=64R_Dn$, the location and scale conditions in
\eqref{set:annular-estimates:1} hold at scale $n_D^\sharp$ for both
pairs of radii and every centre in $B(o,R_Dn)$.

Every edge leaving $\mathcal D_n$ has its other endpoint outside
$\mathcal U_n$. Hence $X^1_T\notin B(x,r_0)$ and $L$ crosses
$B(x,r_0)\setminus B(x,s_0)$. Moreover,
$B(x,r_0)\subset B(y,\sqrt\varepsilon n)$ for $y\in B(x,s_0)$.
By applying \Cref{thm:annular-outward} at $x$ with exponent $2K$,
we obtain
\[
 \PPone^x\!\left(\sup_{y\in B(x,s_0)}p_L(y)>
 (8\sqrt\varepsilon)^{\chi_{2K}}\right)
 \le C(8\sqrt\varepsilon)^{2K},
\]
since $s_0/r_0=8\sqrt\varepsilon$.

We choose a maximal subset $\mathcal N\subset B(o,R_Dn)$ whose distinct
vertices have distance at least $a$. The balls $\mathbb B(v,a/2)$,
$v\in\mathcal N$, are pairwise disjoint and lie in $\mathbb B(o,R_Dn+a/2)$.
Comparing their volumes gives
\[
 \#\mathcal N\le\left(1+\frac{2R_Dn}{a}\right)^3\le C_D\varepsilon^{-6}.
\]
For $v\in\mathcal N$ with $d(v,x)\ge r$, each $\mathcal L_t$ that
intersects $B(v,s)$ crosses
$B(v,r)\setminus B(v,s)$, since $\mathcal L_t$ starts at $x$.
As $s/r=\varepsilon$ and $B(v,r)\subset B(y,\sqrt\varepsilon n)$
for $y\in B(v,s)$, \Cref{thm:annular-outward} with exponent $K+6$ gives
\[
 \PPone^x\!\left(\exists\,0\le t\le T:\ \mathcal L_t\cap B(v,s)\ne\varnothing,\;
 \sup_{y\in B(v,s)}p_{\mathcal L_t}(y)>\varepsilon^{\chi_{K+6}}\right)
 \le C\varepsilon^{K+6}.
\]

If $y\in B(o,R_Dn)\setminus B(x,s_0)$ and $d(y,\mathcal L_t)\le a$,
maximality gives $v\in\mathcal N$ with $d(v,y)<a$. Then
\[
 d(v,x)>s_0-a>r,\qquad d(v,\mathcal L_t)<2a=s.
\]
Consequently, outside an event of probability at most
$C(8\sqrt\varepsilon)^{2K}+C\varepsilon^{K+6}\#\mathcal N\le C'\varepsilon^K$,
we have, for $y\in B(o,R_Dn)$,
\[
 \begin{aligned}
 p_L(y)&\le\varepsilon^\chi
 &&\text{if }d(x,y)<s_0,\\
 p_{\mathcal L_t}(y)&\le\varepsilon^\chi
 &&\text{if }d(x,y)\ge s_0,\quad d(y,\mathcal L_t)\le a,\quad 0\le t\le T,
 \end{aligned}
\]
where $0<\chi<\min\{\chi_{2K}/2,\chi_{K+6}\}$ and $\varepsilon_0$ is
sufficiently small. Taking $t=T$ proves \eqref{eq:general-hittability}
by \eqref{eq:local-hittability-functional}.

For the set $F$ above we likewise obtain $p_F(y)\le\varepsilon^\chi$
whenever $y\in B(o,R_Dn)$ and $d(y,F)\le a$.
If $(y-o)/n$ ranges over a compact subset of $D_0$, then
\[
 d(y,X_T^1)\ge d(y,\mathcal U_n^c)>\sqrt\varepsilon n+J_{n_D^\sharp}
\]
for sufficiently small $\varepsilon$ and large $n$.
Thus the test random walk cannot reach $X_T^1$ even on its exit step,
so $p_{F\setminus\{X_T^1\}}(y)=p_F(y)$, as needed in the proof of
\Cref{lem:radial-recovery}.

Finally, for $D=\mathbb B(0,1)$ and $z_D=0$, we take $x=o$ and $J_0=\{0\}$.
Every edge from $\mathcal D_n$ to its complement leaves $B(o,n)$, so
\[
 T=\tau_{\mathcal D_n}^{(1)}=\tau_{B(o,n)}^{(1)},\qquad L=\eta_n.
\]
Since $B(o,n)\subset B(o,R_Dn)$, the estimates for $t=T$ hold for
every $y\in B(o,n)$ with $d(y,\eta_n)\le a$, including vertices
outside $\mathcal D_n$. Taking the supremum over these $y$ gives the
bound for $H^{(n)}$.
\end{proof}

\subsection{Estimates on the reference lattice for characterization}
\label{subsec:reference-hittability-proof}\label{sec:hittability-input}
We now prove \Cref{prop:multipath-hittability}.
The proof uses the hittability estimates of \cite[Lemmas~3.2--3.3]{SS}, a change
of measure by a Green function at a stopping time away from the
endpoint, and reversal near that endpoint. Finally, we prove the simplicity
result on the reference lattice needed to identify the LERW law.

Throughout this subsection, $X$ is simple random walk on $\delta\Z^3$,
and $D^\delta$, $Q^\delta$, and $\mathcal G^\delta$ are as in
\Cref{sec:bridge-convergence}. We use $B_\delta$ for lattice balls.
The estimates on $\Z^3$ below are applied after rescaling space by
$\delta^{-1}$.
\begin{proof}[Proof of \Cref{prop:multipath-hittability}]
By \Cref{prop:finite-probe}, the recovered bridges have the original joint law of independent random-walk bridges. Set
$s=\epsilon^2R_*$, $h=\epsilon^{5/4}R_*$ and
$L=\epsilon^{1/2}R_*$.
Choose $\epsilon$ so small that $32s<h$, $32h<L$, and
$L$ is less than one hundredth of the distance of $U$ from
$\partial D$, the distances of all endpoints from $\partial D$,
and all $|a_i-b_i|$. This choice remains fixed as $\delta\downarrow0$.
A fixed neighbourhood of $U$ whose closure lies in $D$ can be covered
by $O(s^{-3})$ cubes of side $s/4$. For each cube we choose a
lattice point $v$ within distance $\delta$ of its centre. For
sufficiently small $\delta$, its lattice points lie in
$B_\delta(v,s)$. Constants below may depend on the fixed endpoint list.

The simultaneous annular estimates for ordinary LERW are given in
\cite[Lemmas~3.2--3.3]{SS}. After rescaling, the inner radii in
lattice units exceed one for sufficiently small $\delta$.
By these estimates and Harnack's inequality, if the random walk starts outside
$B_\delta(v,2h)$, then, for every $M>0$, except with probability $C_M(s/h)^M$,
at every integer time $t$ for which $X_t$ lies in the given cube,
the annular part
\[
 \LE(X[0,t])\cap
 \bigl(B_\delta(v,h/2)\setminus B_\delta(v,8s)\bigr)
\]
is avoided from any point of $B_\delta(v,3s)$ with probability at
most $A_M(s/h)^{\kappa_M}$ before exit from $B_\delta(v,h/2)$.
Harnack's inequality applies on $B_\delta(v,8s)$ because the target
is outside this ball.

Write $a,b$ for the lattice endpoints $a_\delta,b_\delta$. The bridge law $\PP_D^{a,b}$, normalized by the Green function, assigns to
each finite path $\omega=(\omega_0,\ldots,\omega_m)$ in $D^\delta$
from $a$ to $b$ the mass $\frac{1}{\mathcal G^\delta(a,b)}
 \prod_{j=0}^{m-1}Q^\delta(\omega_j,\omega_{j+1})$.
Let $N$ denote the random length of the bridge and let
$\mathcal F_t=\sigma(X_0,\ldots,X_t)$ be the natural filtration of the
underlying random walk. For every stopping time $\tau$ and event
$E\in\mathcal F_\tau$, we have
\begin{equation}\label{eq:stopped-Doob-exact}
 \PP_D^{a,b}(E,\tau<N)=
 \frac{\EE^a[\one_{E,\,\tau<\tau_{D^\delta}}
       (\mathcal G^\delta(X_\tau,b)-\one_{\{X_\tau=b\}})]}{\mathcal G^\delta(a,b)}.
\end{equation}
Indeed, a path stopped at $x$ has total positive-length continuation
weight $\mathcal G^\delta(x,b)-\one_{\{x=b\}}$.
Summing the weights of these stopped paths proves the formula,
first for bounded $\tau$ and then by monotone convergence.
For a cube at distance greater than $2h$ from both endpoints,
we stop at the first time the annular bound fails and the current
vertex lies in that cube. This vertex is at distance at least $h$
from $b$, so \eqref{eq:green-normalization} bounds the change of
measure by $C/h$. The probability of failure is therefore at most
\begin{equation}\label{eq:probe-far-cube}
 C_M h^{-1}(s/h)^M.
\end{equation}

Near an endpoint we use the complete loop erasure $\eta$ of the
recovered bridge, which is contained in the random-walk loop-catcher. Its initial
segment through its first vertex outside $B_\delta(a,L/2)$ equals
$\LE(\omega[0,t])$ for a last-visit index $t$ of the final loop
erasure, and
$L/2\le |X_t-a|\le L/2+\delta$.
For the change of measure, we stop at the first integer time at which the centred
annular bound fails and the current vertex has distance in
$[L/2,L/2+\delta]$ from $a$.
For inner radius $8h$ and outer radius $L/2$, the centred
simultaneous estimate gives the avoidance bound
$A'_M(h/L)^{\kappa'_M}$ for some $\kappa'_M>0$ and bounds its
failure probability for the ordinary random walk by $C_M(h/L)^M$.
At this stopping time, by \eqref{eq:green-normalization}, the ratio in \eqref{eq:stopped-Doob-exact} is bounded by a constant independent of $h,L,\delta$, since $X_\tau$ stays a positive distance from $b$.
The same probability bound therefore holds for
the bridge. Harnack's inequality gives the corresponding avoidance
bound from $B_\delta(a,4h)$, and the complete loop erasure contains
the initial segment used in this bound.
Reversibility of the complete LERW law for normalized random-walk
bridges \cite[Section~9.5]{LawlerLimic} gives the estimate near $b$
by the same argument from $b$ to $a$.

For a vertex $w$ of the random-walk loop-catcher and a point $z\in U\cap\delta\Z^3$ such that $|z-w|\le s$, \Cref{lem:prefix-witness} gives a loop-erased initial
segment of a recovered bridge, ending at $w$ and contained in the
loop-catcher. If the cube containing $w$ is at distance greater
than $2h$ from both endpoints of that bridge, the estimate away from
the endpoints applies. Otherwise $z$ is within $4h$ of an
endpoint, so the estimate for the complete loop erasure applies.
In both cases the local test ball used above is contained in the
ball of radius $L$ about $z$.
A union bound over cubes and the finite endpoint list gives total
exceptional probability at most
\begin{equation}\label{eq:probe-error}
 C_M\{(h/L)^M+s^{-3}h^{-1}(s/h)^M\}.
\end{equation}
Since $s/h=h/L=\epsilon^{3/4}$, $M=12$ makes both terms tend to
zero. We choose $\eta_H$ below the positive powers in the two
avoidance bounds to absorb their constants.
The exceptional event is formulated entirely in terms of the
recovered bridges, whose joint law is the same for all $\lambda$.
This proves \eqref{eq:probe-hittability} uniformly in $\lambda$.
\end{proof}

The following lemma extends the simplicity result of~\cite[Theorem~1.2]{SS} to more general domains and to loop-erased random walk bridges.

\begin{lemma}\label{lem:reference-simple}
Let $D$ be a bounded connected open set satisfying \eqref{eq:domain-cone},
and let $a_\delta\in D^\delta$ tend to $a\in D$.
Every subsequential limit, as $\delta\downarrow0$, of the
loop erasure of nearest-neighbour simple random walk from
$a_\delta$ killed on leaving $D^\delta$ is a simple arc from $a$
to $\partial D$, with no other boundary contact.
For a normalized random-walk bridge from $a_\delta$ to
$b_\delta\to b\in D$, where $a\ne b$, every subsequential
limit of its loop erasure is a simple arc from $a$ to $b$,
compactly contained in $D$.
\end{lemma}
\begin{proof}
We follow the proof of \cite[Theorem~1.2]{SS}. Let $\gamma^\delta$ be the polygonal interpolation of the loop erasure, and write $\gamma^\delta[x,y]$ for its subarc between $x$ and $y$.

Fix a compact subset of $D$ away from the limiting endpoints and, for sufficiently small $\delta$, cover it by
$O(\epsilon^{-6})$ Euclidean balls $\mathbb B(v,\epsilon^2)$
with $v\in\delta\Z^3$. Let $T_{2i-1}$ and $T_{2i}$ be the successive entrance and exit times for $B_\delta(v,2\epsilon^2)$ and $B_\delta(v,\epsilon/2)$, respectively, and let $E_i$ be the event in \cite[(6.3)]{SS}. By the proof of \cite[Lemma~6.2]{SS}, there is $M>2$ such that, for sufficiently small $\delta$,
\[
 \PP^{a_\delta}(E_i)\le Ci\epsilon^7,\qquad
 \PP^{a_\delta}(T_{2i-1}<\infty)\le(C\epsilon)^{i-1}.
\]
Since the terminal vertex lies outside the local balls, \cite[Claim~6.3]{SS} applies to $X[0,\tau_{D^\delta}]$. For a normalized bridge of random length $N$, \eqref{eq:green-normalization} and \eqref{eq:stopped-Doob-exact} give
\[
 \PP_D^{a_\delta,b_\delta}(E_i,T_{2i}<N)
 \le C\PP^{a_\delta}(E_i),\qquad
 \PP_D^{a_\delta,b_\delta}(T_{2i-1}<N)
 \le C\PP^{a_\delta}(T_{2i-1}<\infty).
\]
For each ball, the probability of an eighth visit is $O(\epsilon^7)$.
Summing this bound and those for the first seven visits over the
covering balls shows that the probability of an $(\epsilon^M,\epsilon)$ quasi-loop centred in the compact set is $O(\epsilon)$ in both cases.

By \Cref{lem:stopped-walk-limit,lem:green-path-limit}, the underlying paths can be coupled with their Brownian limits to converge uniformly after increasing reparametrization. Almost surely, the stopped Brownian motion visits its starting point
only at time zero and first meets $\partial D$ at its terminal time.
The Brownian bridge almost surely stays in $D$ and visits $a$ and $b$
only at its initial and terminal times, respectively. Since the vertices of the loop erasure occur in chronological order along the underlying path, these properties exclude quasi-loops of macroscopic diameter in shrinking neighbourhoods of the endpoints and the boundary. Together with the interior estimate, this gives, for every $r>0$,
\[
 \lim_{s\downarrow0}\limsup_{\delta\downarrow0}
 \PP\left(\exists x,y\in\gamma^\delta:
 |x-y|<s,\ \diam\gamma^\delta[x,y]\ge r\right)=0.
\]

Along any fixed sequence of meshes tending to zero, we may replace the limsup by a supremum over the sequence, since each discrete curve is simple. Given $\alpha>0$, choose a continuous nondecreasing function $f:(0,\infty)\to(0,\infty)$ by applying this bound at dyadic values of $r$, so that with probability at least $1-\alpha$,
\(
 |x-y|\ge f(\diam\gamma^\delta[x,y])
\)
with $x\neq y$.
The argument of \cite[Lemma~6.7]{SS} then shows that every joint subsequential limit of the range and its endpoints is a simple arc with probability at least $1-\alpha$. Letting $\alpha\downarrow0$ completes the proof.
\end{proof}

\section{Universality of the uniform spanning tree}\label{sec:ust-universality}

\begin{manuscriptgroup}
We prove \Cref{thm:ust-universality}(a) by Wilson's algorithm. After
establishing convergence for finitely many branches, we approximate the
whole path ensemble by subtrees spanned by successively finer nets.
A capacity estimate controls the remaining vertices.

Throughout, $D$ satisfies \eqref{eq:domain-cone}, $D_0=D-z_D$, and
$\mathrm{(A)}$ and $\mathrm{(G)}$ hold. We work in $D_0$ with
\begin{equation}\label{eq:ust-rescaling}
 \iota_n(z)=\frac{z-o}{n},\qquad z\in\R^3;
\end{equation}
translation by $z_D$ gives the realization in $D$.
Write $J=J_{n_D^\sharp}\le L_{n_D^\sharp}$, with
$n_D^\sharp=64R_Dn$ as in \Cref{subsec:boundary-control}, so
$J/n\to0$. For $A\subset\R^3$, write $T_A=T_{A\cap V}$;
$d_{\mathrm H}$ denotes Euclidean Hausdorff distance.
Constants may depend on the fixed hypothesis data and $(D,z_D)$.
\end{manuscriptgroup}

\subsection{Wired spanning trees and the path ensemble}\label{subsec:ust-topology}

We identify the boundary with a single point and record the images of all paths in the tree, together with their endpoints. This is Schramm's topology for wired trees in a bounded domain \cite[pp.~230, 281]{Schramm}; see also the definition of the path ensemble in \cite[Section~2.1]{ACHS}.

\begin{manuscriptgroup}
Form the wired network by replacing every edge $\{x,y\}$ with
$x\in\mathcal D_n$, $y\notin\mathcal D_n$, by an edge from $x$ to
$\partial$, retaining its conductance and its label $y$. Parallel
boundary edges remain distinct. The spanning-tree law is
\begin{equation}\label{eq:ust-tree-law}
 \mathbf P_{D,n}(\mathcal T_{D,n}=t)
 =\frac1{\mathcal Z_{D,n}}\prod_{e\in t}c(e),
\end{equation}
where $\mathcal Z_{D,n}$ normalizes the weights. We use UST for this
weighted law, write $\mathbf E_{D,n}$ for its expectation, and $V(t)$
for the vertex set of $t$. Wilson's algorithm~\cite{Wilson} samples it
by starting from $\partial$ and successively adjoining independent
random walks, loop-erased and stopped on the existing tree. The law
is independent of the vertex order, with boundary labels retained.

On the infinite network, $\mathsf{FUSF}$ and $\mathsf{WUSF}$ denote
the free and wired exhaustion limits of the weighted spanning-tree
measures~\cite[Section~5]{BLPS}.
\end{manuscriptgroup}

\begin{proposition}[Free and wired infinite-volume trees]\label{prop:free-wired}
Under Conditions ${\normalcolor\ignorespaces \mathrm{(A)}}$ and $\mathrm{(G)}$,
$\mathsf{FUSF}=\mathsf{WUSF}$, and their common law is supported on
single spanning trees. Thus the free and wired infinite-volume USTs
are well defined and have the same law, $\mathsf{FUST}=\mathsf{WUST}$.
\end{proposition}

\begin{proof}
{\normalcolor\ignorespaces Fix vertices $x,y$ and independent walks $X,Y$ started there.
By transience, $L_m=\LE(X[0,m])$ converges locally almost surely to
$L_\infty=\LE(X[0,\infty))$.} For large $r$, apply \Cref{thm:annular-outward} with centre $x$, $n=8r$, $s=\sqrt{8r}$, $K=1$, and $T=m$; all its geometric conditions hold, and $y\in B(x,s)$. The event $L_m\subset B(x,r)$ has probability at most $\PP(X_m\in B(x,r))\to0$. Integrating the theorem's conditional avoidance estimate and letting $m\to\infty$ therefore gives
\[
 \PP\bigl(Y[0,\tau_{B(x,r)}]\cap L_\infty=\varnothing\bigr)
 \le (s/r)^{\chi_1}+C_1s/r.
\]
Letting $r\to\infty$ shows that $Y$ hits $L_\infty$ almost surely. Wilson's algorithm rooted at infinity \cite[Theorem~5.1]{BLPS} therefore puts $x$ and $y$ in the same wired component almost surely; countability of the vertex set makes $\mathsf{WUSF}$ a single tree. Finally, the standard monotone coupling has the wired forest contained in the free forest \cite[Section~5, Remark~5.8]{BLPS}. Every additional edge would create a cycle, so the two forests agree.
\end{proof}

We now return to wired trees in a bounded domain. Let  \(M_D=\overline{D_0}/\partial D_0\).
Its boundary point is again denoted by \(\partial\). For \(x,y\in D_0\),
the metric is \begin{equation}\label{eq:ust-wired-metric}
 d_D(x,y)=\min\{|x-y|,d(x,D_0^c)+d(y,D_0^c)\},
 \qquad d_D(x,\partial)=d(x,D_0^c).
\end{equation}
The map \(q_D:\R^3\to M_D\), equal to the identity on \(D_0\) and to
\(\partial\) on \(D_0^c\), is \(1\)-Lipschitz. We realize each abstract tree edge by a copy of \([0,1]\) and set \(\phi_n(\partial)=\partial\) and
\(\phi_n(v)=q_D(\iota_n(v))\) for \(v\in\mathcal D_n\). On each edge,
the map follows the image under \(q_D\circ\iota_n\) of the straight
segment between its endpoints. For a boundary edge, the outside
endpoint is specified by its label. Every edge image
has diameter at most \(J/n\). Intersections of spatial edge images do
not alter the abstract incidence relations.

More generally, for a compact metric space \(M\), let \(\mathfrak K(M)\) denote the space of nonempty compact subsets with its Hausdorff metric. Put
\begin{equation}\label{eq:ust-ensemble-space}
 \mathfrak P_D=
 \mathfrak K\bigl(M_D\times M_D\times\mathfrak K(M_D)\bigr),
\end{equation}
where the product carries the maximum metric and the outer space of compact sets carries the corresponding Hausdorff metric. We denote the resulting metric on \(\mathfrak P_D\) by \(d_{\mathrm{Sch}}\). The space \(\mathfrak P_D\) is easily checked to be compact. For an abstract finite tree \(t\) with continuous map \(\phi:t\to M_D\), define
\begin{equation}\label{eq:ust-ensemble}
 \Gamma(t,\phi)=
 \{(\phi(u),\phi(v),\phi([u,v]_t)):u,v\in t\}.
\end{equation}
The same definition is used for a continuous map into any compact metric
space. Here \([u,v]_t\) is the unique tree path, and
\([u,u]_t=\{u\}\). The set in \eqref{eq:ust-ensemble} is compact.
We abbreviate \(\Gamma(\mathcal T_{D,n},\phi_n)\) to
\(\Gamma_{D,n}\). Thus the third coordinate records each path as a
compact set, while its two endpoints are recorded separately.

Let \(U=D_0\), or let \(U\Subset D_0\) be a bounded connected
domain with smooth boundary. For \(x\in U\), choose \(x_n\in\mathcal D_n\)
with \(\iota_n(x_n)\to x\), and set
\begin{equation}\label{eq:ust-one-path}
 \eta_{U,n}^{x_n}=
 \LE\bigl(X[0,\tau_{\mathcal D_n\cap(o+nU)}]\bigr),\qquad X_0=x_n .
\end{equation}
The path includes its terminal vertex outside the set. For \(U=D_0\) and
\(x_n=o\), this is \(\eta_{D,n}\) from \Cref{def:domain}.

For fixed pairwise distinct points \(x^1,\ldots,x^k\in D_0\), choose
\(x_n^i\in\mathcal D_n\) with \(\iota_n(x_n^i)\to x^i\).
Let \(Q_n^k\) be the subtree of \(\mathcal T_{D,n}\) spanned by
\(\partial,x_n^1,\ldots,x_n^k\). If \(Q\subset\mathcal T_{D,n}\)
is a discrete subtree containing \(\partial\), put
\begin{equation}\label{eq:ust-stopping-set}
 F(Q)=(V(Q)\cap\mathcal D_n)\cup\mathcal U_n^c.
\end{equation}
For \(v\in\mathcal T_{D,n}\), write \([v,Q]_{\mathcal T_{D,n}}\)
for the path from \(v\) to its first point in \(Q\), and put
\begin{equation}\label{eq:ust-path-diameter}
 \Delta_n(v,Q)=
 \diam_{d_D}\phi_n([v,Q]_{\mathcal T_{D,n}}).
\end{equation}
For \(s,r>0\) and a closed set \(F\subset\R^3\) containing
\(\mathcal U_n^c\), define
\begin{equation}\label{eq:ust-qF}
 q_F(s,r)=
 \sup_{\substack{x\in\mathcal D_n\\\dist(x,F)\le s}}
 \PP^x\bigl(\diam X[0,T_F]>r\bigr).
\end{equation}
The supremum over an empty set is taken to be zero.

\subsection{Convergence of a loop-erased random walk}
\label{subsec:ust-one-path}

\begin{lemma}\label{lem:ust-one-path}
For \(U,x,x_n\) as in \eqref{eq:ust-one-path}, the rescaled trace
\(\iota_n(\eta_{U,n}^{x_n})\) and its rescaled terminal vertex converge
jointly in distribution, in the Hausdorff and Euclidean topologies
respectively, to \((K_{U,x},e_{U,x})\). The limiting law depends only on
\((U,x)\), and \(K_{U,x}\) is a simple arc from \(x\) to
\(e_{U,x}\in\partial U\), with no other boundary point.
\end{lemma}

\begin{manuscriptgroup}
\begin{proof}
For $U=D_0$, this is \Cref{thm:lerw-universality}(a).
For smooth $U\Subset D_0$, filling and the proof of \Cref{lem:component},
using the same base point $o$ at scale $Cn$, put $V\cap(o+nK)$ in the component of $x_n$ for every compact
$K\subset U$ and all large $n$. All other components lie
in a shrinking boundary neighbourhood. Their macroscopic loop mass tends
to zero by \Cref{cor:restriction}, since Brownian loops in $U$ are
compactly contained there. The stopped-walk, loop-convergence and local
hittability arguments therefore apply in the starting component.
The recovery identity, \Cref{thm:characterization} and \Cref{lem:reference-simple} identify
the simple-arc limit. The terminal point converges jointly by
\Cref{lem:stopped-walk-limit} and is its unique boundary point.
\end{proof}
\end{manuscriptgroup}

\subsection{Hittability of a finite subtree}\label{subsec:ust-hittability}

Let \(Q_n=Q_n^k\), with \(k\) and the limiting starting points fixed.
For later comparisons we express hittability, including killing at the
boundary, as a diameter bound uniform in the starting vertex.

\begin{lemma}\label{lem:ust-finite-hittability}
For every \(b>0\) and \(\lambda>0\),
\begin{equation}\label{eq:ust-finite-hittability}
 \lim_{a\downarrow0}\limsup_{n\to\infty}
 \mathbf P_{D,n}\bigl(q_{F(Q_n)}(an,bn)>\lambda\bigr)=0.
\end{equation}
\end{lemma}

\begin{manuscriptgroup}
\begin{proof}
By Wilson's algorithm, the $k$ complete root paths, with their labelled
outside endpoints, have the laws of $\eta_{D_0,n}^{x_n^i}$.
Apply \Cref{thm:main-hittability} and a finite union bound. Except on an
event whose probability tends to zero as $n\to\infty$ and then
$a\downarrow0$, a walk started within $an$ of their union hits it
before leaving its starting ball of radius $bn/4$, with probability
tending to one. Near the boundary, \eqref{eq:boundary-spatial} gives
\[
 \limsup_{n\to\infty}
 \sup_{\substack{x\in\mathcal D_n\\d(x,\mathcal U_n^c)\le an}}
 \PP^x(\tau_{B(x,bn/4)}<\tau_{\mathcal D_n})
 \le C_D(a/b)^{\theta_D}
\]
for small $b$; larger $b$ follow by monotonicity.
Since $J<bn/4$ eventually, a path of diameter greater than $bn$ must
leave that ball before its terminal time. This proves
\eqref{eq:ust-finite-hittability}.
\end{proof}
\end{manuscriptgroup}

\subsection{Order along a limiting arc}\label{subsec:ust-order}

Trace convergence does not by itself imply convergence of subpaths.
Here the order of the vertices in each loop erasure and the absence of
Brownian triple points determine the order along each limiting arc.

\begin{manuscriptgroup}
\begin{lemma}\label{lem:ust-subpaths}
Suppose the rescaled traces and terminal vertices of finitely many paths
from \Cref{lem:ust-one-path} converge jointly in distribution, together with
an additional random element in a Polish space. Every subsequence has a further subsequence along which these
random elements can be coupled, preserving their joint laws, so
that convergence is almost sure and the following holds
simultaneously for all paths.
Subpaths with rescaled endpoints tending to $u,v$ converge to the
limiting subarc $K[u,v]$, with $K[u,u]=\{u\}$.
This includes endpoints inside edges and applies in particular to
finitely many complete root paths in $\mathcal T_{D,n}$.
\end{lemma}
\begin{proof}
Adjoin to each path a generating walk sampled from its conditional law
given the loop erasure and terminal vertex. By
\Cref{lem:stopped-walk-limit}, their ordered curves are jointly tight.
Along a further subsequence, a Skorokhod coupling and increasing
reparametrizations give uniform
convergence to stopped Brownian representatives on $[0,1]$, without
constant terminal extensions. These have no triple points~\cite{DEKT}.
The limiting loop-erased traces are simple arcs by
\Cref{lem:ust-one-path}, so \Cref{lem:order} applies simultaneously.
Its uniform subpath assertion and $J/n\to0$ cover arbitrary endpoints,
including points inside edges. Applying $q_D$ gives the corresponding
assertion in $M_D$.
\end{proof}
\end{manuscriptgroup}

\subsection{Changing the stopping set}\label{subsec:ust-comparison}

\begin{lemma}\label{lem:ust-stopping-comparison}
Let \(F\subset\R^3\) be closed, with
\(\mathcal U_n^c\subset F\), and let \(X_0=x\in\mathcal D_n\).
Suppose \(\tau\le T_F\) is a stopping time such that
\(d(X_\tau,F)\le\delta\) almost surely. Set
\[
 \alpha=\LE(X[0,\tau]),\qquad \beta=\LE(X[0,T_F]).
\]
For \(0<\delta<r<R\),
\begin{equation}\label{eq:ust-two-stops}
 \PP^x\!\left(
   d_{\mathrm H}(\alpha,\beta)>R
   \ \text{or}\ 
   |\alpha_{\mathrm{end}}-\beta_{\mathrm{end}}|>r
 \right)
 \le q_F(\delta,r)+q_F(2r,R).
\end{equation}
The Hausdorff assertion holds for vertex ranges and for polygonal
interpolations. Moreover, for \(s,R>0\),
\begin{equation}\label{eq:ust-contact}
 \PP^x\!\left(
  \{v\in\beta:d(v,F)\le s\}
       \not\subset\overline{\mathbb B}(\beta_{\mathrm{end}},R)
 \right)\le q_F(s,R).
\end{equation}
\end{lemma}

\begin{manuscriptgroup}
\begin{proof}
The strong Markov property at $\tau$ gives
$\diam X[\tau,T_F]\le r$ except with probability $q_F(\delta,r)$.
On this event, let $\alpha_j$ be the earliest vertex of $\alpha$
visited by the continuation. The loop erasures agree up to $\alpha_j$,
and $d(\alpha_j,F)<2r$. Hence all their differing portions lie in
$X[\sigma,T_F]$, where $\sigma$ is the first entrance into the
$2r$-neighbourhood of $F$. A second application of the strong Markov
property bounds this set's diameter by $R$ except with probability
$q_F(2r,R)$. The differing portions share $\alpha_j$, and the endpoints
are within distance $r$. This proves \eqref{eq:ust-two-stops}, also for
polygonal interpolations since taking a convex hull preserves diameter.

For \eqref{eq:ust-contact}, we stop at the first time $k$ with
$d(X_k,F)\le s$. Every vertex in question and the terminal
vertex occur at or after this time; the strong Markov property gives
the bound $q_F(s,R)$.
\end{proof}
\end{manuscriptgroup}

\subsection{Convergence of finite subtrees}\label{subsec:ust-finite-starts}

\begin{proposition}\label{prop:ust-finite}
The path ensembles \(\Gamma(Q_n^k,\phi_n)\) converge in distribution.
Their limit depends only on \(D_0\) and \(x^1,\ldots,x^k\), and is the
path ensemble of a finite topological tree embedded in \(M_D\).
\end{proposition}

\begin{proof}
For \(k=1\), the assertion follows from \Cref{lem:ust-one-path,lem:ust-subpaths}.
Suppose it holds for \(k\), write \(Q_n=Q_n^k\), and put \(x=x^{k+1}\).
Conditional on \(Q_n\), the next step of Wilson's algorithm runs an
independent random walk from \(x_n=x_n^{k+1}\) until it hits
\(F_n:=F(Q_n)\). We write
\[
 \beta_n=\LE(X[0,T_{F_n}]),\qquad
 e_n=\iota_n(X_{T_{F_n}}),\qquad Z_n=\Gamma(Q_n,\phi_n).
\]
The last vertex is interpreted using its outside label if the random
walk exits the domain.

Let \(Q\) be the limiting tree, regarded as its image in \(M_D\), and
let \(Z=\Gamma(Q,\mathrm{id}_Q)\). Define the Euclidean compact sets
\begin{equation}\label{eq:ust-old-set}
 K_n=\partial D_0\cup
       \{z\in D_0:q_D(z)\in\phi_n(Q_n)\},\qquad
 K=\partial D_0\cup\{z\in D_0:q_D(z)\in Q\}.
\end{equation}
For compact sets \(A,A'\subset\overline{D_0}\) containing
\(\partial D_0\), the Euclidean Hausdorff distance equals the
Hausdorff distance between \(q_D(A)\) and \(q_D(A')\).
The projection of \(Z_n\) onto its first coordinate is \(\phi_n(Q_n)\).
Thus \(K_n\) is a continuous function of \(Z_n\), and
\((Z_n,K_n)\Longrightarrow(Z,K)\). Also, the Hausdorff distance from
\(K_n\) to
\(\partial D_0\cup\iota_n(V(Q_n)\cap\mathcal D_n)\) is at most \(J/n\).

Almost surely \(x\notin K\). Indeed, for \(1\le i\le k\), the path in \(Q\)
from \(x^i\) to \(\partial\) has the law of \(q_D(K_{D_0,x^i})\).
The coupling in \Cref{lem:radial-recovery} places \(K_{D_0,x^i}\) in a
stopped Brownian range, which avoids the prescribed point \(x\ne x^i\).

Fix \(\kappa>0\) and \(0<\delta<\kappa/4\). Consider the compact class
\[
 \mathcal C_\kappa=
 \{A\in\mathfrak K(\overline{D_0}):
       \partial D_0\subset A,\ d(x,A)\ge\kappa\}.
\]
For each \(A\in\mathcal C_\kappa\), we approximate \(d(\,\cdot\,,A)\)
by a smooth function \(f_A\) with uniform error less than
\(\delta/32\). Choosing a regular value
\(c_A\in(\delta/4,\delta/3)\) and taking the component of
\(\{f_A>c_A\}\) containing \(x\) gives a smooth domain
\(U_A\Subset D_0\). Its closure is a positive distance from \(A\),
and its boundary lies within distance \(\delta/2\) of \(A\).
These inequalities remain valid in the weaker form
\begin{equation}\label{eq:ust-domain-approximation}
 \dist(\overline{U_A},A')>\delta/8,\qquad
 \sup_{z\in\partial U_A}d(z,A')<\delta,
\end{equation}
in a sufficiently small Hausdorff neighbourhood of \(A\).

Write \(\mu\) for the law of \(K\). We choose these neighbourhoods as
open balls with \(\mu\)-null boundaries and take a finite cover
\(O_1,\ldots,O_m\) of \(\mathcal C_\kappa\).
Let \(U_1,\ldots,U_m\) be the corresponding smooth domains.
The sets
\[
 C_i=O_i\setminus\bigcup_{j<i}O_j\quad(1\le i\le m),
 \qquad C_0=\mathfrak K(\overline{D_0})\setminus\bigcup_{i=1}^mO_i
\]
are \(\mu\)-continuity sets, and
\begin{equation}\label{eq:ust-unused-cell}
 \mu(C_0)\le\PP(d(x,K)<\kappa).
\end{equation}
For \(K_n\in C_i\), \(i\ge1\), stop the independent random walk on
leaving \(\mathcal D_n\cap(o+nU_i)\); denote the resulting loop erasure
and rescaled endpoint by \(\alpha_n\) and \(a_n\).
For large \(n\), \(x_n\) belongs to \(\mathcal D_n\cap(o+nU_i)\). By
\eqref{eq:ust-domain-approximation}, the stopping time is at most
\(T_{F_n}\), and its exit vertex is at distance at most
\(\delta n+2J\) from \(F_n\).
On \(C_0\), set \((\iota_n(\alpha_n),a_n)=(\{\iota_n(x_n)\},\iota_n(x_n))\).

For Borel \(A\subset\mathfrak P_D\), set
\[
 \mu_{i,n}(A)=\mathbf P_{D,n}(Z_n\in A,\ K_n\in C_i).
\]
Let \(\nu_{i,n}\) be the law of the rescaled loop erasure and endpoint in \(U_i\),
with \(\nu_{0,n}\) the point mass specified above. Independence of the new
random walk gives
\begin{equation}\label{eq:ust-finite-mixture}
 \operatorname{Law}(Z_n,\iota_n(\alpha_n),a_n)
 =\sum_{i=0}^m
   \mu_{i,n}\otimes\nu_{i,n}.
\end{equation}
The measures \(\mu_{i,n}\) converge because \(K_n\) is a continuous
function of \(Z_n\) and the sets \(C_i\) are continuity sets.
For \(i\ge1\), \Cref{lem:ust-one-path} gives convergence
of \(\nu_{i,n}\) to a law depending only on \(U_i,x\), while
\(\nu_{0,n}\to\delta_{(\{x\},x)}\). Consequently
\eqref{eq:ust-finite-mixture} has the same limiting law for every graph.

We use the same random walk for \(\alpha_n\) and \(\beta_n\).
For \(2\delta<r<R\), \Cref{lem:ust-stopping-comparison} gives the
following upper bound for the probability that their rescaled traces
or terminal points differ by more than \(R\):
\begin{equation}\label{eq:ust-mixture-error}
 \mathbf P_{D,n}(K_n\in C_0)
 +\mathbf E_{D,n}q_{F_n}(2\delta n,rn)
 +\mathbf E_{D,n}q_{F_n}(2rn,Rn),
\end{equation}
for large \(n\). We use the maximum of the Hausdorff distance between
traces and the Euclidean distance between their terminal points.
The expectations tend to zero in the successive limits
\(\delta\downarrow0\), \(r\downarrow0\), after \(n\to\infty\),
by \Cref{lem:ust-finite-hittability} and \(0\le q_F\le1\).
We then let \(\kappa\downarrow0\) in \eqref{eq:ust-unused-cell}.
By compactness, the laws of
\((Z_n,\iota_n(\beta_n),e_n)\) have subsequential limits.
Comparing any two of these limits to the common limit in
\eqref{eq:ust-finite-mixture}, and finally letting
\(R\downarrow0\), proves that their joint limit \((Z,\beta,e)\)
is unique and independent of the graph.

\begin{manuscriptgroup}
By \eqref{eq:ust-contact}, \Cref{lem:ust-finite-hittability}, and the
$J/n$ comparison following \eqref{eq:ust-old-set}, every point of
$\beta\cap K$ equals $e$: take successively $n\to\infty$, the
neighbourhood width $a\downarrow0$, and the terminal radius $R\downarrow0$.
Conversely, $e_n\in\iota_n(\beta_n)$ and $d(e_n,K_n)\le J/n$ give
$e\in\beta\cap K$. Thus
\begin{equation}\label{eq:ust-one-contact}
 \beta\cap K=\{e\}.
\end{equation}
\end{manuscriptgroup}

The added path \(\beta_n\) is an initial segment of the complete
root path from \(x_n\) in \(Q_n^{k+1}\). This complete path, with its
final edge ending at the outside vertex specified by its label, has the law of
\(\eta_{D_0,n}^{x_n}\). In any further joint limit,
\Cref{lem:ust-one-path,lem:ust-subpaths} therefore identify \(\beta\) as a
simple subarc of that root path and give convergence of all its
subpaths. Put \(y=q_D(e)\) and \(\overline\beta=q_D(\beta)\).
By \eqref{eq:ust-one-contact}, \(\overline\beta\) meets \(Q\) only at
\(y\); it is a nondegenerate arc since \(x\notin K\).
Thus \(Q\cup\overline\beta\) is a finite embedded topological tree.

It remains to verify convergence of its path ensemble. For endpoints
both in \(Q_n\), this follows from the induction hypothesis; for
endpoints both in \(\beta_n\), it follows from \Cref{lem:ust-subpaths}. If one endpoint belongs to
each part, the connecting path is the union of the subpath to the
attachment vertex in each part. Their limits are the corresponding
two subarcs of \(Q\cup\overline\beta\). Every limiting endpoint pair
is approximated by such pairs, giving both Hausdorff inclusions.
The argument concerns abstract tree paths and so is unaffected by
crossings of discrete spatial edge images. This completes the induction.
\end{proof}

\subsection{Approximation of the whole tree}\label{subsec:ust-approximation}

Under {Conditions \({\normalcolor\ignorespaces \mathrm{(A)}}\) and \(\mathrm{(G)}\)}, a subtree generated by a sufficiently
dense finite set approximates every path of the UST. We successively
add denser vertex sets, using the outward estimate with scale parameter
\(n_D^\sharp\), and treat the remaining vertices by a capacity estimate.

For \(0<a<1\), choose a fixed maximal \(4a\)-separated finite subset
\(\mathcal A(a)\subset D_0\). It is \(4a\)-dense in \(D_0\) and has
at most \(C_Da^{-3}\) points. For every \(x\in\mathcal A(a)\), choose
a vertex \(x_n\in\mathcal D_n\) with
\[
 |x_n-o-nx|\le C_{\mathrm{fill}}L_{n_D^\sharp}.
\]
Such vertices exist for all sufficiently large \(n\), by
\eqref{eq:m-3-13} and \Cref{lem:component}.
Denote their set by \(A_{0,n}\), and the subtree
they span with \(\partial\) by \(Q_n(a)\).

The following proposition bounds the diameters of all paths from the tree
to this finite subtree.

\begin{proposition}\label{prop:ust-approximation}
Assume {Conditions \({\normalcolor\ignorespaces \mathrm{(A)}}\) and \(\mathrm{(G)}\)}. There are \(a_0>0\) and
\(C_D<\infty\) such that, for \(0<a<a_0\),
\begin{equation}\label{eq:ust-approximation}
 \limsup_{n\to\infty}
 \mathbf P_{D,n}\!\left(
   \sup_{v\in\mathcal T_{D,n}}\Delta_n(v,Q_n(a))
       >C_Da^{1/3}
 \right)\le C_Da^2.
\end{equation}
\end{proposition}

\begin{proof}
Write \(N=n_D^\sharp=64R_Dn\). Throughout the proof, \(n\) is sufficiently large
for the fixed \(a\). The set \(A_{0,n}\) is \(3an\)-separated and
\(5an\)-dense in \(\mathcal D_n\). Set \(a_j=2^{-j}a\).
For \(j\ge1\), extend \(A_{j-1,n}\) to a maximal
\(a_jn\)-separated subset \(A_{j,n}\) of \(\mathcal D_n\).
All these sets are chosen from the graph, independently of the tree.
Euclidean packing and maximality give
\begin{equation}\label{eq:ust-nets}
 \#A_{j,n}\le C_Da_j^{-3},\qquad
 \sup_{v\in\mathcal D_n}d(v,A_{j,n})\le5a_jn .
\end{equation}
Let \(Q_j\) be the subtree spanned by \(A_{j,n}\) and \(\partial\),
so \(Q_0=Q_n(a)\) and \(Q_j\subset Q_{j+1}\). Define
\begin{equation}\label{eq:ust-scales}
 j_n=\max\{j:a_jn\ge N^{1/2}\},\qquad
 s_j=16a_jn,\qquad r_j=a_j^{1/2}n .
\end{equation}
For small \(a\), the annular estimates apply with
\(N\ge r_j>s_j\ge N^{1/2}\), for all \(j<j_n\).
The required enlarged balls lie in \(B(o,8N)\).

For \(z\in A_{j,n}\) with \(d(z,\mathcal U_n^c)\ge2r_j\), let
\(\eta_z\) be its complete path to the root, with its final edge ending at the outside vertex specified by its label.
Its marginal law is that of a loop-erased random walk from \(z\) up to exit,
and it leaves \(B(z,r_j)\). Put
\[
 C_{j,z}=\eta_z\cap\bigl(B(z,r_j)\setminus B(z,s_j)\bigr).
\]
\Cref{thm:annular-outward}, \eqref{eq:m-10-81}, with \(K=12\), gives
\begin{equation}\label{eq:ust-outward}
 \mathbf P_{D,n}\!\left(
  \sup_{w\in B(z,s_j/2)}\PP^w(T_{C_{j,z}}>\tau_{B(z,r_j)})
      >(s_j/r_j)^{\chi_{12}}
\right)\le C(s_j/r_j)^{12}.
\end{equation}
Here \(\chi_{12}>0\) is the exponent in that theorem.
On the complementary event, the estimate in
\Cref{thm:annular-outward} is uniform in the starting point and gives
\[
 \sup_{w\in B(z,s_j/2)}
 \PP^w(T_{C_{j,z}}>\tau_{B(z,r_j)})
 \le (16a_j^{1/2})^{\chi_{12}}\le\tfrac12.
\]
The last inequality follows by decreasing
\(a_0\). By \eqref{eq:ust-nets} and a union bound, there is an event
\(E_j\in\sigma(Q_j)\) such that
\begin{equation}\label{eq:ust-good-tree}
 \mathbf P_{D,n}(E_j^c)\le C_Da_j^3,
\end{equation}
and, on \(E_j\), a random walk from any vertex \(w\in\mathcal D_n\) with
\(d(w,\mathcal U_n^c)>4r_j\) hits \(Q_j\) or exits \(\mathcal D_n\)
before leaving \(B(w,C_Dr_j)\), with probability at least \(1/2\).
Indeed, choose \(z\in A_{j,n}\) with \(d(w,z)\le5a_jn<s_j/2\);
then \(d(z,\mathcal U_n^c)>2r_j\).

For \(w\in\mathcal D_n\) with \(d(w,\mathcal U_n^c)\le4r_j\), {\normalcolor\ignorespaces apply
\eqref{eq:boundary-spatial} with \(a=4r_j\) and \(r=Mr_j\).
Since \(N^{1/2}\le r_j\le a_0^{1/2}n\) and \(e_N\to0\), choosing \(M\)
large and then \(a_0\) small gives
\(\PP^w(\tau_{B(w,Mr_j)}<\tau_{\mathcal D_n})\le 1/2\)
uniformly in \(j<j_n\) for large \(n\). On the complementary event
the walk exits \(\mathcal D_n\) strictly before leaving \(B(w,2Mr_j)\),
since \(J=o(r_j)\).}
Consequently, on \(E_j\),
\begin{equation}\label{eq:ust-one-trial}
 \inf_{w\in\mathcal D_n}
 \PP^w\bigl(T_{F(Q_j)}<\tau_{B(w,C_Dr_j)}\bigr)\ge c_*>0.
\end{equation}
Constants in the radii are fixed depending on \(D\); decreasing \(a_0\)
ensures that all the balls satisfy the restrictions in
\({\normalcolor\ignorespaces \mathrm{(A)}}\) {and \(\mathrm{(G)}\)}.

For \(v\in\mathcal D_n\), conditional on \(Q_j\), the path
\([v,Q_j]_{\mathcal T_{D,n}}\) has the law of the loop erasure of a
random walk from \(v\) stopped at
\(F(Q_j)\). This follows by starting from that vertex in the next step of Wilson's
algorithm. A random walk reaching distance
\(a_j^{1/3}n\) from its starting point must make at least
\(c_Da_j^{-1/6}\) successive displacements of size \(C_Dr_j\),
with the bounded last jump absorbed in the constant.
Iterating \eqref{eq:ust-one-trial} by the strong Markov property gives,
on \(E_j\),
\begin{equation}\label{eq:ust-branch-tail}
 \mathbf P_{D,n}\bigl(
   \Delta_n(v,Q_j)>2a_j^{1/3}\mid Q_j
 \bigr)\le C_D\exp\{-c_Da_j^{-1/6}\}.
\end{equation}
A union bound over \(v\in A_{j+1,n}\) and \(j<j_n\), together with
\eqref{eq:ust-good-tree}, bounds the total exceptional probability by
\begin{equation}\label{eq:ust-sum-errors}
 C_D\sum_{j<j_n}
 \left(a_j^3+a_j^{-3}e^{-c_Da_j^{-1/6}}\right)
 \le C_Da^2.
\end{equation}

For the remaining vertices, we use a deterministic capacity estimate.
Put
\[
 h_n=a_{j_n}n,\qquad
 N^{1/2}\le h_n<2N^{1/2},\qquad
 \Lambda_n={\normalcolor\ignorespaces N^{\delta_G}L_N}+\log n .
\]
For sufficiently large \(n\), we have \(j_n\ge1\), so maximality implies that
\(A_{j_n,n}\) is an \(h_n\)-net.
Fix \(w\in\mathcal D_n\). Suppose first that
\(d(w,\mathcal U_n^c)>C_Dh_n\).
Choose \(z\in A_{j_n,n}\) within distance \(h_n\) of \(w\).
The path from \(z\) to the root has a connected portion \(C\) of
diameter at least \(h_n\) inside \(B(w,C_Dh_n)\).
We now choose a larger ball \(B_w=B(w,C_D'h_n)\). The energy estimate for
connected sets and the capacity inequality in
\Cref{lem:energy-capacity,lem:connected-energy} give
\begin{equation}\label{eq:ust-small-capacity}
 \capacity_{B_w}(C)\ge c_D\,\frac{h_n}{\Lambda_n}.
\end{equation}
Choose \(C_D'\) large enough that
\(g_{B_w}(w,y)\ge c_D/h_n\) for \(y\in C\).
The last-exit formula and \eqref{eq:ust-small-capacity} yield
\begin{equation}\label{eq:ust-small-trial}
 \PP^w(T_{F(Q_{j_n})}<\tau_{B_w})\ge c_D/\Lambda_n .
\end{equation}
If \(w\) lies within distance \(C_Dh_n\) of the boundary, the
{\normalcolor\ignorespaces same boundary estimate with \(a=C_Dh_n\) and \(r=C_D'h_n/2\)
gives a lower bound of \(1/2\) in \eqref{eq:ust-small-trial} for \(C_D'\)
sufficiently large, since \(N^{1/2}\le h_n=o(n)\). Here}
{\normalcolor\ignorespaces \(h_n\asymp n^{1/2}\gg L_N\); moreover, \(\Lambda_n=o(n^{1/4})\) since \(\delta_G<1/6\).}
Thus \eqref{eq:ust-small-trial} holds uniformly in \(w\) and in the
realization of \(Q_{j_n}\).

\begin{manuscriptgroup}
Put $Q=Q_{j_n}$, $F=F(Q)$, $h=h_n$ and $d=n^{3/4}$.
Iteration of \eqref{eq:ust-small-trial} in successive balls of radius
$C_Dh$ gives
\begin{equation}\label{eq:ust-small-tail}
 p_n:=\sup_{y\in\mathcal D_n\setminus F}
 \PP^y\!\left(\max_{0\le k\le T_F}|X_k-y|\ge d/8\right)
 \le C_D\exp\{-c_D n^{1/4}/\Lambda_n\}.
\end{equation}
This bound is uniform in $Q$, and includes the terminal outside vertex
when the walk exits $\mathcal D_n$.

Cover $\mathcal D_n$ by $O_D((n/h)^3)$ Euclidean balls of radius $h$.
For one such ball $\mathbb B(z,h)$ put
$A=(\mathcal D_n\setminus F)\cap B(z,h)$, and skip empty $A$.
Conditionally on $Q$, run the Wilson extension with every vertex of $A$
before the other vertices. If all generating walks in this part stay
in $\mathbb B(z,d/4)$, all paths from $A$ to $Q$ lie in this ball,
including their attachment points, and have diameter at most $d/2$.

For $x\in A$, let $N_x$ be the total number of departures from $x$ during
the complete Wilson extension. In the arrow-stack construction
(see \cite[Section~4.1]{LyonsPeres}), this is
the number of popped arrows at $x$ plus its final tree arrow. The abelian
cycle-popping lemma \cite[Lemma~4.2]{LyonsPeres} makes $N_x$ independent
of the vertex order for fixed stacks. In the order starting at $x$, all
these departures occur during the first walk from $x$ to $F$. Hence
\begin{equation}\label{eq:ust-stack-departures}
 \mathbf E_{D,n}[N_x\mid Q]
 =\pi(x)g_{\mathcal D_n\setminus F}(x,x)
 \le C N^{\delta_G}\pi(x).
\end{equation}

Choose a sufficiently large fixed $K$, and let $S=V\setminus B(z,Kh)$.
If a generating walk from $A$ leaves $\mathbb B(z,d/4)$, one of its
 departures from $A$ reaches $S$ before returning to $A$ and then travels
at least $d/8$ from its first point in $S$ before attachment.
Here $Kh+J=o(d)$. At any departure from $x\in A$, the strong Markov
property and \eqref{eq:ust-small-tail} bound the conditional probability
of this event by
$\PP^x(T_S<T_A^+)p_n$. Killing on the current tree can only decrease it.

The last-exit formula and the Green lower bound at a vertex at distance
comparable to $h$ from $A$ give $\capacity(A)\le C_Dh$.
Such a vertex exists by \Cref{lem:green-filling}.
For a vertex $y$ on the first-exit shell of $B(z,Kh)$, the same formula
and $\mathrm{(G2)}$ give $\PP^y(T_A<\infty)\le C_D/K\le1/2$.
All points used lie in the fixed enlarged box for large $n$.
Thus the strong Markov property at $T_S$ implies
\[
 \sum_{x\in A}\pi(x)\PP^x(T_S<T_A^+)
 \le2\sum_{x\in A}\pi(x)\PP^x(T_A^+=\infty)
 =2\capacity(A)\le C_Dh.
\]
Summing the conditional bounds over the departures and applying
\eqref{eq:ust-stack-departures}, we see that the probability of a generating walk
from this ball leaving $\mathbb B(z,d/4)$ is at most
$C_D N^{\delta_G}h p_n$. Each ball may use its own Wilson ordering,
since the conditional law of the completed tree is order independent.
A union bound over the covering balls now gives
\begin{equation}\label{eq:ust-all-vertices}
 \mathbf P_{D,n}\!\left(
   \sup_{v\in\mathcal D_n}\Delta_n(v,Q_{j_n})>2n^{-1/4}
   \,\middle|\,Q_{j_n}\right)
 \le C_D(n/h)^3N^{\delta_G}h p_n=o(1).
\end{equation}
Indeed, the prefactor is $O_D(n^{2+\delta_G})$, whereas
$n^{1/4}/\Lambda_n$ grows faster than $\log n$ because $\delta_G<1/6$.
\end{manuscriptgroup}

On the complement of these exceptional events, project \(v\) onto
\(Q_{j_n}\), and then onto each of the smaller trees in succession.
For \(v\in Q_{j+1}\setminus Q_j\), the path from \(v\) to \(Q_j\) lies on
the path to \(Q_j\) from some vertex of \(A_{j+1,n}\).
For \(v\in Q_j\), the projection leaves \(v\) fixed.
Thus each level contributes at most one path diameter, and
\begin{equation}\label{eq:ust-projection-sum}
 \sup_{v\in\mathcal D_n}\Delta_n(v,Q_0)
 \le2n^{-1/4}+2\sum_{j<j_n}a_j^{1/3}
 \le2n^{-1/4}+C_Da^{1/3}.
\end{equation}
Points inside an edge add at most \(J/n\). For fixed \(a\), enlarge
\(C_D\) to absorb the terms tending to zero in \eqref{eq:ust-projection-sum}.
Equations \eqref{eq:ust-sum-errors}, {\normalcolor\ignorespaces \eqref{eq:ust-all-vertices}}, and
\eqref{eq:ust-projection-sum} prove \eqref{eq:ust-approximation}.
\end{proof}

\subsection{Completion of the proof}\label{subsec:ust-completion}

\begin{manuscriptgroup}
\begin{proof}[Proof of \Cref{thm:ust-universality}{(a)}]
For a finite tree $t$, a subtree $s\subset t$, and a continuous map
$\phi:t\to M_D$, projecting endpoints onto $s$ gives
\[
 d_{\mathrm{Sch}}\bigl(\Gamma(t,\phi),\Gamma(s,\phi|_s)\bigr)
 \le\sup_{v\in t}\diam\phi([v,s]_t).
\]
Indeed, if the projected endpoints differ, their connecting path loses
only its two endpoint portions; if they agree, the whole path stays
within the same bound of that common image. The reverse inclusion is
immediate. Applying this observation and \Cref{prop:ust-approximation}, we obtain
\begin{equation}\label{eq:ust-ensemble-approximation}
 \limsup_{n\to\infty}
 \mathbf P_{D,n}\!\left(
 d_{\mathrm{Sch}}(\Gamma_{D,n},\Gamma(Q_n(a),\phi_n))>C_Da^{1/3}
 \right)\le C_Da^2.
\end{equation}
By \Cref{prop:ust-finite}, the approximating ensembles converge to a
common law $\mu_{D,a}$, using the same finite net for every graph.
Compactness of $\mathfrak P_D$ gives subsequential limits $\nu$ of the
full ensembles. For $\|f\|_\infty\le1$ and $\operatorname{Lip}(f)\le1$,
\[
 \left|\int f\,\dd\nu-\int f\,\dd\mu_{D,a}\right|
 \le C_Da^{1/3}+2C_Da^2.
\]
Comparing any two subsequential limits through $\mu_{D,a}$ and letting
$a\downarrow0$ proves convergence to a graph-independent law.
After translation back to $D$, this law is independent of $z_D$,
since the characterization in \Cref{thm:characterization} and the
construction in \Cref{prop:ust-finite} commute with translations.
\Cref{thm:finite-lattice} identifies it with the lattice UST limit.
For a random network, apply the same argument in every realization
satisfying $\mathrm{(A)}$ and $\mathrm{(G)}$ to obtain the quenched
conclusion with this deterministic law.
\end{proof}
\end{manuscriptgroup}

\section{Inversion invariance}\label{sec:consequences}\label{sec:whole-space}
\leavevmode{}In this section, we extend Brownian recovery to the whole space and
combine it with Brownian inversion to prove \Cref{cor:inversion} on the inversion
invariance of the whole-space LERW scaling limit.
We then establish the corresponding covariance statements in bounded
domains (\Cref{rem:bdeddomain}). 

\subsection{Whole-space recovery and inversion}\label{subsec:whole-space}

Equip $\widehat{\R^3}=\R^3\cup\{\infty\}$ with its spherical metric.
Let $K_\infty$ denote the whole-space LERW scaling limit from $0$ to
$\infty$, oriented in that direction. Its construction from bounded
limits is recalled in the proof below. Set $\iota(x)=x/|x|^2$, with
$\iota(0)=\infty$ and $\iota(\infty)=0$.
Write \(B_R:=\mathbb B(0,R)\), let \(m_\infty\) be Brownian loop measure in
\(\R^3\), and let \(\mathcal L_\infty^1\) be its intensity-one soup.
For sets \(A,C\subset\widehat{\R^3}\), write \(m_\infty(A,C)\) for
the mass of loops meeting both \(A\cap\R^3\) and \(C\cap\R^3\).
For an infinite simple path \(K\) from \(0\) to \(\infty\), define
\(\mathcal D_\infty(K)\) as in \eqref{eq:decoration}, using
\(\mathcal L_\infty^1\) and taking closure in \(\widehat{\R^3}\).
Here ``infinite'' means that the path eventually leaves every bounded set;
equivalently, adjoining \(\infty\) gives a simple compact path in $\widehat{\R^3}$.
Throughout this section we identify each Brownian loop with its range.
All loop soups are independent of the paths they decorate.

The following lemma gives a whole-space version of Theorem \ref{thm:characterization}.
\begin{lemma}\label{lem:whole-space}
The law of \(K_\infty\) is the unique law on infinite simple
curves from \(0\) to \(\infty\), modulo increasing reparametrization,
such that
\begin{equation}\label{eq:whole-space-recovery}
 \mathcal D_\infty(K)\stackrel d=W[0,\infty)\cup\{\infty\},
\end{equation}
where \(W\) is Brownian motion started at \(0\).
\end{lemma}
\begin{proof}
We give the exhaustion argument in full, so that no whole-space
uniqueness statement is assumed. We use the crossing-loop estimate
\cite[Lemma~5.1]{JegoLupu26}:
\begin{equation}\label{eq:whole-space-loop-tail}
 m_\infty(\overline B_L,B_R^c)\le cL/R,\qquad R\ge2L.
\end{equation}

First we prove uniqueness using only the bounded-domain probes already
constructed in \Cref{prop:continuum-probe}. Fix finitely many pairs of distinct endpoints \((x_i,y_i)\), with repetitions allowed, and take the
corresponding probe \(C_R\) in \(B_R\). For two candidate laws
\(\mu_1,\mu_2\), set
\[
 X^R_{x,y}(K)=\frac{G_{B_R\setminus K}(x,y)}{G_{B_R}(x,y)},
 \qquad
 F^\infty_j(A)=
 \mathbb E_{\mu_j}\bigl[\one_{\{K\cap A=\varnothing\}}
                         e^{-m_\infty(K,A)}\bigr].
\]
The closed-decoration avoidance argument of
\Cref{cor:recovery}, localized using
\eqref{eq:whole-space-loop-tail}, applies to every compact
\(A\subset\R^3\). Hence \eqref{eq:whole-space-recovery} implies
\(F^\infty_1(A)=F^\infty_2(A)\).
Apply \Cref{prop:continuum-probe} with the compact obstacle
\(K\cap\overline B_R\) and use Fubini as in
\Cref{thm:moments}. On \(\{C_R\subset B_L\}\), the replacement
of \(m_{B_R}(K,C_R)\) by \(m_\infty(K,C_R)\) changes the integrand by
at most \(cL/R\). Therefore
\[
 \left|\mathbb E_{\mu_1}\prod_iX^R_{x_i,y_i}(K)
       -\mathbb E_{\mu_2}\prod_iX^R_{x_i,y_i}(K)\right|
 \le 2cL/R+2\mathbb P(C_R\not\subset B_L).
\]
The probe is contained in the union of its normalized Brownian
bridges. Each bridge in \(B_R\) is a whole-space normalized bridge
conditioned to stay in \(B_R\). Such whole-space bridges have finite
lifetime and compact trace, since \(G_{\R^3}(x,y)<\infty\).
Consequently the last probability tends to zero when first
\(R\to\infty\) and then \(L\to\infty\).
Monotone convergence of Green functions and bounded convergence
now give equality of all mixed moments of
\(G_{\R^3\setminus K}(x,y)/G_{\R^3}(x,y)\).
The local nonpolarity argument in
\Cref{lem:np} and the Green-coordinate argument of
\Cref{lem:injective} apply to infinite curves: the required
local finiteness of crossing loops follows from
\eqref{eq:whole-space-loop-tail}. The condition of local
nonpolarity is again Borel, using rational balls in \(\R^3\).
The moment-determinacy and measurable-reconstruction arguments of
\Cref{thm:moments} therefore identify the
law of the compactified range as well as  the oriented curve law.
This proves uniqueness.

For existence, let \(K^{(R)}\) have the radial LERW scaling-limit law
in \(B_R\). For the exhaustion it suffices to take \(R\) and the
intermediate radius \(S\) to be powers of two.
The comparison between finite and infinite LERW in
\cite[(10.2), proof of Theorem~10.1]{LiShiraishi}
couples initial segments through scale \(S\) with error \(O(S/R)\).
After first leaving that scale, either LERW can return to \(B_L\)
only if its underlying random walk does so; the standard
three-dimensional return bound is \(O(L/S)\).
By \cite[Proposition~10.2]{LiShiraishi} and lower semicontinuity of
total variation under weak convergence, the comparison passes to the
limiting stopped curves. The return estimate passes to the limit first
with slightly enlarged observation balls. Outside these return events,
the full traces in \(B_L\) agree with their stopped traces. Thus
\[
 d_{\rm TV}\bigl(\mathop{\rm Law}(K^{(R)}\cap B_L),
                 \mathop{\rm Law}(K_\infty\cap B_L)\bigr)
 \le c(S/R+L/S),\qquad L\ll S\ll R.
\]
The comparison in the cited source uses cubes for the intermediate
scale; enclosing balls give the displayed bound with adjusted constants.
In particular the local trace laws converge in total variation.
The same comparison makes every stopped initial segment of
\(K_\infty\) simple. Applying the return bound at increasing dyadic
scales shows that it eventually leaves every bounded set. Thus adjoining
\(\infty\) gives a simple compact path in $\widehat{\R^3}$, as required by the candidate class.
For fixed \(S\), we can therefore couple the traces in \(B_S\) to agree
with probability tending to one as \(R\to\infty\), independently of a
single whole-space loop soup.
On agreement there, their decorations inside \(B_L\), \(2L\le S\),
can differ only through a loop meeting both \(B_L\) and \(B_S^c\);
its probability is at most \(cL/S\) by
\eqref{eq:whole-space-loop-tail}.
But the \(B_R\)-decoration of \(K^{(R)}\) has the law of
\(W[0,\tau_{B_R}^{\mathrm B}]\), by \Cref{thm:characterization} and dilation.
Letting \(R\to\infty\) and then \(S\to\infty\) proves
\eqref{eq:whole-space-recovery} on every bounded observation set.
The endpoint at infinity is deterministic, completing the proof.
\end{proof}

\begin{proof}[Proof of \Cref{cor:inversion}]
The Brownian inversion and time-reversal identities
\cite{Yor85}, equivalently
\cite[Lemmas~3.3 and~3.5]{JegoLupu26}, give
\begin{equation}\label{eq:inverted-brownian-range}
 \iota\bigl(W[0,\infty)\cup\{\infty\}\bigr)
 \stackrel d=W[0,\infty)\cup\{\infty\}.
\end{equation}
For clarity concerning the endpoints, apply those identities first
to Brownian motion from \(x\ne0\) to infinity. Its inverted and
reversed trace is a normalized Brownian bridge from \(0\) to
\(\iota(x)\). Writing \(y=\iota(x)\), the bridge stopped upon leaving
\(B_S\) has density
\[
 \frac{G_{\R^3}(W_{\tau_{B_S}^{\mathrm B}},y)}{G_{\R^3}(0,y)}
 =1+O(S/|y|)
\]
relative to stopped Brownian motion, uniformly for \(|y|>2S\).
The same Doob-transform formula bounds its subsequent return probability
to \(B_L\) by \(CL/S\). Thus its compactified trace converges to the
Brownian trace as \(|y|\to\infty\). On the other side, Brownian traces
started at \(x\to0\) converge by translation, and inversion is continuous
on the compactification. This proves
\eqref{eq:inverted-brownian-range}.

By \cite[Lemma~4.1]{JegoLupu26},
\(\iota(\mathcal L_\infty^1)\) is again an intensity-one Brownian
loop soup and remains independent of \(\iota(K_\infty)\).
(Their inversion has an additional minus sign, removed by reflection
invariance.) Since \(\iota\) is a homeomorphism of
\(\widehat{\R^3}\), it preserves intersections and commutes with
closure. Thus
\[
 \mathcal D_\infty\bigl(\iota(K_\infty)\bigr)
 \stackrel d=\iota\bigl(\mathcal D_\infty(K_\infty)\bigr)
 \stackrel d=W[0,\infty)\cup\{\infty\}.
\]
The inverted path, with reversed orientation, is an infinite simple curve
from \(0\) to \(\infty\). Apply \Cref{lem:whole-space}.
\end{proof}

\begin{proposition}[Bounded-domain covariance]\label{rem:bdeddomain}
Let $D\subset\mathbb R^3$ satisfy \eqref{eq:domain-cone}.
All laws below concern unparametrized traces, and all decorations use an
independent intensity-one Brownian loop soup in $D$.

\smallskip
\noindent\emph{Interior point-to-point paths.}
Let $a_\delta,b_\delta\in D^\delta$ tend to distinct points $a,b\in D$.
We write $K_D^{a,b}$ for the scaling limit of the loop erasure of the
normalized random-walk bridge from $a_\delta$ to $b_\delta$ in $D^\delta$. It is a simple curve compactly contained in $D$, and its law is uniquely characterized, among such curves with endpoints $a,b$, by 
\[  \mathcal D_1^D(K_D^{a,b})  \overset{d}=\operatorname{tr}(\Gamma_D^{a,b}).\]

\smallskip
\noindent\emph{Paths to the boundary.}
Let $K_D^a$ have the radial law of \Cref{thm:characterization}, with starting point $a$, and write $\zeta(K)$ for the unique point of $K\cap\partial D$. For a continuous $f:\partial D\to[0,\infty)$ with
\[  Z_D^{a,f}:=\mathbb E^a[f(W_{\tau_D^{\mathrm B}})]>0,\]
define the law of $K_D^{a;f}$ by
\[ \frac{d\operatorname{Law}(K_D^{a;f})}      {d\operatorname{Law}(K_D^a)}(K) =\frac{f(\zeta(K))}{Z_D^{a,f}}.\]
Its decoration has the law of the stopped Brownian range weighted by $f(W_{\tau_D^{\mathrm B}})/Z_D^{a,f}$, and this recovery property uniquely characterizes its law among simple curves from $a$ with a single boundary contact. Equivalently, choose a bounded nonnegative continuous extension $\widetilde f$ of $f$ to $\mathbb R^3$. Weight the random walk started at $a_\delta$ and stopped on leaving $D^\delta$ by $\widetilde f$ at its terminal vertex, normalize, and take its loop erasure. Its scaling limit is $K_D^{a;f}$, independently of the chosen extension. The case $f\equiv1$ is the unconditioned exit path. Disintegration by the common exit point also gives the fixed-exit-point characterization for harmonic-measure-almost every $z\in\partial D$; it does not, by itself, assert convergence for arbitrary lattice approximations of a prescribed boundary point.

\smallskip
\noindent\emph{Inversion covariance.}
Suppose $0\notin\overline D$, set $\iota(x)=x/|x|^2$, and put $D'=\iota(D)$. Then $D'$ is again a bounded connected domain with a uniform exterior cone condition, and
\[ \iota(K_D^{a,b})\overset{d}= K_{D'}^{\iota(a),\iota(b)}.\]
For paths to the boundary, the corresponding statement is
\[ \iota(K_D^{a;f})\overset{d}=  K_{D'}^{\iota(a);f^\iota}, \qquad f^\iota(z)=\frac{f(\iota(z))}{|z|}, \quad z\in\partial D'.\]
Multiplying the exit weight by a positive constant does not change the normalized law. Let $K_D^{a,z}$ have the conditional law of $K_D^a$ given
$\zeta(K_D^a)=z$. For these conditional laws the endpoint factor
cancels, giving
\[ \iota(K_D^{a,z})\overset{d}= K_{D'}^{\iota(a),\iota(z)}\]
for harmonic-measure-almost every $z$.

\end{proposition}
\begin{proof}
For interior endpoints, take one pair in \Cref{prop:continuum-probe}. Compact containment and recovery along subsequences follow from  \Cref{lem:green-path-limit,prop:multipath-hittability,thm:decoration}. \Cref{lem:reference-simple} gives simplicity of these subsequential limits, including the endpoint and boundary localization for the normalized bridges. The local-nonpolarity and Green function moment arguments of \Cref{lem:np,thm:moments,lem:injective} apply with the bridge range in place of the stopped Brownian range: a normalized Brownian bridge meeting an interior ball contains there a nondegenerate Brownian interval and hence a nonpolar set, by absolute continuity on intervals away from its endpoints. Thus the local nonpolarity proof is unchanged; the probes are unchanged, and only the prescribed right-hand side of the recovery transform changes.  They give uniqueness and hence convergence of the full sequence.

For paths to the boundary, direct decoration leaves the unique boundary point unchanged. Weighting by $f$ therefore preserves the recovery property, with the same weight on the Brownian exit point. The terminal vertex of the rescaled discrete path is within $O(\delta)$ of $\partial D$ by bounded jumps. Its joint convergence with the curve, together with boundedness and continuity of $\widetilde f$, passes the normalized weighting to the limit, since the normalizing constants converge to $Z_D^{a,f}>0$. Any two such extensions differ by $o(1)$ uniformly in the shrinking boundary neighbourhood, so the limit is independent of the extension. The same identification argument gives uniqueness, and disintegration gives the almost-everywhere conditional statement.

Finally, the inversion identities of \cite[Lemmas~3.5 and~4.1]{JegoLupu26}, restricted to $D$, transport normalized bridges and the independent loop soup. For a stopped Brownian path, the transformed law is instead the Doob $h$-transform in $D'$, where $h(x)=|x|^{-1}$. Its density relative to Brownian motion started at $\iota(a)$ and stopped on exiting $D'$ is $h(W_{\tau_{D'}^{\mathrm B}})/h(\iota(a))$. This gives exactly the exit weight $f^\iota$ above. Inversion preserves intersections and closure, so transporting the recovery identities and applying uniqueness proves the covariance statements.
\end{proof}

\section{Examples}\label{sec:examples}
We verify the network hypotheses of Theorem~\ref{thm:ust-universality}\textup{(b)}
for finite-range lattice walks, {\normalcolor\ignorespaces more general periodic networks,}
i.i.d.~conductance models, and
uniformly regular orthogonal tilings.

\subsection{Symmetric finite-range lattice walks \texorpdfstring{\leavevmode{\normalcolor\ignorespaces and periodic networks}}{and periodic networks}}
Let $\Lambda=M\Z^3$, $M\in GL_3(\R)$, and let $a_0$ be a symmetric
nonnegative finite-support function on $\Lambda\setminus\{0\}$ whose
support generates $\Lambda$. Set
\begin{equation}\label{eq:lattice-normalization}
 \pi_* =\sum_z a_0(z),\quad Q=\sum_z a_0(z)zz^{\mathsf T},\quad
 \Phi=Q^{-1/2},\quad V=\Phi\Lambda,\quad
 v_*=\frac{|\det M|}{\sqrt{\det Q}}.
\end{equation}
The matrix $Q$ is positive definite by the generating assumption.
Transport the conductances $c(x,x+z)=a_0(z)$ by $\Phi$. In particular, the jump chain takes the displacement $\Phi z$ with probability
$a_0(z)/\pi_*$ and has covariance $\pi_*^{-1}I$.

\begin{theorem}\label{thm:finite-lattice}
This network satisfies $\mathrm{(A)}$ and $\mathrm{(G)}$ for every $\kappa_{\log}>0$, with thresholds independent of the base vertex. One can take
\begin{equation}\label{eq:lattice-constants}
\mathfrak g=v_*/(2\pi),\qquad \omega_{\rm G}(r)=Cr^{-2}.
\end{equation}
Period two and holding in the original probability-law convention
are allowed.
\end{theorem}
\begin{proof}
Finite range gives $\mathrm{(A)}$. The integer-coordinate covariance is
$\pi_*^{-1}M^{-1}QM^{-\mathsf T}$. The Green asymptotic
\cite[Theorem~4.3.1]{LawlerLimic}, divided by $\pi_*$ and transformed
by $\Phi$, gives, uniformly in the displacement,
\[
 g(u,v)=\frac{v_*}{2\pi|u-v|}+O(|u-v|^{-3}).
\]
Together with transience and translation invariance this proves
$\mathrm{(G)}$, with fixed thresholds and hence every
$\kappa_{\log}>0$. The cited estimate includes period two.
For a symmetric probability law $p$ that allows holding steps,
set $a_0(z)=p(z)$ for $z\ne0$. Deleting the holding steps preserves
loop erasure and leaves $Q=\sum_zp(z)zz^{\mathsf T}$ unchanged.
Self-loops never enter a spanning tree.
\end{proof}

In original coordinates the Green leading term is
$|\det M|\{2\pi\sqrt{\det Q}|Q^{-1/2}(x-y)|\}^{-1}$.
A scalar radial asymptotic is appropriate without changing coordinates
only when $Q$ is scalar. Since invertible linear maps commute with
loop erasure and act continuously on range and path-ensemble spaces,
the limits in a domain $D$ in original coordinates are the
$Q^{1/2}$-images of the isotropic limits in $Q^{-1/2}D$.
\begingroup
\normalcolor\ignorespaces 
\paragraph{Periodic networks.}
More generally than the previous example, let $\cG=(V,c)$ be a connected finite-range embedded
network invariant (including its conductances) under translations by
$\Lambda=M\Z^3$, with finitely many vertex orbits. Let $F$ be a set of orbit representatives, put $\Pi=\sum_{v\in F}\pi(v)$,
and define the effective covariance matrix of the jump chain
in the original coordinates by
\begin{equation}\label{eq:periodic-effective-covariance}
 \Sigma=\lim_{m\to\infty}\frac{1}{m}
 \EE^x\big[(X_m-x)(X_m-x)^{\mathsf T}\big],
\end{equation}
where the limit exists and is independent of the starting
vertex $x\in V$ (cf.\ \cite[Chapter~1, Section~7]{Asm}). Set $Q=\Pi\Sigma$. Then, after the linear change of
coordinates $\Phi=Q^{-1/2}$, the network satisfies $\mathrm{(A)}$
and $\mathrm{(G)}$ for every $\kappa_{\log}>0$, with
\[
 \mathfrak g=\frac{|\det M|}{2\pi\sqrt{\det Q}},
 \qquad \omega_{\rm G}(r)=Cr^{-1}.
\]
Indeed, writing each vertex as $v+Mk$ with $v\in F$ and $k\in\Z^3$,
the jump chain is a Markov additive process with a finite internal
state space. Its internal chain has stationary law $\pi(v)/\Pi$,
and reversibility implies zero stationary mean displacement.
Since $(v,k)\mapsto v+Mk$ is a bijection from $F\times\Z^3$ onto $V$,
connectedness gives irreducibility of the joint chain and hence of the internal chain.
The usual finite-state martingale corrector argument shows that
the limit in \eqref{eq:periodic-effective-covariance} exists,
is independent of the starting vertex, and is positive definite.
Finite range ensures that the moment condition in
\cite[Theorem~1]{Uchiyama07} holds with $m=1$. Thus, in the original coordinates,
\[
 g(x,y)=\frac{|\det M|}{2\pi\Pi\sqrt{\det\Sigma}\,
 |\Sigma^{-1/2}(x-y)|}+O(|x-y|^{-2}).
\]
Here the stationary weight of the target vertex type in the occupation
Green function cancels upon division by $\pi(y)$, and the error is
uniform over the finitely many vertex types. This proves $\mathrm{(G2)}$
after applying $\Phi$. Transience and periodicity give $\mathrm{(G1)}$,
and finite range gives $\mathrm{(A)}$.
\par\endgroup

\subsection{I.i.d.~conductances and supercritical percolation}
Let the nearest-neighbour edge conductances $(c_e)$ on $\Z^3$
be i.i.d.~with common law $\nu$ supported on $\{0\}\cup[c_-,c_+]$,
where $0<c_-\le c_+<\infty$ and $p:=\nu((0,\infty))>p_c(\Z^3)$.
Under the corresponding product law $\PP_\nu$, let $V=\Cinf$ be
the unique infinite positive-conductance cluster, retaining the sampled
conductances. Set

\begin{equation}\label{eq:percolation-clocks}
 \theta=\PP_\nu(0\in V),\qquad
 \mathfrak g=\frac{1}{2\pi\theta\sigma_{\mathrm V}^2}.
\end{equation}
Here $\sigma_{\mathrm V}^2 I$ is the limiting covariance of the
variable-speed walk with jump rate $c_{xy}$ from $x$ to $y$.

\begin{theorem}\label{thm:percolation}
There is a deterministic $\kappa_0(\nu)$ such that for every
$\kappa_{\log}\ge\kappa_0(\nu)$ this network satisfies
$\mathrm{(A)}$ and $\mathrm{(G)}$ almost surely, simultaneously at every base vertex.
All comparison constants are
deterministic; only eventual thresholds depend on the environment.
One may take
\begin{equation}\label{eq:percolation-constants}
 J_n=1,\qquad \omega_{\mathrm G}(r)=Cr^{-1/2}.
\end{equation}
\end{theorem}
\begin{proof}

It suffices to normalize $c_+=1$: multiplying all conductances
by a constant rescales $g$ inversely and $\sigma_{\mathrm V}^2$ by that constant.
Dario--Gu \cite[Theorem~1.2, $\delta=1/2$]{DG} give an elliptic
threshold $M(y)$ with a uniform stretched-exponential tail such that
\begin{equation}\label{eq:percolation-green-input}
 \left|g(x,y)-\frac{\mathfrak g}{|x-y|}\right|
 \le C|x-y|^{-3/2}\qquad(x,y\in V,\ |x-y|\ge M(y)).
\end{equation}
Their occupation kernel equals $g(x,y)$ since each visit of the
jump chain to $y$ contributes mean holding time $1/\pi(y)$.
Take $h_n=C_0(\log n)^k$. In any fixed box of side $O(2^j)$,
the union bound over poles costs at most $C2^{3j}e^{-cj^{ks}}$,
where $s>0$ is the tail exponent of $M$.
Choose $ks>1$. Borel--Cantelli and comparison between successive dyadic
scales give, eventually, $M(y)\le h_n$ for every pole in the box
of size $O(n)$. Intersecting over integer box multiples covers all base vertices.

Fix any $\delta_G\in(0,1/6)$ and choose $\kappa_0>k$.
Then $h_n=o(L_n)$ and $h_n^3=o(n^{\delta_G})$.
The nearest-neighbour edges give $\mathrm{(A)}$ with $J_n=1$. For $y\in B(o,16n)$ put $D=B(y,h_n)$
and let $\tau$ be its exit time. The killed diagonal $g_D(y,y)$ is the
effective resistance from $y$ to the wired complement, since its potential
solves the Dirichlet problem with unit current at $y$. A simple exit
path in the infinite cluster has at most $\#D+1\le Ch_n^3$
edges of resistance at most $c_-^{-1}$.
Hence $g_D(y,y)\le Ch_n^3$. At the exit point
\eqref{eq:percolation-green-input} gives $g(X_\tau,y)\le C/h_n$.
The strong Markov identity
$g(y,y)=g_D(y,y)+\EE^y g(X_\tau,y)$ now proves $\mathrm{(G1)}$.
Finally, \eqref{eq:percolation-green-input} gives $\mathrm{(G2)}$
with relative error $O(r^{-1/2})$.
\end{proof}

When $p=1$, this is the uniformly elliptic model on $\Z^3$
and $\theta=1$. In this case, Rayleigh's principle even gives the
uniform bound $g(x,x)\le c_-^{-1}R_{\mathrm{eff}}^{\Z^3}(0,\infty)$,
where the resistance on the right is for unit conductances.
For $c_e\equiv1$, $\theta=1$ and $\sigma_{\mathrm V}^2=2$, giving
$\mathfrak g=1/(4\pi)$ for the unweighted unit-conductance lattice.

\subsection{Orthogonal tilings}\label{subsec:orthogonal-tilings}
In a Voronoi tiling the segment joining two neighbouring sites is perpendicular to the facet shared by their cells. An orthogonal tiling has the same perpendicularity property, with a marked point in each cell in place of the Voronoi site. Bou-Rabee and Gwynne~\cite[Theorem~A]{BouRabeeGwynne} proved that, under their mesh and regularity assumptions, the walk with the facet conductances below, stopped on leaving a bounded Lipschitz domain, converges to stopped Brownian motion modulo time parametrization. For the uniformly regular three-dimensional tilings considered here, we prove a quantitative Green function estimate, which in particular verifies (G2).

Let $(P_v)_{v\in V}$ be a locally finite face-to-face tiling of $\R^3$ by
convex polytopes with marked points $v$. Suppose that for fixed
$0<r_0\le r_1<\infty$,
\[
  \mathbb B(v,r_0)\subset P_v\subset\overline{\mathbb B(v,r_1)}
  \qquad(v\in V).
\]
Join $v$ and $w$ when their cells share a facet $F_{vw}$. Suppose $w-v$
is normal to this facet, and give the edge conductance
$c_{vw}=|F_{vw}|/|w-v|$, where $|F_{vw}|$ is its area
\cite{BouRabeeGwynne}. This includes the Voronoi tiling of every
uniformly separated, relatively dense set of sites in $\R^3$.

\begin{proposition}\label{prop:orthogonal-tilings}
For every $\kappa_{\log}>0$ the tiling network satisfies
$\mathrm{(A)}$ and $\mathrm{(G)}$. Uniformly as $|x-y|\to\infty$,
\[
  g(x,y)=\frac1{4\pi|x-y|}+O(|x-y|^{-6/5}).
\]
Consequently the wired UST has the limit of
Theorem~\ref{thm:ust-universality}\textup{(a)}. The stopped LERW and
the loop-catcher at each fixed intensity in $[0,1]$ have the limits of
Theorem~\ref{thm:lerw-universality}\textup{(a)} and \textup{(b)}, respectively.
\end{proposition}

\begin{proof}
A generic segment between two cell interiors crosses only facets, so the
graph is connected. The marks are $2r_0$-separated and $r_1$-dense,
and adjacent marks are at distance at most $2r_1$. Decomposing $P_v$
into pyramids with apex $v$ gives $\pi(v)\asymp |P_v|\asymp1$,
since the heights lie in $[r_0,r_1]$. This proves
$\mathrm{(A)}$. All comparison constants below
depend only on $r_0,r_1$.

For a finite $S\subset V$, write
\[
 c(\partial S)=\sum_{v\in S,\,w\notin S}c_{vw}.
\]
Since $|v-w|\le 2r_1$ for adjacent vertices, Euclidean
isoperimetry on $\bigcup_{v\in S}P_v$, together with
$\pi(v)\asymp |P_v|$, gives
\[
 c(\partial S)\ge c\pi(S)^{2/3}.
\]
For a finitely supported function $h$, write
\[
 \|h\|_{p,\pi}=\Big(\sum_v\pi(v)|h(v)|^p\Big)^{1/p},
 \qquad
 \mathcal E(h)=\frac12\sum_{v,w}c_{vw}(h(v)-h(w))^2.
\]
By the layer-cake representation, Minkowski's inequality and
the isoperimetric inequality above, every nonnegative finitely
supported function $b$ satisfies
\[
 \begin{aligned}
 \|b\|_{3/2,\pi}
 &\le \int_0^\infty \pi(\{b>t\})^{2/3}\,dt\\
 &\le C\int_0^\infty c(\partial\{b>t\})\,dt\\
 &=\frac C2\sum_{v,w}c_{vw}|b(v)-b(w)|.
 \end{aligned}
\]
Applying this to $b=|h|^4$ and using Cauchy--Schwarz gives
\[
 \begin{aligned}
 \|h\|_{6,\pi}^4
 &\le C\sum_{v,w}c_{vw}|h(v)-h(w)|
                   (|h(v)|^3+|h(w)|^3)\\
 &\le C\mathcal E(h)^{1/2}\|h\|_{6,\pi}^3.
 \end{aligned}
\]
Thus we obtain the Sobolev inequality
\[
 \|h\|_{6,\pi}^2\le C\mathcal E(h).
\]
Interpolating between $L^1(\pi)$ and $L^6(\pi)$ yields
\[
 \|h\|_{2,\pi}\le
 \|h\|_{1,\pi}^{2/5}\|h\|_{6,\pi}^{3/5},
\]
and hence the Nash inequality
\[
 \|h\|_{2,\pi}^{10/3}
 \le C\mathcal E(h)\|h\|_{1,\pi}^{4/3}.
\]
By approximation, the latter inequality extends to
$L^1(\pi)\cap L^2(\pi)$.

Let $\widetilde q_t$ be the heat kernel obtained by Poissonizing
the discrete-time random walk at rate one. For the relation
between the continuous- and discrete-time heat kernels, see
\cite[Chapter~5]{Barlow17}.
Writing $f_t=\widetilde q_t(v,\cdot)$ and
$H(t)=\|f_t\|_{2,\pi}^2$, we have $\|f_t\|_{1,\pi}=1$ and
\[
 H'(t)=-2\mathcal E(f_t)\le -cH(t)^{5/3}.
\]
Integration of this differential inequality, together with
symmetry and the semigroup identity, gives
\[
 \widetilde q_{2t}(v,v)=H(t)\le Ct^{-3/2},
 \qquad t>0.
\]
The even return densities $q_{2m}(v,v)$ are nonincreasing
in $m$, by the $L^2(\pi)$ contraction property of the
transition operator. If $N_m$ is a Poisson random variable
with mean $m$, then
\[
 \widetilde q_m(v,v)=\EE[q_{N_m}(v,v)]
 \ge q_{2m}(v,v)\,
       \PP(N_m\le 2m,\ N_m\text{ is even}).
\]
The probability on the right is bounded below by a positive
constant uniformly over integers $m\ge1$. Indeed,
$\PP(N_m\text{ is even})=(1+e^{-2m})/2$, while
$\PP(N_m>2m)\le 1/m$ by Chebyshev's inequality.
It follows that $q_{2m}(v,v)\le Cm^{-3/2}$.
By symmetry, the semigroup identity and Cauchy--Schwarz,
for $m\ge2$ and $k=\lfloor m/2\rfloor$,
\[
 q_m(v,w)\le
 \big(q_{2k}(v,v)q_{2(m-k)}(w,w)\big)^{1/2}
 \le Cm^{-3/2}.
\]
The same bound holds for $m=1$ since $\inf_v\pi(v)>0$.

Also $X$ is a martingale since
\[
 \sum_w c_{vw}(w-v)=\sum_w |F_{vw}|\mathbf n_{vw}=0,
\]
where $\mathbf n_{vw}$ is the outward unit normal of $P_v$.
Its increments have Euclidean norm at most $2r_1$.
Applying the Azuma--Hoeffding inequality to each coordinate
and taking a union bound gives
\[
 \PP^v(|X_k-v|\ge R)\le C\exp(-cR^2/k),
 \qquad k\ge1,\quad R>0.
\]
We now use the standard midpoint convolution argument
(cf.~\cite[Theorem~4.34]{Barlow17}).
For $m\ge2$, put $k=\lfloor m/2\rfloor$ and $r=|v-w|$.
In the convolution
\[
 q_m(v,w)=\sum_z q_k(v,z)q_{m-k}(z,w)\pi(z),
\]
at least one of $|v-z|$ and $|w-z|$ is at least $r/2$.
Using the uniform heat kernel bound on one factor and
the martingale tail bound on the other, together with
reversibility, we obtain
\[
 \begin{aligned}
 q_m(v,w)
 &\le Cm^{-3/2}
 \left(
 \PP^v(|X_k-v|\ge r/2)
 +\PP^w(|X_{m-k}-w|\ge r/2)
 \right)\\
 &\le Cm^{-3/2}\exp(-cr^2/m).
 \end{aligned}
\]
The case $m=1$ follows from the bounded jump lengths and
$\inf_v\pi(v)>0$. We have therefore proved
\begin{equation}\label{eq:tiling-gaussian}
 q_m(v,w)\le Cm^{-3/2}\exp(-c|v-w|^2/m),\qquad m\ge1 .
\end{equation}
In particular $g(v,v)\le C$.

We adapt the facet-flux argument of \cite[Proposition~2.6]{BouRabeeGwynne} to a smooth source. Given a smooth $U$, solve on a finite $S\subset V$
\[
  \sum_w c_{vw}(u(v)-u(w))=\int_{P_v}(-\Delta U),\qquad
  u=U\ \text{on the exterior vertex boundary of } S .
\]
Then
\begin{equation}\label{eq:tiling-flux}
 \sup_{v\in S}|u(v)-U(v)|
 \le C\Big(\sum_{v\in S}\sup_{\mathbb B(v,3r_1)}|D^2U|^2\Big)^{1/2}.
\end{equation}
Indeed, the discrete current $c_{vw}(U(w)-U(v))$ agrees with the
outward flux through $F_{vw}$ for affine functions. Taylor's formula
bounds their difference $d_{vw}$ by
$C|F_{vw}|\sup_{\mathbb B(v,3r_1)}|D^2U|$. Summation by parts against
$u-U$, extended by zero off $S$, bounds its energy by
$C\sum d_{vw}^2/c_{vw}$ over incident edges. Now
$\sum_w |F_{vw}|\,|w-v|\le C$. The Sobolev inequality and
$\inf_v\pi(v)>0$ give \eqref{eq:tiling-flux}.

To estimate $g(x,y)$ for $r=|x-y|$ large, set $s=r^{4/5}$,
$m=\lfloor s^2\rfloor$ and $\mu_v=\PP^y(X_m=v)$. Put
$f=\sum_v\mu_v\psi(\cdot-v)$, where $\psi$ is a fixed smooth radial
probability density supported in $\mathbb B(0,r_0/2)$.
The supports are disjoint and \eqref{eq:tiling-gaussian} yields
$\|f\|_{H^2}\le C(\sum_v\mu_v^2)^{1/2}\le Cs^{-3/2}$.

Write $\Gamma(z)=(4\pi|z|)^{-1}$ and $U=\Gamma*f$.
Since the Fourier multiplier of $\partial_i\partial_j(-\Delta)^{-1}$
is bounded, Plancherel gives
$\|D^2U\|_{H^2}\le C\|f\|_{H^2}$.
The Sobolev embedding $H^2(\R^3)\hookrightarrow L^\infty(\R^3)$,
applied after multiplication by a smooth cutoff supported in
$\mathbb B(v,4r_1)$ and equal to one on $\mathbb B(v,3r_1)$, gives
\[
 \sup_{\mathbb B(v,3r_1)}|D^2U|
 \le C\|D^2U\|_{H^2(\mathbb B(v,4r_1))},
\]
with a constant independent of $v$.
Since the marks are $2r_0$-separated, the balls
$\mathbb B(v,4r_1)$ have uniformly bounded overlap. Consequently,
\[
 \begin{aligned}
 \sum_{v\in V}\sup_{\mathbb B(v,3r_1)}|D^2U|^2
 &\le C\|D^2U\|_{H^2(\R^3)}^2\\
 &\le C\|f\|_{H^2(\R^3)}^2
 \le Cs^{-3}.
 \end{aligned}
\]
Thus the right-hand side of \eqref{eq:tiling-flux}
is bounded by $Cs^{-3/2}$.
 Since $\int_{P_v}f=\mu_v$,
exhaustion by finite sets and $U\to0$ at infinity give
\[
  \Big|\sum_v\mu_v g(x,v)-U(x)\Big|\le Cs^{-3/2}.
\]
By symmetry and the semigroup identity the sum on the left is
$\sum_{k\ge m}q_k(y,x)$, and \eqref{eq:tiling-gaussian} bounds the
omitted terms by $Ce^{-cr^2/m}$. The smoothed kernel $\Gamma*\psi$
is bounded and equals $\Gamma$ outside the support ball. Thus
$|U(x)-\Gamma(x-y)|\le Cs/r^2+Ce^{-cr^2/m}$ by
$\EE^y|X_m-y|\le Cs$ and the martingale tail beyond $r/2$.
These bounds prove the asserted asymptotic.

The error $O(r^{-6/5})$ is $O(r^{-1/5})$ relative to the leading
term. Together with the diagonal bound this proves $\mathrm{(G)}$
as claimed.
\end{proof}

\begingroup
\normalcolor\ignorespaces 
\begin{remark}[Further examples]
It would be interesting to extend our universality results to
more general orthogonal tilings, including those covered by
Bou-Rabee and Gwynne~\cite{BouRabeeGwynne}, such as
Poisson--Delaunay triangulations and Delaunay triangulations
associated with Gaussian multiplicative chaos measures.
The uniform geometric regularity assumed in
\Cref{prop:orthogonal-tilings} is used in our present
argument for the Green function estimates. In particular,
the possible occurrence of arbitrarily small cells and
highly non-uniform local geometry calls for new arguments
to control the Green function near its pole.
We also refer to \cite{Rousselle15} for a quenched invariance
principle for simple random walks on Delaunay triangulations
generated by various point processes.

Another natural class of examples consists of infinite
clusters in percolation models with long-range correlations,
including random interlacements, their vacant sets, and
level sets of the Gaussian free field in the regime of
local uniqueness; see
\cite{DRS14,PRS16,Sapozhnikov17}.
For these models, the available Green function estimates
suggest a reformulation of $\mathrm{(G2)}$ that distinguishes
mesoscopic and macroscopic scales. More precisely, one could
replace the uniform Green function asymptotics in
$\mathrm{(G2)}$ by two separate requirements: two-sided
estimates
\begin{equation*}\label{ass:G2a}
    \tag{G2a}
    \frac{c}{|x-y|}\leq g(x,y)\leq\frac{C}{|x-y|}
    \quad(x,y\in B(o,16n),\ |x-y|\ge L_n),
\end{equation*}
for a suitable subpolynomial scale $L_n=n^{o(1)}$, and
sharp asymptotics at the macroscopic scale: 
\begin{equation*}\label{ass:G2b}\tag{G2b}
    \lim_{n\to\infty}
    \sup_{\substack{x,y\in B(o,16n)\\|x-y|\geq\varepsilon n}}
    \big|\,|x-y|g(x,y)-\mathfrak g\,\big|=0
    \qquad\text{for every }\varepsilon>0.
\end{equation*}
The assumption \eqref{ass:G2a} is intended to provide the necessary control
of intersections and hittability at mesoscopic scales,
whereas \eqref{ass:G2b} serves to identify the continuum
limiting laws. Establishing universality under such
weaker assumptions would require a refinement of our
multiscale arguments. We leave these extensions to
future work.
\end{remark}
\endgroup

\end{document}